\documentclass[a4paper,10pt]{article}
\usepackage[UKenglish]{babel}
\usepackage[margin=3cm]{geometry}
\usepackage[utf8]{inputenc}
\usepackage{bbm}
\usepackage{float}
\usepackage{xcolor}
\usepackage{amsthm}
\usepackage{amsmath}
\usepackage{amssymb}
\usepackage{diagbox}
\usepackage{mathtools}
\usepackage{caption}
\usepackage[parfill]{parskip}
\usepackage{subcaption}
\usepackage{csquotes}
\usepackage{multicol}
\usepackage{multirow}
\usepackage[colorlinks,
urlcolor=blue!50!black,
citecolor=red!50!black,
linkcolor=blue!50!black]{hyperref}
\usepackage{graphicx}
\usepackage{enumerate}
\usepackage{todonotes}

\theoremstyle{plain}
\newtheorem{thm}{Theorem}[section]
\newtheorem{cor}[thm]{Corollary}
\newtheorem{lemma}[thm]{Lemma}
\newtheorem{prop}[thm]{Proposition}

\numberwithin{equation}{section}

\theoremstyle{definition}
\newtheorem{defn}[thm]{Definition}
\newtheorem{remark}[thm]{Remark}

\newcommand{\ve}{\varepsilon}
\newcommand{\R}{\mathbb{R}}
\newcommand{\p}{\mathbb{P}}
\newcommand{\Q}{\mathbb{Q}}
\newcommand{\C}{\mathbb{C}}
\newcommand{\Z}{\mathbb{Z}}
\newcommand{\D}{\mathbb{D}}
\newcommand{\E}{\mathbb{E}}
\newcommand{\h}{\mathbb{H}}
\newcommand{\sone}{\mathbb{S}^1}
\newcommand{\phihat}{\widehat{\varphi}}
\newcommand{\Phihat}{\widehat{\Phi}}

\title{Large deviations for $\mathrm{SLE}_\kappa$ loops via conformal welding of quantum discs}
\author{Liam Hughes}
\date{}

\begin{document}
	\maketitle
	\begin{abstract}
		We establish a large deviation principle (LDP) for the $\gamma$-Liouville quantum gravity boundary length measure on the circle, i.e.\ the Gaussian multiplicative chaos (GMC) measure associated to $\gamma/2$ times the trace of the Gaussian free field (GFF) on the unit circle, as $\gamma\to 0$. By showing continuity for the normalized solution of the conformal welding problem for two such measures sampled independently, we deduce an LDP for the SLE-type welding interface in the uniform topology on curves modulo parametrization. This is a rigorous implementation of the heuristic reasoning (transporting an LDP through the SLE/GFF coupling) that led Wang to identify the loop Loewner energy as a multiple of Takhtajan and Teo's universal Liouville action. However, whilst the law of our welding interface (normalized to fix the M\"obius gauge) is mutually absolutely continuous with the corresponding normalization of the $\mathrm{SLE}_\kappa$ loop measure with $\kappa = \gamma^2$, the dependence of the Radon--Nikodym derivative on $\kappa$ is enough to affect the large deviations behaviour, so that the rate function for our LDP differs from the loop Loewner energy by an electrical thickness term. We also obtain an LDP for the parametrized loop. 
	\end{abstract}
	\tableofcontents
\section{Introduction}
\subsection{Background}
The \emph{loop Loewner energy} is a M\"obius-invariant functional on Jordan curves in the sphere, introduced by Rohde and Wang in~\cite{rw-loops} and later shown~\cite[Thm~8.1]{wang-equiv} to be equal to a multiple of the \emph{universal Liouville action} of Takhtajan and Teo~\cite{tt} which arises as a K\"ahler potential for the Weil--Petersson Teichm\"uller space. One motivation (see~\cite[Remark~2.3]{wang-ldp-survey}) for the introduction of the loop Loewner energy was a connection to Schramm's~\cite{schramm} SLE curves, which arise as scaling limits in critical lattice models (e.g.~\cite{smirnov-perco,ising-sle}). Namely, the loop Loewner energy should be the rate function governing the large deviations of the \emph{SLE loop measure}, in the same way that the closely related \emph{chordal Loewner energy} is the large deviations rate function for chordal SLE~\cite{dubedat-commutation,wang-sle0}. For each $\kappa\in(0,8)$, the $\mathrm{SLE}_\kappa$ loop measure is an infinite measure on $\mathrm{SLE}_\kappa$-type non-self-crossing loops; such measures were constructed in general by Zhan~\cite{Zhan_2020}, with some cases done earlier in~\cite{sle83-loop,kassel-kenyon,sle2-loop,kemppainen-loop}. The SLE loop measure is a salient object of study because it is characterized~\cite{bj-mks} by a certain conformal restriction property named for Malliavin, Kontsevich and Suhov~\cite{lsw,kontsevich-suhov}.

While the corresponding relation between the chordal Loewner energy introduced in~\cite{friz-shekhar,wang-sle0} and chordal SLE is by now well understood, with the large deviation principle (LDP) for chordal SLE having been proven in various topologies \cite{pw-multichordal,ap-capacity,vlad}, its counterpart for loops remains troublesome, partly due to the fact that the SLE loop measure is infinite. 

One way to generate the SLE loop measure is as a conformal welding of \emph{quantum discs}, objects arising in the theory of \emph{Liouville quantum gravity} (LQG). A \emph{quantum surface} is a way of making sense of the notion of a ``random Riemannian metric'' on a Riemann surface $X$, where the metric is chosen by (formally) setting the conformal factor with respect to the Euclidean metric to be the exponential of a parameter $\gamma\in(0,2)$ times a \emph{Gaussian free field} (GFF), which is a two-time-dimensional analogue of Brownian motion. Since the GFF is not regular enough to have well-defined pointwise values, one cannot obtain an actual Riemannian metric in this way, but via regularization one can define an area measure in the bulk as well as a boundary length measure, both encompassed by Kahane's~\cite{kahane} theory of \emph{Gaussian multiplicative chaos} (GMC). One can then consider ``changing coordinates'' via a conformal map $X\to\widetilde{X}$; in order to preserve quantum areas and boundary lengths, the field has to be transformed according to a certain formula to account for the conformal map, and we consider a quantum surface as an equivalence class modulo such coordinate changes (see \S\ref{sub:gmc} for details). 

Given two quantum surfaces with boundary portions of the same (possibly infinite) quantum length, one can attempt to glue the surfaces together along these boundary portions by finding two conformal coordinate-change maps such that their continuous extensions send both boundary portions to the same set and the two notions of quantum length agree on this set. The first versions of such \emph{conformal weldings} of GMC measures are the celebrated \emph{quantum zipper} due to Sheffield~\cite{zip} and the welding of a GMC measure to Lebesgue measure studied by Astala, Jones, Kupiainen and Saksman~\cite{ajks}, later generalized to two GMC measures by the latter two authors with McAuley~\cite{kms}. 

For a \emph{quantum disc}, the initial Riemann surface is the unit disc, but the field must be sampled from an infinite ``law''. The main result of~\cite{loop-welding} is that conformal welding of two such discs (appropriately chosen so that their total quantum boundary lengths agree) produces a \emph{quantum sphere} decorated by a loop whose marginal (infinite) ``law'' is the SLE loop measure. The law of the quantum disc is only infinite due to the zero mode (additive constant) of the field, which for a single quantum disc is independent of the higher modes. When one exponentiates the field to produce the quantum boundary length, this additive constant becomes a multiplicative constant. 

In order to obtain bona fide probability measures, one could instead sample the fields on the two discs modulo additive constant, rescaling the quantum boundary length measures on each disc so that each circle has total boundary length 1, and then solve the welding problem for these two measures. This approach, which we take in the present work, will not quite produce the SLE loop measure: firstly, the welding solution is unique only up to a M\"obius gauge, and there is no Haar measure on the M\"obius group (though there is an infinite invariant measure); secondly, even when one applies a uniform M\"obius map to the welding solution (thus obtaining an infinite measure on loops), the result is not the SLE loop measure, because the zero mode induces a non-trivial reweighting. The relationship between our probability measure on loops and the SLE loop measure is explained further in \S\ref{sub:weld}.

For now, we emphasize that, although our Theorem~\ref{thm:loop} shows that the law of $\mathring{\eta}_\kappa$ does \emph{not} have the loop Loewner energy as its large deviations rate function, it is (up to the choice of normalization to fix the M\"obius gauge) the natural probability measure on $\mathrm{SLE}_\kappa$-type loops from the perspective of the SLE/GFF coupling, and we remark that it is this perspective that led Wang to guess the formula for the loop Loewner energy (see the discussion following~\cite[Thm~1.2]{wang-equiv}, or~\cite[\S2.2]{behind}). The present work can thus be seen as putting the heuristic connection between Loewner energy and LQG discussed in~\cite[\S9]{wang-equiv} and~\cite[\S1.3]{vw-interplay} on a rigorous footing (albeit in the case of discs rather than half-planes).
\subsection{Main results}
We consider a certain modification of the $\mathrm{SLE}_\kappa$ loop measure arising from conformal welding of two GMC measures on the unit circle (also known as $\gamma$-LQG boundary measures where $\gamma=\sqrt{\kappa}$). We prove large deviation principles for the LQG measures as $\gamma\to 0$ and for the loops as $\kappa\to 0$.

\begin{figure}[!h]
	\includegraphics[width=0.8\textwidth]{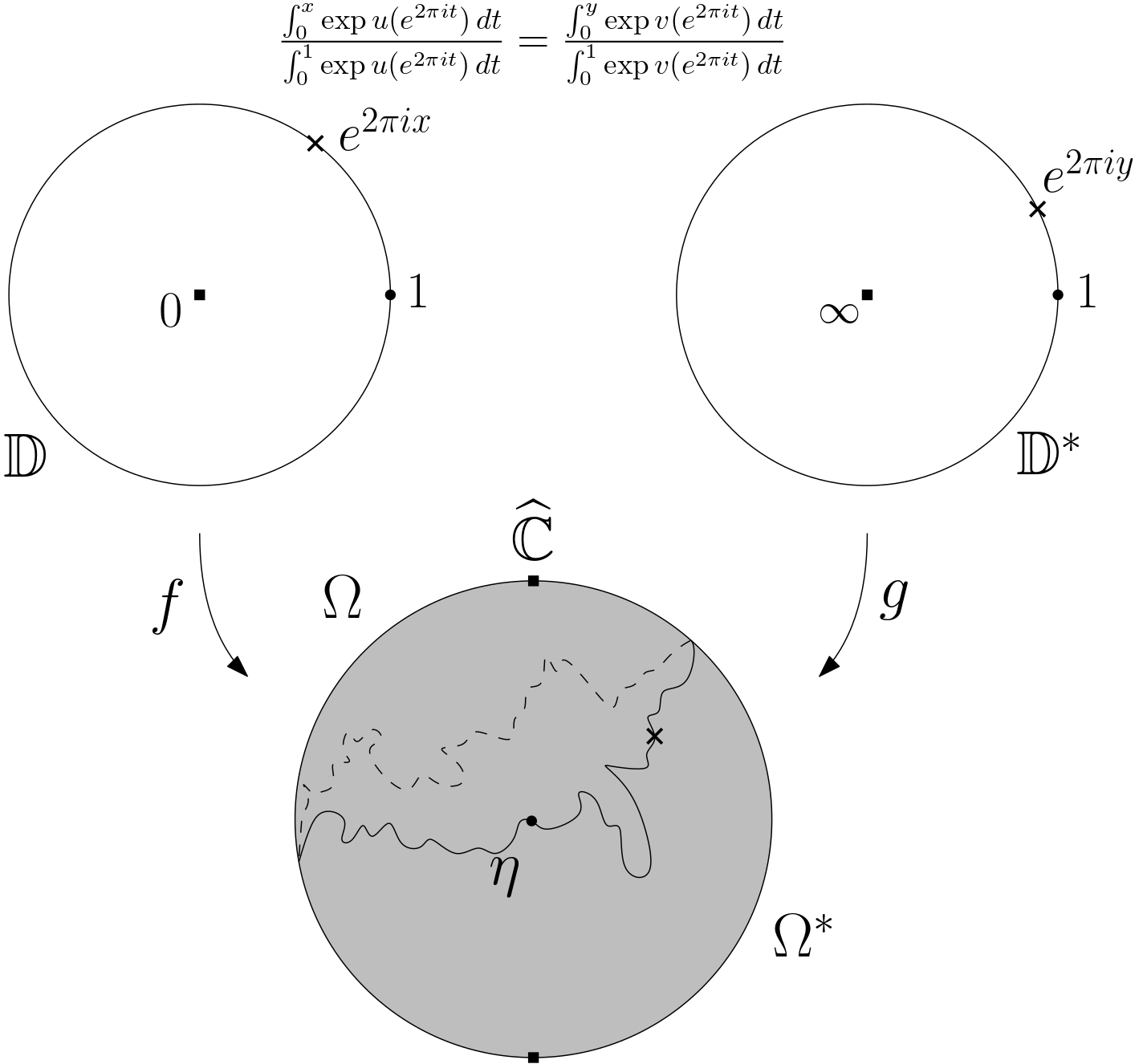}
	\centering
	\caption{Conformal welding of normalized measures with densities proportional to $e^u$ and $e^v$.}
	\label{fig:welding}
\end{figure}

Firstly, we use the Karhunen--Lo\`eve decomposition to define a map $\varphi$ that takes $\gamma/2$ times the trace of a GFF on the circle to the homeomorphism given by its associated $\gamma$-LQG boundary measure, normalized to have total mass 1 -- but in a way that is agnostic of $\gamma$, unlike the usual constructions. Intuitively, given a function $f$ on $\sone$, we want to define
\begin{equation}\label{eq:varphi}
	\varphi(f)(e^{2\pi it}) = \frac{\int_0^t \exp{f(e^{2\pi ix})} \, dx}{\int_0^1 \exp{f(e^{2\pi ix})} \, dx}.
\end{equation}
This map, essentially the \emph{Malliavin--Shavgulidze map} used elsewhere to construct the Schwarzian field theory~\cite{bs,blw-def}, makes sense if $f$ is continuous (and, as we will see, even if $f\in H^{1/2}(\sone)$), but not directly if $f$ is a GFF trace, since then $f$ is not defined pointwise; however, we can construct $\varphi$ by taking a limit from the partial Fourier sums of $f$, and this turns out to give the same result as the usual GMC construction normalized by total mass. (This $\gamma$-agnostic construction of $\varphi$ is included more for independent interest than out of necessity for our later purposes, since we can just as well prove an LDP for the unnormalized GMCs -- Theorem~\ref{thm:unnormalized} -- by observing that the $\gamma$-dependent regularization in the usual construction effectively drops out as $\gamma\to 0$.)

Since the Cameron--Martin space for the GFF trace on the circle is $H^{1/2}(\sone)$ and our map~$\varphi$ forgets additive constants, the rate function should be the squared $\dot{H}^{1/2}(\sone)$ norm, where $\dot{H}^{1/2}(\sone)=H^{1/2}(\sone)/\R$. We have $f = \log |\varphi(f)'|$ up to an additive constant, so $\|f\|_{\dot{H}^{1/2}(\sone)} = \|\log |\varphi(f)'|\|_{\dot{H}^{1/2}(\sone)}$, which expresses our rate function in terms of $\varphi$. When the circle homeomorphism $\varphi$ is not equal to $\varphi(f)$ for any $f\in H^{1/2}(\sone)$ the rate function at $\varphi$ is infinite. The first of this work's main results is that, when $h$ is the trace of a GFF on the circle (multiplied by $\sqrt{2}$ for consistency with the LQG literature), the homeomorphisms $\varphi\left(\frac{\gamma}{2}h\right)$ satisfy an LDP as $\gamma\to 0$. The underlying topology is that given by the $\beta$-H\"older norm, where $\beta\in(0,1)$ can be chosen arbitrarily; we will fix $\beta$ once and for all.
\begin{defn}\label{defn:beta}
We fix $\beta\in(0,1)$ for the remainder of the paper, and define $\gamma_0=\gamma_0(\beta)=2(1-\sqrt{\beta})$.
\end{defn}
\begin{thm}\label{thm:gmc}
Let $h$ be the log-correlated Gaussian field on $\sone$ defined by the Fourier series (\ref{eq:lgf}). Then as $\gamma \to 0$, the laws of the normalized Gaussian multiplicative chaos measures $\varphi\left( \frac{\gamma}{2}h\right)$ on $\sone$ for $\gamma\in(0,\gamma_0)$ satisfy the LDP on the H\"older space $C^{0,\beta}(\sone)$ with speed $1/\gamma^2$ and good rate function
\begin{equation} 
I_D(\varphi) = \|\log |\varphi'|\|^2_{\dot{H}^{1/2}(\sone)}.
\end{equation}
\end{thm}
The GFF trace itself satisfies an LDP, by a form due to Donsker and Varadhan~\cite{dv-aws} of the result known as \emph{Schilder's theorem} and proven by its namesake originally for Brownian motion~\cite{schilder}. However, in order to transport an LDP along a function the typical requirement is continuity (as in the \emph{contraction principle}), which holds for neither the GFF-to-GMC map $\varphi$ nor its inverse. Shifting the field by a sufficiently nice function does induce a continuous map on the GMC side, which makes it fairly straightforward to deduce the large deviations \emph{lower} bound, but the corresponding upper bound is more troublesome. The idea of the proof of Theorem~\ref{thm:gmc} is to approximate the GFF by taking only finitely many Fourier modes -- the map to the corresponding GMC approximations is continuous, so the GMC approximations satisfy LDPs -- and then to show, by combining GMC moment estimates with the Gaussian log-Sobolev inequality, that these approximations are sufficiently good to recover an LDP for the GMC itself. 

Theorem~\ref{thm:gmc} will ultimately allow us to deduce an LDP for a variant of the SLE loop measure. For this we use the construction of conformal weldings of GMC measures given in~\cite{kms} (also done independently in~\cite{bk-inverse}) in order to produce, for $\kappa>0$ small, a random loop $\mathring{\eta}_\kappa$ through~1 and separating 0 from $\infty$, with the property that, when one performs a certain reweighting (explained in \S\ref{sub:weld}) and then independently ``samples'' $\mathbf{m}$ from the (infinite) Haar measure on the M\"obius group, the ``law'' of the curve $\mathbf{m}(\mathring{\eta}_\kappa)$ is the $\mathrm{SLE}_\kappa$ loop measure. The curve $\mathring{\eta}$ is constructed from two GMCs on the unit circle normalized by total mass in such a way that the two GMCs push forward, along the Riemann maps to the interior and exterior of $\mathring{\eta}$ respectively, to the same measure of $\mathring{\eta}$. We will consider $\mathring{\eta}$ as having a \emph{quantum parametrization} given by ``unit speed'' w.r.t.\ this measure. This parametrization depends on the GMCs and is not intrinsic to the curve. The construction of the curve amounts to solving the welding problem for $\varphi_2^{-1}\circ \varphi_1$ where $\varphi_1$, $\varphi_2$ are GMC homeomorphisms as in Theorem~\ref{thm:gmc}. We can then prove an LDP for the laws of $\mathring{\eta}$ considered as functions $\sone\to \C$ via their quantum parametrizations. As well as the loop Loewner energy $I_L$, the rate function includes another term $\vartheta(\eta)$, the \emph{electrical thickness}; see~\S\ref{sub:loewner} for the definitions of the two quantities, which both measure the deviation of the loop from a circle.
\begin{thm}\label{thm:param-loop}
		As $\kappa \downarrow 0$, the laws of the quantum-parametrized curves $\mathring{\eta}_\kappa$ obtained by conformal welding of GMCs as defined by (\ref{eq:eta-param}) satisfy an LDP in the uniform topology on functions $\sone \to \C$, with speed $1/\kappa$ and good rate function given by
		\begin{equation}\label{eq:phieta-rate}
			I(\eta) = I_L(\eta) + 4\vartheta(\eta) + \mathcal{D}_{\C}(\phi_\eta) + 4(\phi_\eta(\infty)-\phi_\eta(0))
		\end{equation}
		for $\eta$ a parametrized Weil--Petersson curve through $1$ separating $0$ and $\infty$ (otherwise $I(\eta)=\infty$). Here $\mathcal{D}_{\C}$ is whole-plane Dirichlet energy and $\phi_\eta$ is defined first on the trace of $\eta$ as the log-density of the pushforward by $\eta$ of the uniform measure on $\sone$, i.e.\ by requiring that
		\begin{equation}\label{eq:phieta}
			\int_{\eta(A)} e^{\phi_\eta(z)} |dz| = \frac{1}{2\pi} \int_A |dw| 
		\end{equation}
		for $A\subset \sone$ Borel, and on $\C\setminus\eta$ as the harmonic extension of its values on $\eta$. In particular,$$I(\eta) = I_L(\eta) + 4\vartheta(\eta)$$if $\eta$ is parametrized by Euclidean arclength, and the unique minimizer of $I$ is the unit circle parametrized by arclength. Moreover, if the trace of $\eta$ is a fixed Weil--Petersson curve, the minimal value of $I(\eta)$ over all parametrizations of~$\eta$ is given by$$I_L(\eta)+2\vartheta(\eta),$$which is attained by the probability measure on $\eta$ proportional to $\frac{1}{|z|}\, |dz|$.
\end{thm}
Here one can use the aforementioned contraction principle to deduce an LDP for the parametrized curve provided that it is a continuous function of the two GMCs. This continuity is a new result (Prop.~\ref{prop:f}) proven using geometric function theory techniques, made possible by the analytic solution to the GMC welding problem provided by~\cite{kms}. The proof of Theorem~\ref{thm:param-loop} also involves tracking the rate function through the map from the GMCs to the loop; for this we rely crucially on results of Viklund and Wang~\cite{vw-interplay} interpreting the Loewner energy of a curve as a dissipation of Dirichlet energy due to a conformal welding obtaining the curve.

From Theorem~\ref{thm:param-loop} we can immediately deduce the following LDP for $\mathring{\eta}_\kappa$ considered \emph{up to reparametrization}:
\begin{thm}\label{thm:loop}
	As $\kappa \downarrow 0$, the laws of $\mathring{\eta}_\kappa$ as curves modulo parametrization, defined by (\ref{eq:eta-unparam}), satisfy an LDP in the uniform topology on curves $\sone \to \C$ modulo parametrization, with speed $1/\kappa$ and good rate function given by
\begin{equation}
	I^\mathrm{min}(\eta) = I_L(\eta) + 2\vartheta(\eta)
\end{equation} 
for $\eta$ a Weil--Petersson curve through $1$ separating $0$ and $\infty$ (otherwise $I^\mathrm{min}(\eta) =\infty$), where $I_L$ is the loop Loewner energy and $\vartheta$ is electrical thickness. The unique minimizer of $I^\mathrm{min}$ is $\sone$.
\end{thm}
With more work one can improve on the above; indeed, integrating out only the randomness of the quantum parametrization while maintaining that of the curve $\mathring{\eta}_\kappa$ will produce an LDP for the curve equipped with its \emph{natural parametrization}, which is the expectation of the quantum length and for an $\mathrm{SLE}_\kappa$-type curve coincides with its $(1+\kappa/8)$-dimensional Minkowski content. This will be carried out in future work.

A different result for the SLE loop measure that retains a large deviations flavour is due to Carfagnini and Wang~\cite[Thm~1.1]{cw-machlup}, and for sufficiently nice loops (namely those that arise as the image of a circle under a conformal map from an annulus) obtains an expression involving the Loewner energy as an \emph{Onsager--Machlup functional} for the $\mathrm{SLE}_\kappa$ loop measure at fixed $\kappa<4$. Instead of providing asymptotics for the measure of a fixed set of loops as $\kappa \downarrow 0$, their result applies at a fixed $\kappa$ and gives the asymptotics of measures of a shrinking set of neighbourhoods of a particular loop, though the proof provides uniformity in $\kappa$, allowing one to take a limit as $\kappa\downarrow 0$ that suggests that the large deviations rate function for the $\mathrm{SLE}_\kappa$ loop measure is simply the loop Loewner energy. However, the presence of the reweighting between the SLE loop measure and our probability measure, discussed further in \S\ref{sub:weld}, makes it difficult to pass between the Onsager--Machlup results and those in this paper.

One can more immediately construct a probability measure out of the $\mathrm{SLE}_\kappa$ loop measure by first restricting to loops that separate 0 and $\infty$, and then noting that, by scale invariance, when we disintegrate by the logarithm of the conformal radius of the curve seen from 0, the result is the product of Lebesgue measure on $\R$ and a measure on loops considered modulo scaling, which turns out to be finite and thus can be normalized to a probability measure (the \emph{$\mathrm{SLE}_\kappa$ shape measure}). For concreteness, one can define the $\mathrm{SLE}_\kappa$ shape measure as a measure on loops of conformal radius~1. Note that the welding homeomorphism of the loop is invariant under scaling the loop.

Considered only up to compositions on the left with rotations of the circle (to remove the marked point at 1 in our construction), the welding homeomorphism for our random loop $\mathring{\eta}_\kappa$ and that for the $\mathrm{SLE}_\kappa$ shape measure have mutually absolutely continuous laws (see~\cite[Lemma~4.8]{fs-welding}), which justifies our calling $\mathring{\eta}_\kappa$ an $\mathrm{SLE}_\kappa$ loop. However, the Radon--Nikodym derivatives depend on~$\kappa$ strongly enough that the two families of laws will exhibit different large deviations behaviour, explaining why the rate function for the laws of the $\mathring{\eta}_\kappa$ does not coincide with that predicted by the $\kappa\downarrow 0$ limit of the Onsager--Machlup functional for the $\mathrm{SLE}_\kappa$ loop measure.
\subsection{Outline}
In \S\ref{section:gmc} we make sense of the map $\varphi$ (\S\ref{sub:approx}) and show (\S\ref{sub:exp-tight}) that the laws of $\varphi\left(\frac{\gamma}{2}h\right)$ are exponentially tight as $\gamma\downarrow 0$, which is an important precursor to proving the LDP. Though we can straightforwardly obtain (\S\ref{sub:lb}) an appropriate large deviations \emph{lower} bound via well-known moment estimates, the matching upper bound is subtler, and requires a further input -- for us, this is the Gaussian log-Sobolev inequality, which allows us to show (\S\ref{sub:exp-good}) that Fourier truncations of the field yield exponentially good approximations to the GMC. Since it is easy to show LDPs for these approximations, this gives a weak LDP for the GMC, which exponential tightness allows us to upgrade to the full LDP.

In \S\ref{section:sle}, after discussing the welding setup in both the finite-energy case (\S\ref{sub:finite}) and that of quantum discs (\S\ref{sub:weld}), we show (\S\ref{sub:cty}) continuity of the solution to the conformal welding problem for two GMCs that produces the loop $\mathring{\eta}_\kappa$, from which we later deduce the LDPs for parametrized (Theorem~\ref{thm:param-loop}) and unparametrized (Theorem~\ref{thm:loop}) SLE-type loops via the contraction principle; we also determine (\S\ref{sub:rate}) the rate functions for these LDPs and determine the minimal parametrization for a given loop. The proofs of all three LDPs are completed in \S\ref{section:proofs}. 
\subsection*{Acknowledgments}
This material is part of a project that has received funding from the European Research Council (ERC) under the European Union's Horizon 2020 research and innovation programme (101042460): ERC Starting grant ``Interplay of structures in conformal and universal random geometry'' (ISCoURaGe). This work has also been supported by the Academy of Finland Centre of Excellence Programme grant number 346315 ``Finnish centre of excellence in Randomness and Structures'' (FiRST). The author wishes to thank Eveliina Peltola for suggesting the project, and both her and Eero Saksman for many helpful discussions subsequently.
\subsection*{AI statement}
No generative AI tools were used in preparing this paper.
\section{Preliminaries}
\subsection{Large deviations theory}
A \emph{large deviation principle} is a result quantifying the asymptotics for the probabilities of rare events under a one-parameter family of laws, in terms of a \emph{rate function} on the underlying probability space.
\begin{defn}
	Let $\mathcal{X}$ be a topological space. A function $I\colon \mathcal{X}\to[0,\infty]$ is a \textbf{rate function} on $\mathcal{X}$ if it is lower semicontinuous. Furthermore, $I$ is a \textbf{good rate function} if in addition the sub-level set $\Psi_I(\alpha)\coloneqq \{x\in\mathcal{X}:I(x)\le a\}$ is compact for each $\alpha\in[0,\infty)$. The \textbf{effective domain} of a rate function $I$ is the set $\mathcal{D}_I \coloneqq \{x\in\mathcal{X}:I(x)<\infty\}$.
\end{defn}
Note that if $\mathcal{X}$ is Hausdorff then compact subsets of $\mathcal{X}$ are closed, so compactness of sub-level sets of $I$ implies that $I$ is a rate function. We can now state the general form of an LDP.
\begin{defn}\label{defn:ldp}
	Let $(\p_t)_{t\in(0,t_0)}$ be probability measures on a topological space $X$ with Borel $\sigma$-algebra $\mathcal{B}$. Let $f\colon(0,a)\to(0,\infty)$ be a function such that $f(t)\to\infty$ as $t\to 0$, and let $I$ be a rate function on $X$. We say that the family $(\p_t)_{t\in(0,t_0)}$ satisfies the \textbf{large deviation principle} (LDP) on $X$ with \textbf{speed} $f(t)$ and rate function $I$ if, for all $A\in\mathcal{B}$, we have
	\begin{equation}\label{eq:ldp}
		-\inf_{x\in A^\circ} I(x) \le \liminf_{t\to 0} \frac{1}{f(t)} \log \p_t(A) \le \limsup_{t\to 0} \frac{1}{f(t)} \log \p_t(A) \le -\inf_{x\in\overline{A}} I(x).
	\end{equation}
	If instead $\p_t$ is defined for $t\in T$, where $T\subseteq(0,\infty)$ is any subset accumulating at 0, we also say that $(\p_t)_{t\in T}$ satisfies such an LDP if (\ref{eq:ldp}) holds for all $A\in\mathcal{B}$ with the $\liminf$ and $\limsup$ taken along $T$ (so, for instance, we can speak of the LDP along a sequence $t_n\downarrow 0$).
\end{defn}
Observe that, since $I$ is a rate function, the infimum on the right-hand side of (\ref{eq:ldp}) is attained for all non-empty $A$. If such a minimizer $x_0$ lies in the interior of $A$, then we have$$\lim_{t\to 0} \frac{1}{f(t)} \log \p_t(A) = -I(x_0) \le \lim_{t\to 0} \frac{1}{f(t)} \log \p_t(B\cap A)$$for any neighbourhood $B$ of $x_0$. Morally, the probability of $A$ is asymptotically dominated by that of infinitesimal neighbourhoods of $x_0$; this illustrates the maxim that ``any large deviation is done in the least unlikely of all the unlikely ways''~\cite[\S1.4(9)]{hollander-ld}.

A prototypical example of an LDP is \textbf{Schilder's theorem} for Brownian motion, which says that if $B$ is a standard Brownian motion on $[0,1]$ and $\p_t$ is the law of $tB$ on the space $C_0([0,1])$ of continuous functions fixing 0 equipped with the uniform norm, then $(\p_t)$ satisfies the LDP with speed $1/t^2$ and good rate function $I(f)=\frac{1}{2}\int_0^1 |f'(x)|^2 \, dx$ (when $f$ is absolutely continuous, otherwise $I(f)=\infty$).

LDPs with good rate functions can be pushed forward along continuous maps. Specifically, if $\mathcal{X}$ and $\mathcal{Y}$ are Hausdorff spaces and $f\colon \mathcal{X}\to\mathcal{Y}$ is continuous, it is more or less immediate that any good rate function $I$ on $\mathcal{X}$ can be pushed forward to a good rate function $I'$ on $\mathcal{Y}$ defined by
\begin{equation*}
	I'(y) = \inf_{x\in f^{-1}(y)} I(x),
\end{equation*}
and moreover that if $(\p_t)$ are Borel probability measures on $\mathcal{X}$ satisfying an LDP with good rate function $I$, then the image measures $(f_* \p_t)$ satisfy an LDP on $\mathcal{Y}$ with the same speed and with good rate function $I'$. This observation~\cite[Thm~4.2.1]{dz} is known as the \textbf{contraction principle}.

When establishing an LDP the upper bound in (\ref{eq:ldp}) is usually the more difficult part, so it can be convenient to start by weakening it.
\begin{defn}
	In the setup of Definition~\ref{defn:ldp}, we say the family $(\p_t)$ satisfies the \textbf{weak LDP} with $f(t)$ and rate function $I$ if the \textbf{large deviations lower bound} holds, i.e.\
	\begin{equation*}
		-\inf_{x\in A^\circ} I(x) \le \liminf_{t\to 0} \frac{1}{f(t)} \log \p_t(A)
	\end{equation*}
	for all $A\in\mathcal{B}$, and in addition, for each $\alpha \in [0,\infty)$ and each compact set $A\subseteq \Psi_I(\alpha)^c$, we have the upper bound
	\begin{equation}\label{eq:ldp-ub}
		\limsup_{t\to 0} \frac{1}{f(t)} \log \p_t(A) \le -\alpha.
	\end{equation}
\end{defn}
Note that the usual LDP is equivalent to the above with the word ``compact'' replaced by ``closed'', so if $\mathcal{X}$ is Hausdorff then this indeed constitutes a weakening of the usual LDP. A general condition under which a weak LDP strengthens to a normal one is \emph{exponential tightness}.
\begin{defn}
	If $(\p_t)$ and $f$ are as in Definition~\ref{defn:ldp}, we say the family $(\p_t)$ is \textbf{exponentially tight} if, for all $\alpha\in[0,\infty)$, there exists $K_\alpha$ compact such that
	\begin{equation*}
		\limsup_{t\to 0} \frac{1}{f(t)} \log \p_t(K_\alpha^c) < -\alpha.
	\end{equation*}
\end{defn}
Intuitively, this says that one loses nothing by restricting to the compact $K_\alpha$ in order to obtain the value $\alpha$ in the LDP upper bound. It can readily be checked~\cite[Lemma~1.2.18]{dz} that if $\mathcal{X}$ is Hausdorff and an exponentially tight family $(\p_t)$ satisfies the weak LDP on $\mathcal{X}$ with speed $f$ and some rate function $I$, then $I$ is a good rate function and $(\p_t)$ satisfies the full LDP with speed $f$ and rate function $I$.

Since, unlike closedness, compactness is preserved under pushing \emph{forward} by continuous maps, under the hypothesis of exponential tightness an \textbf{inverse contraction principle}~\cite[Thm~4.2.4]{dz} holds, namely that if the family $(\p_t)$ is exponentially tight and $f\colon\mathcal{X}\to\mathcal{Y}$ is a continuous injection such that $(f_* \p_t)$ satisfy an LDP with rate function $I$, then $(\p_t)$ satisfy an LDP with the same speed and rate function $I\circ f$, which is automatically a good rate function on $\mathcal{X}$ (even if $I$ fails to be good on $\mathcal{Y}$).

Another way to deduce an LDP for a family of laws $(\p_t)$ is to show that the $(\p_t)$ can be approximated ``exponentially well'' by other families that are known to satisfy LDPs. 
\begin{defn}\label{defn:exp-equiv}
	Let $\mathcal{X}$, $(\p_t)$ and $f$ be as in Definition~\ref{defn:ldp} but assume in addition that the topology on $\mathcal{X}$ is induced by a metric $d$. Let $(\widetilde{\p}_t)$ be another family of Borel probability measures on $\mathcal{X}$. We say that $(\p_t)$ and $(\widetilde{\p}_t)$ are \textbf{exponentially equivalent} if for each $t$ there exists a probability space $(\Omega_t,\mathcal{F}_t,\Q_t)$ on which there are variables $X_t$ and $\widetilde{X}_t$, with respective marginal laws $\p_t$ and $\widetilde{\p}_t$, such that for all $\delta>0$ we have
	\begin{equation*}
		\limsup_{t\to 0} \frac{1}{f(t)} \log \Q_t [ d(X_t,\widetilde{X}_t) > \delta  ] = -\infty.
	\end{equation*}
	(The above should be understood to include the assertion that $\{d(X_t,\widetilde{X}_t) > \delta\} \in \mathcal{F}_t$.)
\end{defn}
This definition should imply that $X_t$ and $\widetilde{X}_t$ have the same large deviations behaviour, since the symmetric difference of the events $\{X_t \in A\}$ and $\{\widetilde{X}_t\in A\}$ intuitively corresponds to a subset of the event that $X_t$ and $\widetilde{X}_t$ are not extremely close, which should be exponentially less probable than the event that either is in $A$. Indeed, if an LDP with a good rate function holds for $(\widetilde{\p}_t)$ then the same LDP holds for $(\p_t)$ \cite[Thm~4.2.13]{dz}. This is a consequence of a more general result involving a sequence of approximating families.
\begin{defn}\label{defn:exp-good}
	Let $(\mathcal{X},d)$, $(\p_t)$ and $f$ be as in Definition~\ref{defn:exp-equiv}. Suppose also that for each $m\in\mathbb{N}$ we have another family $(\widetilde{\p}_{t,m})_{t\in(0,t_0)}$ of Borel measures on $\mathcal{X}$. We say that the $((\widetilde{\p}_{t,m}))_{m\in \mathbb{N}}$ are \textbf{exponentially good approximations} to $(\p_t)$ if for each $t$ and $m$ there exists a probability space $(\Omega_{t,m},\mathcal{F}_{t,m},\Q_{t,m})$ on which there are variables $X_{t,m}$ and $\widetilde{X}_{t,m}$, with respective marginal laws $\p_t$ and $\widetilde{\p}_{t,m}$, such that for all $\delta>0$ we have
	\begin{equation*}
		\lim_{m\to\infty} \limsup_{t\to 0} \frac{1}{f(t)} \log \Q_{t,m} [ d(X_{t,m},\widetilde{X}_{t,m}) > \delta  ] = -\infty.
	\end{equation*}
\end{defn}
Note that in the case that $\widetilde{\p}_{t,m}$ does not depend on $m$ this definition reduces to that of exponential equivalence. The value of the definition is that if such exponentially good approximations exist and $(\widetilde{\p}_{t,m})_{t\in(0,t_0)}$ satisfies an LDP for each $m$, one can deduce a \emph{weak} LDP for $(\p_t)$.
\begin{prop}\label{prop:4216a}
	\textrm{\cite[Thm~4.2.16(a)]{dz}} Suppose that $((\widetilde{\p}_{t,m}))_{m\in \mathbb{N}}$ are exponentially good approximations to $(\p_t)$ and that, for each $m\in\mathbb{N}$, $(\widetilde{\p}_{t,m})_{t\in(0,t_0)}$ satisfies the LDP with speed $f(t)$ and rate function $I_m$. Then $(\p_t)$ satisfies the weak LDP with speed $f(t)$ and rate function
	\begin{equation*}
		I(x) \coloneqq \sup_{\delta>0} \, \liminf_{m\to\infty} \, \inf_{d(y,x)<\delta} I_m(y).
	\end{equation*}
\end{prop}
If $\widetilde{\p}_{t,m}$ does not depend on $m$ then lower semicontinuity of $I_m$ implies that $I=I_m$, so the LDP for one family implies a weak LDP for any exponentially equivalent family. This can be upgraded to the full LDP if the rate function is good (see~\cite[Thm~4.2.16(b)]{dz} for details). We will later combine the result on exponentially good approximations with the contraction principle, aided by the following lemma: 
\begin{lemma}\label{lem:exp-good-cty}
Let $(\mathcal{X},d)$, $(\p_t)$, $f$, $X_{t,m}$ and $\widetilde{X}_{t,m}$ be as in Definition~\ref{defn:exp-good}, and suppose further that the family $(\p_t)$ is exponentially tight. Let $g$ be a continuous map from $\mathcal{X}$ to another metric space $(\mathcal{Y},d')$. Then the laws of $g(\widetilde{X}_{t,m})$ are exponentially good approximations to the laws $(\p_t\circ g^{-1})$.
\end{lemma}
\begin{proof}
	Given $C\in(0,\infty)$, by exponential tightness there is a compact set $K\subseteq \mathcal{X}$ such that
	\begin{equation*}
		\limsup_{t\to 0}\frac{1}{f(t)} \log \p_t[K^c ] < -C.
	\end{equation*}
	Next fix $\ve>0$. Since $K$ is compact and $g$ is continuous on $\mathcal{X}$, there exists $\delta>0$ such that $d'(g(x_1),g(x_2))\le\ve$ whenever $x_1\in K$ and $x_2\in\mathcal{X}$ are such that $d(x_1,x_2)\le \delta$. Thus,
	\begin{align*}
		&\limsup_{t\to 0} \frac{1}{f(t)} \log \Q_{t,m} [ d'(g(X_{t,m}),g(\widetilde{X}_{t,m})) > \ve  ] \\
		&\le \limsup_{t\to 0} \frac{1}{f(t)} \left[\log 2+\max \left\{  \log \Q_{t,m} [d(X_{t,m},\widetilde{X}_{t,m}) > \delta], \log \p_t[K^c ]  \right\}\right] < -C
	\end{align*}
	for $m$ sufficiently large (since the $\p_{t,m}$ are exponentially good approximations). Since $C$ and $\ve$ were arbitrary this completes the proof.
\end{proof}
The last method we will mention for transforming LDPs is \emph{Varadhan's lemma}, which originally appeared in~\cite{varadhan-lemma}. We use the statement from~\cite[Thm~4.3.1]{dz}.
\begin{prop}[Varadhan's lemma]
	Let $\mathcal{X}$ be a metric space (or any regular Hausdorff space) and let $(X_t)$ be a family of $\mathcal{X}$-valued random variables whose laws $(\p_t)$ satisfy the LDP with speed $f(t)$ and good rate function $I$. Let $g\colon \mathcal{X}\to\R$ be continuous. Write $\E_t$ for expectation w.r.t.\ $\p_t$. Suppose \emph{either} the tail condition
	\begin{equation*}
		\lim_{M\to\infty}\, \limsup_{t\to 0}\, \frac{1}{f(t)} \log \E_t [\exp (g(Z_t)/t) \mathbf{1}_{g(Z_t)\ge M} ] = -\infty
	\end{equation*}
\emph{or} the moment condition (for some $a>1$)
\begin{equation*}
	\limsup_{t\to 0} \frac{1}{f(t)} \log \E_t [\exp (ag(X_t)/t) ] <\infty. 
\end{equation*}
Then
\begin{equation}\label{eq:varadhan}
	\lim_{t\to 0} \frac{1}{f(t)} \log \E_t [\exp (g(X_t)/t) ] = \sup_{x\in\mathcal{X}} (g(x)-I(x)).
\end{equation}
\end{prop}
The result is proven by showing inequalities in both directions between the two sides of (\ref{eq:varadhan}). Following the proofs of these inequalities but including the indicator of an open or closed set in the expectation, one in fact deduces the LDP for the shifted measures $(\widetilde{\p}^g_t)$ given by 
\begin{equation*}
	\frac{ d\widetilde{\p}^g_t }{\p_t} = \frac{ \exp (g(\cdot)/t) }{\E_t [\exp (g(X_t)/t] }
\end{equation*}
from that for $(\p_t)$; the LDP for $(\widetilde{\p}^g_t)$ has rate function $I(\cdot)-g(\cdot)-\inf_{x\in\mathcal{X}}(I(x)-g(x))$.
\subsection{Gaussian multiplicative chaos}\label{sub:gmc}
We first briefly recall the definition of the GFF. In GFF contexts we will usually write $H^k$ instead of $W^{k,2}$ for Sobolev Hilbert spaces.
\begin{defn}
	Let $D \subset \C$ be a bounded simply connected domain with smooth boundary, and let $e_k$ be an orthonormal basis for the Hilbert space given by $H^1(D)/\R$ with the \textbf{Dirichlet inner product}$$(f,g)_\nabla = \frac{1}{\pi}\int_D \nabla f\cdot \nabla g,$$which can be obtained as the closure of the space of smooth functions in $D$ under the associated norm. (Note that this bilinear form only becomes positive definite once one quotients out by constants.) The \textbf{Neumann Gaussian free field} on $D$ is the random object defined by the sum
	\begin{equation*}
		h^N = \sum_{k=1}^\infty \alpha_k e_k
	\end{equation*}
	where the $\alpha_k$ are independent $N(0,1)$ variables.
\end{defn}
The sum converges almost surely both in $\dot{H}^{-s}(D)\coloneqq H^{-s}(D)/\R$ for each $s>0$ and in the space of distributions on $D$ modulo constants (i.e., continuous linear functionals on the space of test functions $f$ with $\int_D f=0$, equipped with the topology of weak-$*$ convergence). The space $H^1(D)/\R$ admits an orthogonal decomposition into the space of $H^1$ harmonic functions in $D$ and the space $H^1_0(D)$ obtained as the closure of the smooth functions with \emph{compact support} in $D$. The former space is isomorphic to $\dot{H}^{1/2}(\partial D) \coloneqq H^{1/2}(\partial D)/\R$ via passing to boundary values, by a version of the trace theorem for Sobolev spaces, e.g.~\cite[Chap.~VII,~Thm~1]{jonsson-wallin}; the inverse of this isomorphism is given by harmonic extension. One can thus consider the \textbf{trace of the GFF on $\partial D$} obtained as
\begin{equation*}
	\sum_{k=1}^\infty \alpha_k f_k
\end{equation*}
where the $f_k$ form an orthonormal basis of $\dot{H}^{1/2}(\partial D)$. The trace isomorphism is in fact an isometry when $D=\D$, up to a multiplicative constant which, since we have not yet defined the norm on $\dot{H}^{1/2}(\partial D)$, we will take this opportunity to fix conveniently. Indeed, the well-known \textbf{Douglas integral}~\cite{douglas} gives that when $F$ is the harmonic extension to $\D$ of the function $f$ on $\sone$, we have
\begin{equation*}
\|F\|^2_\nabla = \frac{1}{\pi}	\int_{\D} |\nabla F(z)|^2\, dz = \frac{1}{2\pi^2} \int_0^{2\pi} \int_0^{2\pi} \frac{ (f(e^{i\theta})-f(e^{i\chi}))^2 }{|e^{i\theta}-e^{i\chi}|^2 }\, d\theta \, d\chi,  
\end{equation*}
so we will take the right-hand side as the definition of the squared $\dot{H}^{1/2}(\sone)$ norm of $f$ (this is the Gagliardo--Slobodeckij definition of the Sobolev space $\dot{H}^{1/2}(\sone)$). Note that this norm is invariant under translation by additive constant, so it is only a bona fide norm after quotienting by $\R$. 

In general, it is convenient to expand the GFF on $D$ in an eigenbasis of the Laplacian, since one can then orthogonalize in $L^2$; an orthogonal eigenbasis in the case of $\D$ is given by functions whose traces on $\sone$ are multiples of $e^{i\theta}  \mapsto \cos(k\theta)$ and $e^{i\theta}\mapsto \sin(k\theta)$ for $k\ge 1$. Extending these traces harmonically to the disk gives the functions $(z^k+\overline{z}^k)/2$ and $(z^k-\overline{z}^k)/(2i)$. We can compute that $\|z^k+\overline{z}^k\|_\nabla^2 = \|z^k-\overline{z}^k\|_\nabla^2 = 4k$, so we can write the trace of the Neumann GFF on $\sone$ as
\begin{equation*}
	h^N(e^{i\theta}) =	\sum_{k=1}^\infty \beta_{k,1} \frac{\cos(k\theta)}{\sqrt{k}} + \beta_{k,2}  \frac{\sin(k\theta)}{\sqrt{k}}
\end{equation*}
where the $\beta_{k,1}$ and $\beta_{k,2}$ are independent $N(0,1)$. Note that the series is an ordinary Fourier expansion. For general $s\in\R$ we will write
\begin{equation*}
	\dot{H}^s(\sone) = \left\{ u = \sum_{k=1}^\infty c_{k,1} \frac{\cos(k\theta)}{k^s} +  c_{k,2} \frac{\sin(k\theta)}{k^s}: \|u\|_{\dot{H}^s(\sone)}^2 \coloneqq \sum_{k=1}^\infty (c_{k,1}^2+c_{k,2}^2) <\infty \right\}.
\end{equation*}
Computing the covariance of this GFF trace at $e^{i\theta}$ and $e^{i\chi}$ gives $-\log|e^{i\theta}-e^{i\chi}|$. In keeping with the literature on Liouville quantum gravity, we will actually consider a field on the circle whose covariance is given by $-2\log|e^{i\theta}-e^{i\chi}|$, so we will multiply the trace of the GFF on $\sone$ by $\sqrt{2}$ to obtain what, as in~\cite{fs-welding}, we will call the \textbf{log-correlated Gaussian field} (LGF) on $\sone$. We will usually denote this simply by $h$. The Fourier series is given by
\begin{equation}\label{eq:lgf}
h(e^{i\theta}) =	\sum_{k=1}^\infty \alpha_{k,1} \frac{\cos(k\theta)}{\sqrt{k}} + \alpha_{k,2}  \frac{\sin(k\theta)}{\sqrt{k}}
\end{equation}
where now the $\alpha_{k,1}$ and $\alpha_{k,2}$ are independent $N(0,2)$ variables. This series for $h$ almost surely converges simultaneously in each Sobolev space of negative exponent, which allows us to apply Gross's theory of \emph{abstract Wiener spaces} (\cite{gross}; see also~\cite{gffm}). To see what this means, note that if $u_1, \ldots, u_n$ are orthonormal in $\dot{H}^{1/2}(\sone)$, then the series for $(u_1,h/\sqrt{2})_{H^{1/2}},\ldots,(u_n,h/\sqrt{2})_{H^{1/2}}$ converge almost surely, and for each Borel set $A\subseteq \R^n$ we have
\begin{equation}\label{eq:abs-wiener}
	\p[((u_1,h/\sqrt{2})_{H^{1/2}},\ldots,(u_n,h/\sqrt{2})_{H^{1/2}})\in A  ] = \frac{1}{(2\pi)^{n/2}} \int_A e^{-(x_1+\cdots+x_n)^2/2}\, dx_1\,\cdots\, dx_n.
\end{equation} 
This is easy to see by examining the Fourier series for $h$, and can be restated as saying that any projection of $h/\sqrt{2}$ onto a finite-dimensional subspace of $\dot{H}^{1/2}(\sone)$ is a standard Gaussian. It should be noted, though, that it is \emph{not} almost sure that the series defining $(u,h/\sqrt{2})_{H^{1/2}}$ converge simultaneously for \emph{all} $u\in\dot{H}^{1/2}(\sone)$. 

More generally, given a Hilbert space $H$ and a Banach space $B$ into which $H$ embeds continuously and densely, note that given any element $T$ of the dual $B^*$ of $B$, the restriction of $T$ to $H$ is continuous in the (stronger) norm on $H$, and thus has a Riesz representative in $H$; thus we have an embedding of $B^*$ into $H$. If $\mu$ is a Borel measure on $B$, we say that the triple $(H, B, \mu)$ is an \textbf{abstract Wiener space} if, for a $B$-valued random vector with law $\mu$, all projections onto finite-dimensional subspaces of this embedded $B^*$ are standard Gaussians. The above argument gives that if $s>0$ and $\mu$ is the law of $h/\sqrt{2}$ as an element of $H^{-s}(\sone)/\R$, then $(\dot{H}^{1/2}(\sone),\dot{H}^{-s}(\sone),\mu)$ is an abstract Wiener space. In this case, if we write $T(\cos(k\theta))=t_{k,1}$ and $T(\sin(k\theta))=t_{k,2}$, then the condition for $T$ to extend linearly to an element of $\dot{H}^{-s}(\sone)^*$ is that$$\sum_{k=1}^\infty k^{2s}(t_{k,1}^2+t_{k,2}^2)<\infty,$$in which case the Riesz representative of $T$ in $\dot{H}^{-s}(\sone)$ is$$\sum_{k=1}^\infty t_{k,1} \cos(k\theta)k^s + t_{k,2}\sin(k\theta)k^s,$$and that in $\dot{H}^{1/2}(\sone)$ is$$\sum_{k=1}^\infty t_{k,1} \frac{\cos(k\theta)}{\sqrt{k}} + t_{k,2}\frac{\sin(k\theta)}{\sqrt{k}},$$so that the image of $\dot{H}^{-s}(\sone)^*$ under the embedding into $\dot{H}^{1/2}(\sone)$ is the subspace $\dot{H}^{(1+s)/2}(\sone)$.

Although for any infinite-dimensional separable Hilbert space $H$ one can construct an abstract Wiener space $(H, B, \mu)$ (obviously, since all such $H$ are isometrically isomorphic), the measure $\mu$ really lives on $B$ -- we always have $\mu(H)=0$ -- and the choice of $B$ is not unique. In fact, one can always find a subspace $B_0$ such that $H \subsetneq B_0 \subsetneq B$ and $\mu(B_0)=1$, and a norm on $B_0$ stronger than the one inherited from $B$, so that the inclusion $B_0 \hookrightarrow B$ is continuous, under which $(H, B_0, \mu|_{B_0})$ is itself an abstract Wiener space; in particular, this asserts that $\mu|_{B_0}$ is a Borel measure on $B_0$, implying that $B_0$ is measurable w.r.t.\ the norm on $B$~\cite[Cor~4.1.19]{stroock}.

If $(H,B,\mu)$ is an abstract Wiener space, then a version~\cite[Thm~3.3.5]{stroock} of the Cameron--Martin theorem holds, in that if $T_u\colon B\to B$ is given by translation $x\mapsto x+u$ where $u\in H$, then $(T_u)_\star \mu$ and $\mu$ are mutually absolutely continuous, with Radon--Nikodym derivative
\begin{equation*}
	\frac{d(T_u)_\star \mu}{d\mu}(x) = \exp \left( \langle x,u\rangle_H - \frac{1}{2}\|u\|^2_H \right).
\end{equation*}
Moreover, a version of Schilder's theorem due to Donsker and Varadhan~\cite{dv-aws} applies to any abstract Wiener space (see also~\cite[Thm~4.1.12]{stroock}). In our case, this says that if $h$ is the LGF and $s>0$, then the laws of $\frac{\gamma}{2}h$ satisfy the LDP in $\dot{H}^{-s}(\sone)$ with speed $1/\gamma^2$ and good rate function given by $\|\cdot\|^2_{\dot{H}^{1/2}(\sone)}$.

On the unit disc (or indeed on other domains with sufficiently nice boundary) one can construct~\cite{elementary-gmc} the \textbf{$\gamma$-LQG area} and \textbf{$\gamma$-LQG boundary length} associated to $\mathbf{h} = \sqrt{2}h^N$ (whose trace on $\sone$ is $h$), as limits
\begin{align*}
	e^{\gamma \mathbf{h}(z)} \, dz &= \lim_{\ve_n\downarrow 0} e^{\gamma \mathbf{h}_{\ve_n}(e^{i\theta})-\frac{\gamma^2}{2} \E[\mathbf{h}_{\ve_n}(e^{i\theta})^2] }\, d\theta, \\
	e^{\frac{\gamma}{2} h(e^{i\theta})} \, d\theta &= \lim_{\ve_n\downarrow 0} e^{\frac{\gamma}{2}\mathbf{h}_{\ve_n}(e^{i\theta})-\frac{\gamma^2}{8} \E[\mathbf{h}_{\ve_n}(e^{i\theta})^2] }\, d\theta,
\end{align*}
where the limits exist in probability with respect to the topology of weak convergence of measures, and $\mathbf{h}_{\ve_n}$ is an appropriate approximation to $\mathbf{h}$. This is an example of the more general theory of \emph{Gaussian multiplicative chaos} (GMC), so we will often refer to the LQG boundary length measure as a GMC measure. Though there are many possible choices for the approximation scheme, for us it is most convenient to use the Fourier truncations of the LGF $h$ to define the boundary length measure; we explain this further in \S\ref{sub:approx}. In two dimensions, it is often more convenient to define $\mathbf{h}_\ve(e^{i\theta})$ as the average of $\mathbf{h}$ over a set at scale $\ve$ centred at $e^{i\theta}$, typically a circle of radius $\ve$ (for the LQG measure in the bulk) or its intersection with the domain (for the boundary measure). The construction of LQG boundary length also works for a field defined just on the domain boundary, after harmonically extending it to the interior.

In general these GMC measures are not preserved by conformal maps, since the GFF is conformally invariant whereas the Lebesgue measure against which we integrate is not. Given two domains $D$, $\widetilde{D}$ with (say) smooth boundaries, and a field $h_D$ in $D$, the $\gamma$-LQG boundary length associated to $h_D$ on $\partial D$ pushes forward under a conformal map $f\colon D\to \widetilde{D}$ to the $\gamma$-LQG boundary length associated to the field $\widetilde{h}$ in $\widetilde{D}$ given by
\begin{equation}\label{eq:coord-change}
	\widetilde{h} = h_D \circ f^{-1} + Q \log |(f^{-1})'|
\end{equation} 
where $Q=2/\gamma+\gamma/2$. (The term $\frac{2}{\gamma} \log |(f^{-1})'|$ is what would appear if the field $h_D$ were smooth, in that after multiplying by $\gamma/2$ and exponentiating we recover the Jacobian for the coordinate change. However, the extra term $\frac{\gamma}{2} \log |(f^{-1})'|$ appears because of the regularization: the scale $\ve$ in $D$ has been transformed into the scale $\ve|f'|$ in $\widetilde{D}$.) We can consider the $(D,h_D)$ and $(\widetilde{D},\widetilde{h})$ above as being the same surface, with the same LQG areas, but different choices of coordinates. Indeed, we will define an equivalence relation by saying that $(D,h_D)$ and $(\widetilde{D},\widetilde{h})$ are equivalent if they are related by the existence of a conformal map $f\colon D\to \widetilde{D}$ for which (\ref{eq:coord-change}) holds, and call an equivalence class under this relation a \textbf{quantum surface}.
\subsection{Loewner energy and electrical thickness}\label{sub:loewner}
The definition of loop Loewner energy that we will use is the one given by~\cite[Thm~8.1]{wang-equiv}. For a Jordan curve $\eta\subset\C$, let $\Omega$ and $\Omega^*$ be the two components of $\C\setminus \eta$, and fix conformal maps $f\colon \D\to \Omega$ and $g\colon \C\setminus\overline{\D}\to \Omega^*$, with $g(\infty)\coloneqq \lim_{z\to\infty} g(z)=\infty$. Then we define the \textbf{loop Loewner energy} of $\eta$ as
\begin{equation}\label{eq:lle}
	I_L(\eta) = \frac{1}{\pi}\int_\D \left| \frac{f''(z)}{f'(z)} \right|^2 \, dz + \frac{1}{\pi}\int_{\C\setminus\overline{\D}} \left| \frac{g''(z)}{g'(z)} \right|^2 \, dz - 4\log\frac{|g'(\infty)|}{|f'(0)|}.
\end{equation}
Here $g'(\infty)$ is defined as $\lim_{z\to\infty} g'(z)$. Multiplying the above display by $\pi$ one obtains the formula for Takhtajan and Teo's~\cite{tt} \textbf{universal Liouville action}, which one can calculate~\cite[Lemma~2.3.4]{tt} does not depend on the choice of the Riemann maps $f$ and $g$, respectively determined up to a M\"obius map fixing the disc and a rotation; moreover, the Loewner energy is M\"obius-invariant. Finiteness of the loop Loewner energy, which~\cite[Thm~2.1.12]{tt} is equivalent to finiteness of either integral in (\ref{eq:lle}), holds precisely for the \textbf{Weil--Petersson curves}, those given by a conformal welding for which the welding homeomorphism $\varphi$ is absolutely continuous and satisfies $\log |\varphi'|\in H^{1/2}(\sone)$ (many other characterizations are known; see~\cite{bishop-geo,bishop-fun}). The relationship to the \emph{chordal Loewner energy}, defined for a curve joining two boundary points of a proper domain as the Dirichlet energy of its Loewner driving function, is that one can obtain the Loewner energy of a loop by cutting out a small portion to get a slit domain, taking the chordal Loewner energy of the remaining part of the loop within this slit domain, and taking a limit as the cut portion shrinks to a point; the fact that these two definitions agree is~\cite[Thm~8.1]{wang-equiv}.

Another quantity that will appear in our rate functions for loops is the \textbf{electrical thickness}, defined for a loop $\eta$ that separates $0$ and $\infty$ by
\begin{equation*}
	\vartheta(\eta)=\log\frac{|g'(\infty)|}{|f'(0)|},
\end{equation*}
where the Riemann map $f$ is chosen to fix 0 (making it unique up to composition on the right by a rotation, rather than an arbitrary M\"obius automorphism of the disc). While electrical thickness is not M\"obius-invariant, it is evidently scale-invariant. Unlike the Loewner energy, electrical thickness is always finite, though both quantities can be seen as measuring the extent to which a loop fails to be circular. Indeed, $\vartheta(\eta)\ge 0$, with equality if and only if $\eta$ is a circle centred at 0 (a consequence of the generalized Grunsky inequality; see~\cite[Remark~2.2.2]{tt}). From this it is readily seen, by using (\ref{eq:lle}) after translating $\eta$ so that $f$ fixes 0, that $I_L(\eta)=0$ if and only if $\eta$ is a circle. Note that the Loewner energy vanishes at \emph{all} circles (since it is M\"obius invariant, it has to be equal for all circles), whereas electrical thickness can vary under M\"obius maps moving either of the marked points at 0 and $\infty$, and in particular is non-zero for circles not centred at 0.
\subsection{SLE loop measure}
The general construction of the \emph{$\mathrm{SLE}_\kappa$ loop measure} for $\kappa\in(0,8)$ is due to Zhan~\cite{Zhan_2020}. Given two marked points $z,w\in\C$, one can make sense of an ``$\mathrm{SLE}_\kappa$ loop through $z$ and $w$'' (a \emph{two-sided whole-plane $\mathrm{SLE}_\kappa$}) by first sampling a certain whole-plane variant of $\mathrm{SLE}_\kappa$ from $z$ to $w$, then sampling an ordinary chordal $\mathrm{SLE}_\kappa$ from $w$ to $z$ in the remaining domain. This loop's law (which \emph{is} a probability measure) is characterized by the property that when one conditions on any subarc, the remaining arc is a chordal $\mathrm{SLE}_\kappa$ in the remaining domain. In order to produce the unrooted loop measure, one first ``samples'' $z,w$ from the product Lebesgue measure weighted by $|z-w|^{-2(1-\kappa/8)}$ (an infinite measure), then samples a two-sided whole-plane $\mathrm{SLE}_\kappa$ from $z$ to $w$, then weights the resulting measure by the inverse square of the $1+\kappa/8$-dimensional Minkowski content of the loop and forgets the marked points.

For $\kappa\in(0,4]$, the $\mathrm{SLE}_\kappa$ loop measure $\mu^\kappa$ is~\cite[Thm~5.1]{Zhan_2020} a \emph{Malliavin--Kontsevich--Suhov loop measure}, meaning that there is a family of laws $\mu^\kappa_D$, one for each simply connected proper subdomain $D\subset \C$, obtained by weighting the restriction of $\mu^\kappa$ to loops that stay in $D$ by an appropriate Radon--Nikodym derivative, such that for any conformal map $f\colon D\to D'$ between simply connected proper domains, the pushforward of $\mu^\kappa_D$ by $f$ is equal to $\mu^\kappa_{D'}$. (The Radon--Nikodym derivative is defined in terms of the Brownian loop measure and a parameter called the \emph{central charge}; the simplest case, where $\kappa=8/3$, corresponds to central charge 0, which makes the Radon--Nikodym derivative constantly equal to 1.) Indeed, the MKS property characterizes the $\mathrm{SLE}_\kappa$ loop measure for $\kappa\in(0,4]$~\cite[Thm~1.3]{bj-mks}.

We note also that a related notion of SLE-type loops is given by the \emph{conformal loop ensemble} (CLE), a law on countable collections of non-crossing $\mathrm{SLE}_\kappa$-type loops defined in the range $\kappa\in(8/3,8)$. One can construct an infinite measure on such loops as the law of the loop obtained by sampling a whole-plane CLE $\Gamma$ and then choosing a loop from the counting measure on $\Gamma$; this measure was shown in~\cite[Thm~1.1]{acsw} to be a multiple of Zhan's $\text{SLE}_\kappa$ loop measure for all $\kappa\in(8/3,8)$. However, this construction does not work in the $\kappa\downarrow 0$ regime (at the endpoint $\kappa=8/3$ the CLE becomes almost surely empty), so it has no direct relevance here.
\subsection{Conformal welding}\label{sub:cw}
Given a homeomorphism $\varphi\colon \sone\to\sone$, the problem of \textbf{conformal welding} is that of finding a Jordan curve $\eta$ and conformal maps $f\colon \D\to\Omega$ and $g\colon \widehat{\C}\setminus\overline{\D}\to\Omega^*$, where $\Omega$ and $\Omega^*$ are respectively the bounded and unbounded components of $\widehat{\C}\setminus\eta$, such that the continuous extensions of $f$ and $g$ to $\sone$ satisfy $g^{-1}\circ f=\varphi$. (Such extensions always exist for conformal maps between Jordan domains, a result of Carath\'{e}odory.) The maps $f$ and $g$ are known as the \textbf{welding maps} and $\varphi$ as the \textbf{welding homeomorphism}; the curve $\eta$ is the \textbf{welding interface}. 

If $\mu$ is a probability measure on $\sone$, then provided $\mu$ is atomless and gives positive measure to each interval of positive length, its ``distribution function'', given by sending $e^{2\pi it}$ to the exponential of $2\pi i$ times the $\mu$-measure of the anticlockwise arc from $1$ to $e^{2\pi it}$, is a sense-preserving homeomorphism $\varphi_\mu$ of $\sone$ that fixes 1; if $\mu$ has a density $e^f$ then $\varphi_\mu$ is given by (\ref{eq:varphi}). If $\mu$ and~$\nu$ are two such measures, solving the welding problem for the welding homeomorphism $\varphi_\nu^{-1}\circ \varphi_\mu$ gives a welding interface $\eta$ such that the pushforward of $\varphi_\mu$ by $f$ equals the pushforward of $\varphi_\nu$ by~$g$. This differs from the classical welding problem in that there are two givens ($\mu$ and $\nu$) rather than one, and we end up with not only the interface $\eta$ but also the common pushforward measure on $\eta$. The paper~\cite{kms} considers the case where $\mu$ and $\nu$ are GMC measures, producing an SLE-type loop as the interface $\eta$; a finite-energy analogue is given by the work~\cite{vw-interplay}, where the measures have densities proportional to $e^u$ and $e^v$ where $u,v\in \dot{H}^{1/2}(\sone)$ (illustrated in Figure~\ref{fig:welding} in the introduction).

Both existence and uniqueness of welding solutions are in general intricate questions, with no simple necessary and sufficient conditions known. (If $f$, $g$ constitute a welding solution then so do $m\circ f$, $m\circ g$ for any M\"obius map $m$, so ``uniqueness'' means uniqueness up to such compositions.) 

A simple case in which existence is guaranteed, treated in~\cite[\S1]{hamilton}, is when $\varphi$ extends to a conformal map $\Phi$ on a neighbourhood $A$ of $\sone$. In this case, one can glue together $\overline{\D}$ and $\widehat{\C}\setminus\D$ by identifying $z\in\sone\subset\overline{\D}$ with $\varphi(z)\in\sone\subset\widehat{\C}\setminus\D$, to obtain a sphere-homeomorphic surface $\mathcal{S}$; using $\Phi$ on $A$ together with the identity maps on $\D$ and $\widehat{\C}\setminus\overline{\D}$ as charts endows $\mathcal{S}$ with a Riemann surface structure, which by the uniformization theorem must be conformally equivalent to the usual Riemann sphere $\widehat{\C}$. Composing with this conformal equivalence, we find that the charts become two welding maps for $\varphi$ and a conformal map from $A$ to a neighbourhood of the welding interface. In other words, if $\varphi$ extends to a conformal map, then there exists a welding solution for which the welding interface is an \textbf{analytic} Jordan curve, i.e.\ an image of the unit circle under a conformal map of a neighbourhood.

For $M\in[1,\infty)$, we say that a homeomorphism $\varphi:\sone\to\sone$ is \textbf{$M$-quasisymmetric} if $|\varphi(I_1)|/|\varphi(I_2)|\le M$ whenever $I_1, I_2\subset \sone$ are two arcs of the same length with an endpoint in common. A fundamental result in the theory of conformal weldings, due to Pfluger~\cite{pfluger}, states that the welding problem is solvable for every quasisymmetric map. We say also, for $M'\in[1,\infty)$, that $\varphi$ is \textbf{$M'$-quasim\"obius} if a similar inequality holds for cross-ratios, i.e.\ $[\varphi(a),\varphi(b);\varphi(c),\varphi(d)]\le M'[a,b;c,d]$. A circle homeomorphism is quasisymmetric if and only if it is quasim\"obius.

In the cases of interest to us, uniqueness is guaranteed by \textbf{conformal removability} of the welding interface $\eta$, meaning that any continuous map $\widehat{\C}\to\widehat{\C}$ that is conformal off $\eta$ is a M\"obius map. To see that this suffices for uniqueness, observe that if $\widetilde{f}$, $\widetilde{g}$ were another welding solution for $\varphi$, then the maps defined by $\widetilde{f}\circ f^{-1}$ on $\Omega$ and $\widetilde{g}\circ g^{-1}$ on $\Omega^*$ would extend to a continuous map $\widehat{\C}\to\widehat{\C}$ (because of the equality of $\widetilde{g}^{-1}\circ\widetilde{f}$ and $g^{-1}\circ f$ on $\eta$), which would be conformal off $\eta$ and thus a M\"obius map.

A sufficient condition for $\eta$ to be conformally removable is~\cite[Cor.~2]{JS_removability} that $\Omega$ is a \textbf{H\"older domain}, i.e.\ that the extensions of $f$ and $g$ to the closures of their domains are H\"older continuous. This is the case for complementary domains of $\mathrm{SLE}_\kappa$-type curves with $\kappa<4$, as shown in~\cite[Thm~5.2]{rohde} (though the solution of the welding problem for GMC in~\cite{kms} provides the requisite H\"older continuity without showing that the interface is SLE). In particular, if a solution exists for which the welding interface is analytic, that solution is unique.
\subsection{The Beltrami equation}\label{sub:beltrami}
Let $F$ be an orientation-preserving homeomorphism between planar domains and suppose $F$ is differentiable almost everywhere, with Wirtinger derivatives $\partial_z F = \frac{1}{2}(\partial_x F -i\partial_y F)$ and $\partial_{\overline{z}} F = \frac{1}{2}(\partial_x F +i\partial_y F)$. Then, since $F$ is orientation-preserving, the Jacobian $J(z,F) = |\partial_z F|^2-|\partial_{\overline{z}} F|^2$ is non-negative almost everywhere. Thus, we can write the almost everywhere equality $\partial_{\overline{z}} F = \mu_F \partial_zF$, where the \textbf{Beltrami coefficient} $\mu_F$ of $F$ has absolute value at most 1; this is called the \textbf{Beltrami equation} with coefficient $\mu_F$. We also define the \textbf{distortion} of $F$ as$$K_F = \frac{1+|\mu_F|}{1-|\mu_F|} = \frac{|\partial_z F|+|\partial_{\overline{z}}F|}{|\partial_z F|-|\partial_{\overline{z}}F|}.$$It is straightforward to check that at points of differentiability the operator norm of $DF(z)$ is $|DF(z)|=|\partial_z F|+|\partial_{\overline{z}}F|$, so almost everywhere we have
\begin{equation}\label{eq:kj}
|DF(z)|^2=K_F J(z,F). 
\end{equation}Note that $\|K_F\|_\infty<\infty$ if and only if $\|\mu_f\|_\infty<1$ (whereas the non-strict versions of these inequalities always hold). We say that $F$ is \textbf{$K$-quasiconformal} if $\|K_F\|_\infty \le K$. Moreover, $\mu_F=0$ is equivalent to the Cauchy--Riemann equations; assuming $F\in W^{1,1}_\text{loc}$, an argument via Weyl's lemma shows that $\mu_F=0$ almost everywhere implies that the real and imaginary parts of $F$ are harmonic, so $F$ is conformal. Moreover, if $F$ is a quasiconformal map between Jordan domains, then a version~\cite[Thm~I.8.2]{lehto-virtanen} of Carath\'eodory's theorem holds, i.e.\ $F$ extends continuously to the boundaries.

Suppose $u,v$ are functions on $\sone$ and $\varphi_u$, $\varphi_v$ are homeomorphisms of $\sone$ corresponding to the probability measures whose densities are proportional to $e^u$ and $e^v$ respectively, as in the previous subsection. One way to solve the previously mentioned welding problem is via the Beltrami equation: first extend $\varphi_u$ and $\varphi_v$ in some way to almost everywhere differentiable homeomorphisms $\Phi_u\colon \overline{\D}\to\overline{\D}$ and $\Phi_v\colon\C\setminus\D\to\C\setminus\D$, then attempt to solve the Beltrami equation with coefficient given by
\begin{equation*}
	\mu = \begin{cases} \mu_{\Phi_u^{-1}}(z) & z\in \D, \\
	\mu_{\Phi_v^{-1}}(z) & z \in \C\setminus\overline{\D}.
	\end{cases}
\end{equation*}
If we can find a $W^{1,1}_\text{loc}$ orientation-preserving homeomorphism $F\colon \C\to\C$ with Beltrami coefficient~$\mu$, then we can try computing the Beltrami coefficients of the homeomorphisms $f\coloneqq F\circ \Phi_u$ defined on $\overline{\D}$ and $g\coloneqq F\circ \Phi_v$ defined on $\C\setminus\D$. Firstly, as a $W^{1,1}_\text{loc}$ homeomorphism, $F$ is differentiable almost everywhere~\cite[Cor.~3.3.3]{aim}. Assuming that $\Phi_u$ and $\Phi_v$ take sets of measure zero to sets of measure zero, and that their inverses are continuously differentiable almost everywhere, we can compute via the chain rule that $f$ and $g$ each have Beltrami coefficient zero almost everywhere and are thus conformal. Since the restriction of $F$ to $\sone$ agrees with both $f\circ \varphi_u^{-1}$ and $g\circ \varphi_v^{-1}$, these Riemann maps $f$ and $g$ solve the welding problem.

A convenient choice for the extensions $\Phi_u$ and $\Phi_v$ was given by Beurling and Ahlfors~\cite[Thm~1]{beurling-ahlfors}, whose namesake extension turns an $M$-quasim\"obius circle homeomorphism into a $K$-quasiconformal map $\D\to\D$, where $K$ is bounded in terms of $M$. Conversely, they showed that being $M$-quasim\"obius is necessary for a circle homeomorphism to admit a $K$-quasiconformal extension to $\D$, where $M$ depends only on $K$. Existence and uniqueness for the Beltrami equation are well understood in the case $\|\mu\|_\infty<1$ (see~\cite[Thm~5.1.2]{aim}); in particular, if such a coefficient $\mu$ is compactly supported, then the Beltrami equation is solved by a $K$-quasiconformal self-homeomorphism $F$ of $\C$~\cite[Thm~5.3.2]{aim}, where $K=(1+\|\mu\|_\infty)/(1-\|\mu\|_\infty)$, such that for any other $W^{1,2}_\text{loc}$ solution $G$ on a subdomain $D$, the \emph{Stoilow factorization} $G = H \circ F$ holds, where $H\colon F(D)\to\C$ is holomorphic~\cite[Thm~5.5.1]{aim}. However, since the homeomorphisms arising from GMC are not quasisymmetric, the resulting Beltrami equation falls into the \emph{degenerate} case $\|\mu\|_\infty=1$.

We say that a Jordan curve $\eta$ is a \textbf{$K$-quasicircle} if it is the image of $\sone$ under a $K$-quasiconformal map $F\colon \C\to\C$. From the above we see that any $M$-quasim\"obius circle homeomorphism $\varphi$ admits a welding solution for which the interface is a $K$-quasicircle, where $K$ depends only on $M$. Conversely, if $\eta$ is a $K$-quasicircle and $f\colon \D\to\Omega$, $g\colon \C\setminus\overline{\D}\to\Omega^*$ are welding maps for $\eta$, then setting $\iota(z)=1/\overline{z}$, $\iota\circ g^{-1} \circ F \circ \iota \circ F^{-1} \circ f$ is a self-homeomorphism of $\overline{\D}$, quasiconformal in $\D$, and thus by the Beurling--Ahlfors result restricts to an $M$-quasim\"obius circle homeomorphism, where $M$ is bounded in terms of $K$; note though that on $\sone$ this map agrees with the welding homeomorphism $g^{-1}\circ f$, i.e.\ any welding homeomorphism of a $K$-quasicircle is $M$-quasim\"obius for some $M$ depending only on $K$. This idea was originated by Ahlfors in~\cite{ahlfors-reflections}.
\subsection{Vanishing mean oscillation}
The space $\text{VMO}(\sone)$ of functions of \textbf{vanishing mean oscillation} on $\sone$ is the space of functions~$u$ for which
\begin{equation}\label{eq:vmo}
\sup_{|I|\le a}\frac{1}{|I|^2}\int_I \left| \int_I u(e^{i\theta})-u(e^{i\phi})\, d\phi \right| \, d\theta \to 0
\end{equation}
as $a\downarrow 0$, where $I$ ranges over arcs of $\sone$ and $|I|$ is the arclength of $I$. (The inclusion $H^{1/2}(\sone) \subset \text{VMO}(\sone)$ follows~\cite[Prop.~A.2]{bgp} by applying the Cauchy--Schwarz inequality to the integral defining the $\dot{H}^{1/2}(\sone)$ norm.) Moreover, setting $a=2\pi$ in the expression on the left-hand side of (\ref{eq:vmo}) gives the \textbf{BMO norm}
\begin{equation*}
\|g\|_* =	\sup_I \frac{1}{|I|^2}\int_I \left| \int_I u(e^{i\theta})-u(e^{i\phi})\, d\phi \right|\, d\theta
\end{equation*} 
which is a norm not only on $\text{VMO}(\sone)$ but on the larger space $\text{BMO}(\sone)$ of functions of \textbf{bounded mean oscillation}, i.e.\ those $u$ for which $\|u\|_*<\infty$; the Cauchy--Schwarz argument in fact gives that the inclusion of $H^{1/2}(\sone)$ into $\text{BMO}(\sone)$ is continuous.

We will also need the \textbf{John--Nirenberg inequality}~\cite[Lemma~1]{jn-bmo}. This says that 
\begin{lemma}[John--Nirenberg inequality]
	There are constants $B$, $b>0$ for which the following holds: given an integrable function $u$ on $\sone$, a constant $K>0$ and an arc $I_0\subseteq \sone$ such that
\begin{equation}\label{eq:jn-condition}
	\frac{1}{|I|^2} \int_I \left|\int_I u(e^{i\theta})-u(e^{i\phi})\, d\phi \right| d\theta \le K
\end{equation}
for all subintervals $I$ of $I_0$, we have\footnote{\cite[Lemma~1]{jn-bmo} is stated for $\sigma>0$ and with a strict inequality $>\sigma$ in the definition of the set, but clearly the result remains true when these inequalities are made non-strict.}, for each $\sigma \ge 0$,$$\left| \left\{ e^{i\theta}\in I_0\colon \left| u(e^{i\theta})-\frac{1}{|I_0|}\int_{I_0} u(e^{i\phi})\,d\phi \right| \ge \sigma \right\}\right| \le Be^{-b\sigma/K}|I_0|.$$In particular, if $\int_{\sone} u=0$ and $\|u\|_* \le b/2$, we have
\begin{equation*}
	\int_{\sone} \exp{u(e^{i\theta})}\, d\theta \le 2\pi B \sum_{n=0}^\infty e^{1-n} = 2\pi B e^2/(e-1).
\end{equation*}
\end{lemma}
\subsection{Notation}
We provide a few general pointers now regarding the notation that will be introduced in the coming sections, in the hope that this will prove more useful than dumping all the notation here.

The letter $h$ will as a rule mean the LGF on $\sone$ as defined by (\ref{eq:lgf}), whereas $f$, $g$, $u$, $v$ will usually be deterministic functions. 

As in the LQG literature, we will use $\nu$ to denote LQG boundary length, but will usually write something like $\nu^\gamma \left(\frac{\gamma}{2}h\right)$ rather than, say, $\nu_h$ for what in prior LQG literature would be called the $\gamma$-LQG boundary length measure associated to $h$; it is wise to keep track of the parameter $\gamma$ in the notation since we are going to vary it. The $\gamma$ in the superscript indicates the regularization that we have to apply to define the GMC, but we write $\frac{\gamma}{2}h$ in the argument since this, rather than $h$ or $\gamma h$, is the actual field to which the measure is the corresponding GMC. The point is that, when~$f$ is a sufficiently nice function on $\sone$, the large deviation event that this LQG boundary measure is close to the measure with density $e^f$ (which we denote $\nu^0(f)$ to indicate that no further regularization has been applied) corresponds to the event that $\frac{\gamma}{2}h$ is close to $f$.

It will often be convenient to change coordinates from the circle to the unit interval $[0,1]$ by taking logarithms; in general the resulting function on $[0,1]$ is denoted by adding a hat to the notation for its counterpart on the circle.
\section{Estimates for Gaussian multiplicative chaos on $\sone$}\label{section:gmc}
The aim of this section is to prove large deviations estimates for the homeomorphism of $\sone$ corresponding to $\frac{\gamma}{2}$ times a Gaussian free field as $\gamma\to 0$. First we show that we can recover the chaos homeomorphism $\varphi(u)$ by taking a limit from the partial Fourier sums when $u$ is either in $ H^{1/2}(\sone)$ or a small multiple of the LGF. In the latter case, known moment bounds are seen to imply that the limit exists in the H\"older space $C^{0,\beta}$ (provided $\gamma$ is sufficiently small, say $\gamma < \gamma_0(\beta)$), and that the laws of the GMC homeomorphisms are exponentially tight. Next, as a warmup we obtain an LDP lower bound straightforwardly by considering the effect of Cameron--Martin shifts of the field. The full LDP requires a more refined estimate, for which we use Gross's Gaussian log-Sobolev inequality, showing that the approximations to the GMC homeomorphisms obtained via Fourier truncations are exponentially good.
\subsection{Approximations to multiplicative chaos on $\sone$}\label{sub:approx}
In this subsection we set up the map $\varphi$ from the GFF to the GMC. Since we want to vary $\gamma$ by sending it to 0, it might be said that the definition of $\varphi$ ought to be ``agnostic of'' $\gamma$ rather than taking it as a parameter. This is viable for us because our ultimate normalization by total mass obviates the need to keep track of the exact regularization term, and because we can take advantage of a simplification that occurs in the case of the unit circle which makes the regularization term constant in space for each Fourier truncation.

Write $e(z)=\exp(2\pi iz)$. Given $u\colon \sone \to \R$, write the Fourier series of $u\circ e\colon [0,1]\to\R$ as $$u\circ e(x) = \sum_{k=1}^\infty \frac{1}{\sqrt{k}} (u_{k,1} \cos(2\pi kx) + u_{k,2}\sin(2\pi kx)),$$and write$$(u\circ e)^n(x) = \sum_{k=1}^n \frac{1}{\sqrt{k}} (u_{k,1} \cos(2\pi kx) + u_{k,2}\sin(2\pi kx))$$for its $n$th Fourier sum. Back on the unit circle, define $u^n = (u\circ e)^n \circ e^{-1}$ for the corresponding Fourier truncation. Next define the approximate multiplicative chaoses by
\begin{align*}
	\widehat{\nu}_n^\gamma (u)(t) &= \int_0^t \exp \left( \sum_{k=1}^n \frac{u_{k,1} \cos(2\pi kx) + u_{k,2}\sin(2\pi kx)}{\sqrt{k}} - \frac{\gamma^2}{4} \sum_{k=1}^n \frac{\cos^2(2\pi kx)+\sin^2(2\pi kx)}{k} \right) dx \\
	&= \int_0^t \exp \left( (u\circ e)^n(x) - \frac{\gamma^2}{4}\sum_{k=1}^n \frac{1}{k} \right) \, dx
\end{align*}
and set $\widehat{\varphi}_n^\gamma(u) = \widehat{\nu}_n^\gamma(u) / \widehat{\nu}_n^\gamma(u)(1)$. Observe that, when we replace $u$ by $\frac{\gamma}{2}h$, the $u_{k,j}$ become i.i.d.\ $N(0,\gamma^2/2)$ and therefore the integrand has expectation 1. We set $\varphi_n(u) = e \circ \widehat{\varphi}_n(u) \circ e^{-1}$ (note that this is well-defined because we have normalized by total mass); also we set $\nu_n^\gamma(u)$ to be the \emph{measure} on $\sone$ whose image under $e^{-1}$ has distribution function $\widehat{\nu}_n^\gamma(u)$. Note that we can define all these for any formal Fourier series; the construction of Gaussian multiplicative chaos in~\cite{elementary-gmc} implies that, if $h$ is the Fourier series of the LGF on the circle (i.e.\ the $u_{k,j}$ are independent $N(0,2)$) and $\gamma< 2$, we have at least $\nu_n^\gamma\left(\frac{\gamma}{2}h \right) \to \nu^\gamma\left(\frac{\gamma}{2}h \right)$ weakly and $\widehat{\nu}_n^\gamma\left(\frac{\gamma}{2}h \right) \to \widehat{\nu}^\gamma\left(\frac{\gamma}{2}h \right)$ pointwise, where the former limit is the $\gamma$-LQG boundary length (GMC) measure on $\sone$ associated to $h$ and the latter is the function that takes $t\in[0,1]$ to the $\nu^\gamma\left(\frac{\gamma}{2}h \right)$-measure of the anticlockwise arc from 1 to $e^{2\pi it}$. We will soon see that if $u\in \dot{H}^{1/2}(\sone)$ then we have a similar convergence $\nu^0_n(u)\to \nu^0(u)$ and $\widehat{\nu}^0_n(u)\to \widehat{\nu}^0(u)$, where $\nu^0(u)$ is the measure with density $\exp{f}$ and $\widehat{\nu}^0(u)(t)=\int_0^t \exp{u\circ e}$.

The crucial point is that since $\cos^2(2\pi kx)+\sin^2(2\pi kx)=1$ regardless of $x$, the regularization term can be taken out of the integral in both numerator and denominator and then cancelled. So in fact we just have$$\widehat{\varphi}_n^\gamma(u) = \frac{\int_0^t \exp{(u\circ e)^n(x)}\, dx}{\int_0^1 \exp{(u\circ e)^n(x)}\, dx}$$regardless of $\gamma$, where $(u\circ e)^n$ is given by truncating the Fourier series of $u\circ e$ at the terms in $\cos(2\pi nx)$ and $\sin(2\pi nx)$. Henceforth we will write $\widehat{\varphi}_n(u)$ instead of $\widehat{\varphi}_n^\gamma(u)$; this is an increasing homeomorphism from $[0,1]$ to itself. Note that the map $(u\circ e)^n \mapsto \widehat{\varphi}_n(u)$ is the same as that used to construct the Schwarzian field theory in~\cite{bs} (made rigorous in~\cite{blw-def}, where it is called the \emph{Malliavin--Shavgulidze map}). If $u$ is a trigonometric polynomial then the sequences $\varphi_n(u)$, $\widehat{\varphi}_n(u)$ stabilize to functions that we write respectively as $\varphi(u)$, $\widehat{\varphi}(u)$.
\begin{remark}\label{rem:phi-analytic}
Observe that when $u$ is a trigonometric polynomial then $u$ extends to a holomorphic function on $\C\setminus\{0\}$; therefore $\varphi(u)$ extends to a holomorphic function on a neighbourhood of $\sone$. Moreover, since the derivative of $\varphi(u)$ vanishes nowhere on $\sone$, we can use the inverse function theorem to extend $\varphi(u)^{-1}$ to a holomorphic function on a neighbourhood of $\sone$. Thus, if $v$ is another trigonometric polynomial, then $\varphi(v)^{-1}\circ\varphi(u)$ extends to a conformal map $\Psi$ on a neighbourhood of $\sone$, which as argued in~\S\ref{sub:cw} implies that the unique (up to M\"obius maps) welding solution for $\varphi(v)^{-1}\circ\varphi(u)$ has an analytic curve as its welding interface. 
\end{remark} 
Our aim is now to justify the $\gamma$-independent definition $\varphi(u)=\lim_{n\to\infty} \varphi_n(u)$ of the chaos homeomorphism associated to $u$. Namely, we will establish that this limit exists in the sense of the H\"{o}lder norm $\|\cdot\|_{C^{0,\beta}}$ when either when $u\in H^{1/2}(\sone)$ or almost surely when $u=\frac{\gamma}{2}h$ where $\gamma < \gamma_0(\beta)$, and that the limit is given by normalizing, respectively, the integral of $e^u$ or the distribution function of the GMC measure.

We first check that the $\widehat{\varphi}_n(u)$ converge in H\"{o}lder norm to the appropriate limit when $u\in H^{1/2}(\sone)$, which will later be useful for approximating a curve with welding homeomorphism $\varphi(u)$ by analytic curves corresponding to the $\varphi_n(u)$. Note that, since functions in $H^{1/2}$ need not be continuous, the limit need not be continuously differentiable and so we cannot obtain convergence in $C^1$. 
\begin{prop}\label{prop:finite-energy-in-x}
	If $u\in H^{1/2}(\sone)$, then as $n\to\infty$, $\widehat{\varphi}_n(u)$ converges in $C^{0,\beta}([0,1])$, and thus also in $L^\infty([0,1])$, to an increasing homeomorphism $\widehat{\varphi}(u)\colon[0,1]\to[0,1]$ defined by
	\begin{equation}\label{eq:varphi-def}
		\widehat{\varphi}(u)(t)=\frac{\int_0^t \exp{u(e^{2\pi ix})} \, dx}{\int_0^1 \exp{u(e^{2\pi ix})} \, dx}.
	\end{equation}
In particular $e^u \in L^1(\sone)$.
\end{prop}
\begin{proof}
	Let $u\in H^{1/2}(\sone)$ and define $(u\circ e)^n$ as above. Since $H^{1/2}(\sone) \subset H^0(\sone) = L^2(\sone)$, by Carleson's theorem we have $\exp{(u\circ e)^n(x)} \to \exp{u\circ e(x)}$ as $n\to\infty$ for almost every $x$. We now argue that $\exp{u\circ e}\in L^1((0,1))$. This part is a standard consequence of the inclusion $H^{1/2}(\sone) \subset \text{VMO}(\sone)$ and the John--Nirenberg inequality, and is proven in for instance~\cite[\S2.1]{vw-interplay}, but we give the proof here since we will need to repeat it for the partial Fourier sums of $u\circ e$. 
	
	First, since $u \in H^{1/2}(\sone) \subset \text{VMO}(\sone)$, for $N$ large enough there exists $K<b$ such that (\ref{eq:jn-condition}) holds for $u$ whenever $I_0$ has length $\le 2\pi/N$. Fixing such $N$ and $K$ and applying the John--Nirenberg inequality on the intervals $(0,1/N), (1/N,2/N), \ldots, ((N-1)/N,1)$, we find
	\begin{align}
		\nonumber \int_0^1 \exp\,&u\circ e(x)\, dx \\
		\nonumber \le \sum_{j=1}^N &\int_{(j-1)/N}^{j/N} \exp{\left| u\circ e(x)-N\int_{(j-1)/N}^{j/N} u\circ e(y)\, dy \right|} \exp{\left|N\int_{(j-1)/N}^{j/N} u\circ e(y)\, dy \right|} \, dx \\
		\nonumber \le \sum_{j=1}^N &\exp{\left|N\int_{(j-1)/N}^{j/N} u\circ e(y)\, dy \right|} \\
	\nonumber	&\times \sum_{k=0}^\infty e^{k+1} \left| \left\{ x\in ((j-1)/N,j/N) \colon \left| u\circ e(x)-N\int_{(j-1)/N}^{j/N} u\circ e(y)\,dy \right| \in [k,k+1) \right\}\right| \\
		\label{eq:jn} \le \sum_{j=1}^N &\exp{\left|N\int_{(j-1)/N}^{j/N} u\circ e(y)\, dy \right|} \sum_{k=0}^\infty e^{k+1} \cdot Be^{-bk/K} \cdot \frac{1}{N} < \infty.
	\end{align}
	Indeed, since any constant multiple of $u\circ e$ is also in $\text{VMO}(\sone)$, $\exp{u\circ e}$ is in $L^p((0,1))$ for all $p<\infty$. In particular the formula (\ref{eq:varphi-def}) gives a well-defined function $\widehat{\varphi}(u)$, which is immediately seen to be an increasing homeomorphism $[0,1]\to[0,1]$.
	
Since $u\circ e\in H^{1/2}(\sone)$, it follows by an adaptation (see~\cite[\S2.6]{bss}) of~\cite[Cor.~3.2]{bss} that $u\circ e$ is in the ``little-$o$ mean Lipschitz space'' $\lambda(2,1/2)$, i.e. that $\|u\circ e-\tau_yu\circ e\|_{L^2}=o(|y|^{1/2})$ as $y\to 0$, where $\tau_y$ is the translation operator defined by $\tau_yg(x) = g(x-y)$. Moreover, examining the proof one finds that the same holds uniformly in $y$ for the partial Fourier sums of $u\circ e$, i.e.\ that $\sup_n \|(u\circ e)^n-\tau_y(u\circ e)^n\|_{L^2}=o(|y|^{1/2})$ as $y\to 0$. Moreover, the ``little-$o$'' version of~\cite[Thm~2.5]{bss} then gives that$$\sup_n \sup_{|I|\le a}\frac{1}{|I|^2}\int_I \left| \int_I (u\circ e)^n(x)-(u\circ e)^n(y)\, dy \right| \, dx \to 0$$as $a\to 0$. Thus, there exist $N$ and $K<b$ such that, whenever $I_0$ has length $\le 2\pi/N$, (\ref{eq:jn-condition}) holds with $u$ replaced by $u^n$ for any $n$. Thus we can run the argument leading to (\ref{eq:jn}) with $(u\circ e)^n$ in place of $u\circ e$ to obtain$$ \int_0^1 \exp{(u\circ e)^n(x)}\, dx \le \sum_{j=1}^N \exp{\left|N\int_{(j-1)/N}^{j/N} (u\circ e)^n(y)\, dy \right|} \sum_{k=0}^\infty e^{k+1} \cdot Be^{-bk/K} \cdot \frac{1}{N}.$$Note now that we can use the Cauchy--Schwarz inequality and the fact that $(u\circ e)^n$ is an $L^2$-orthogonal projection of $u\circ e$ to get$$ \left|N\int_{(j-1)/N}^{j/N} (u\circ e)^n(y)\, dy \right| \le \sqrt{N\int_{(j-1)/N}^{j/N} (u\circ e)^n(y)^2 \, dy} \le \sqrt{N\int_0^1 (u\circ e)^n(y)^2 \, dy} < \sqrt{N} \|u\circ e\|_{L^2},$$which gives an $L^1$-bound on $\exp{(u\circ e)^n(x)}$ that is uniform in $n$. The same argument with $p(u\circ e)^n$ in place of $p$ shows that $\exp{(u\circ e)^n(x)}$ is $L^p$-bounded for all $p<\infty$, and in particular $\exp{(u\circ e)^n(x)}$ is uniformly integrable. Since $\exp{(u\circ e)^n(x)}$ converges to $\exp{u\circ e(x)}$ almost everywhere, we also have convergence in $L^1((0,1))$. This instantly implies that the function $\widehat{\nu}^0_n(u)\colon t \mapsto \int_0^t \exp{(u\circ e)^n} $ on $[0,1]$ converges to the function $\widehat{\nu}^0(u)\colon t \mapsto \int_0^t \exp{u\circ e} $ in $L^\infty([0,1])$.

For any $p>1$, applying the same argument to $p(u\circ e)^n$ and $p(u\circ e)$ gives the convergence $\exp{p(u\circ e)^n}\to \exp{pu\circ e}$ in $L^1([0,1])$. Since $a^p-b^p \ge (a-b)^p$ when $a\ge b\ge 0$ (which can be seen by noting that $\frac{d}{dt}[(a-b+t)^p-t^p] = p[(a-b+t)^{p-1}-t^{p-1}]\ge 0$ for $t\ge 0$), this implies that $\exp{(u\circ e)^n} \to \exp{u\circ e}$ in $L^p([0,1])$. Using this convergence and H\"{o}lder's inequality, we find that for each $\beta \in (0,1)$,
\begin{align}
	\nonumber \|\widehat{\nu}^0_n(u)-\widehat{\nu}^0(u)\|_{C^{0,\beta}} &= \sup_{0\le s<t\le 1} (t-s)^{-\beta} \left|\int_s^t \exp{(u\circ e)^n(x)} - \exp{u\circ e(x)} \, dx\right| \\
	\nonumber &\le \sup_{0\le s<t\le 1} (t-s)^{-\beta} \int_0^1 | \exp{(u\circ e)^n(x)} - \exp{u\circ e(x)}| \textbf{1}_{[s,t]}(x) \, dx \\
	\nonumber &\le \sup_{0\le s<t\le 1} (t-s)^{-\beta} \|\exp{(u\circ e)^n}-\exp(u\circ e)\|_{L^{\frac{1}{1-\beta}}([0,1])} \| \textbf{1}_{[s,t]} \|_{L^{\frac{1}{\beta}}([0,1])} \\
\label{eq:l11-beta}	&= \|\exp{(u\circ e)^n}-\exp{u\circ e}\|_{L^{\frac{1}{1-\beta}}([0,1])} \to 0
\end{align}
as $n \to \infty$. (In particular, since the $\widehat{\nu}^0_n(u)$ are in $C^{0,\beta}([0,1])$ -- indeed they have continuous derivatives $\exp{(u\circ e)^n}$ -- this establishes $\widehat{\nu}^0(u) \in C^{0,\beta}([0,1])$.) Finally,
\begin{align}
\nonumber \|\widehat{\varphi}_n(u)-\widehat{\varphi}(u)\|_{C^{0,\beta}} &= \left\|\frac{\widehat{\nu}^0_n(u)}{\widehat{\nu}^0_n(u)(1)} - \frac{\widehat{\nu}^0(u)}{\widehat{\nu}^0(u)(1)}\right\|_{C^{0,\beta}} \\
\nonumber &\le \left\|\frac{\widehat{\nu}^0_n(u)}{\widehat{\nu}^0_n(u)(1)} - \frac{\widehat{\nu}^0(u)}{\widehat{\nu}^0_n(u)(1)}\right\|_{C^{0,\beta}} + \left\| \frac{\widehat{\nu}^0(u)}{\widehat{\nu}^0_n(u)(1)} - \frac{\widehat{\nu}^0(u)}{\widehat{\nu}^0(u)(1)} \right\|_{C^{0,\beta}} \\
\label{eq:normalize}  &\le \frac{1}{\widehat{\nu}^0_n(u)(1)} \left\|\widehat{\nu}^0_n(u)-\widehat{\nu}^0(u)\right\|_{C^{0,\beta}} + \|\widehat{\nu}^0(u)\|_{C^{0,\beta}} \left|\frac{1}{\widehat{\nu}^0_n(u)(1)}-\frac{1}{\widehat{\nu}^0(u)(1)}\right|
\end{align}
and, since $\widehat{\nu}^0_n(u)(1) \to \widehat{\nu}^0(u)(1) > 0$, both terms tend to zero, completing the proof.
\end{proof}
On $C^{0,\beta}(\sone)$, define
\begin{equation}\label{eq:rate}
	I_D(\varphi) = \begin{cases}
		\|u\|^2_{H^{1/2}(\sone)} & \varphi = \varphi(u), u\in \dot{H}^{1/2}(\sone) \\
		\infty & \text{otherwise}
	\end{cases}.
\end{equation}
Note that if $u$ is a trigonometric polynomial, then 
\begin{equation}
	\frac{d\varphi(u)(e^{i\theta})}{d\theta} = \frac{\exp u(e^{i\theta})}{\int_0^{2\pi} \exp u(e^{it})\, dt}
\end{equation}
whereas $\left|\frac{d\theta}{de^{i\theta}}\right|=1$, so $u$ is given by an additive constant plus $\log |\varphi'(e^{i\theta})|$. Therefore we can recover $I_D(\varphi(u))$ as the squared $\dot{H}^{1/2}(\sone)$-norm of $\log |\varphi'(e^{i\theta})|$.

Let $\mathcal{X}_\beta$ be the closure of the homeomorphisms $\{\varphi(u): u\in H^{1/2}(\sone) \}$ in $C^{0,\beta}$. For $\varphi\in \mathcal{X}_\beta$ and $v$ given by a formal Fourier series, write $\varphi=\varphi(v)$ if $\varphi_m(v)\to\varphi$ in $C^{0,\beta}$.
\begin{lemma}\label{lem:cty}
	Let $u\colon \sone \to \sone$ be a trigonometric polynomial (with zero constant term). Then the function $\psi_u\colon \mathcal{X}_\beta\to \mathcal{X}_\beta$ defined by the ratio of Lebesgue--Stieltjes integrals
	\begin{equation}\label{eq:psi-f}
		\psi_u(\varphi)(t) = \int_0^t e^{u(e^{2\pi ix})} d\varphi(e^{2\pi ix}) \bigg/ \int_0^1 e^{u(e^{2\pi ix})} d\varphi(e^{2\pi ix})
		\end{equation}
	is a homeomorphism (with inverse $\psi_{-u}$) that takes bounded sets to bounded sets. Moreover, whenever $v$ and $v+u$ are such that $\varphi(v), \varphi(v+u)\in \mathcal{X}_\beta$ we have$$\psi_u(\varphi(v)) = \varphi(v+u).$$
\end{lemma}
\begin{proof}
	A classical result due to Young (\cite{young-integral}; see also~\cite[Thm~C]{wang-equiv}) gives that $\psi_f$ defines a continuous map from $C^{0,\beta}$ to itself taking bounded sets to bounded sets, since $\exp{u(e^{2\pi i\cdot})}$ is $C^1$ (in fact, $C^\alpha$ would suffice for any $\alpha > 1-\beta$). 	Moreover, it is clear that $\psi_u(\varphi(v)) = \varphi(v+u)$ when $v$ is a trigonometric polynomial, so $\psi_{-u} \circ \psi_u$ and $\psi_u \circ \psi_{-u}$ are both equal to the identity on the set of such $\varphi(v)$. This set is dense in $\mathcal{X}_\beta$ by definition, which completes the proof. Note that the formula $\psi_u(\varphi(v)) = \varphi(v+u)$ holds in general since $\psi_u(\varphi(v)) = \lim_{m\to\infty} \psi_u(\varphi_m(v)) = \lim_{m\to\infty} \varphi_m(v+u) = \varphi(v+u) $.
\end{proof}
\subsection{Exponential tightness}\label{sub:exp-tight}
We establish the exponential tightness of the random functions $\widehat{\nu}^\gamma(\frac{\gamma}{2}h)$ in suitable H\"older topologies. The main ingredients will be the Fyodorov--Bouchaud formula conjectured in~\cite{fb} and proved in~\cite[Thm~1.1]{remy-fb}, which says that for any $\gamma\in(0,2)$ and any $p<4/\gamma^2$ we have
\begin{equation}\label{eq:fb}
	\E\left[\widehat{\nu}^\gamma\left(\frac{\gamma}{2}h\right)(1)^p\right] = \frac{\Gamma(1-p\gamma^2/4)}{\Gamma(1-\gamma^2/4)^p},
\end{equation}
and the asymptotic scaling properties of GMC, as encapsulated in the following proposition. 
\begin{prop}\label{prop:asym}
There exists an absolute constant $C\in(0,\infty)$ such that, for all $\gamma \in (0,\sqrt{2})$, $r,t\in(0,1]$ and $p\in(1,4/\gamma^2)$, we have
\begin{equation}\label{eq:asymptotic-scaling}
	\mathbb{E}\left[\widehat{\nu}^\gamma\left(\frac{\gamma}{2}h\right)(rt)^p\right] \le \E\left[\widehat{\nu}^\gamma\left(\frac{\gamma}{2}h\right)(r)^p\right] t^{p-\frac{\gamma^2}{4}(p^2-p)}C^{\frac{\gamma^2}{4}(p^2-p)}.
\end{equation}
\end{prop}
\begin{proof}
This is in essence well known (see, e.g.,~\cite[Thm~3.27]{bp} or~\cite[Thm~3.7]{ajks}), the main point here being that $C$ can be chosen independent of $\gamma$. If we replace $h$ by the Bacry--Muzy scale-invariant field $h^\star$, which has covariance $\E[h^\star(e^{i\theta})h^\star(e^{i\chi})]=-\log\min\{|e^{i\theta}-e^{i\chi}|,1\}$, then we can compute directly (as in the proof of~\cite[Thm~3.27]{bp}) that
\begin{equation*}
		\mathbb{E}\left[\widehat{\nu}^\gamma\left(\frac{\gamma}{2}h^\star\right)(rt)^p\right] = \E\left[\widehat{\nu}^\gamma\left(\frac{\gamma}{2}h^\star\right)(r)^p\right] t^{p-\frac{\gamma^2}{4}(p^2-p)},
\end{equation*}
and the result follows from applying Kahane's convexity inequality, since the covariances of $h$ and~$h^\star$ differ by at most 2 pointwise (see~\cite[Lemma~3.21]{bp}).
\end{proof}

\begin{prop}\label{prop:tight}
The random functions $\widehat{\nu}^\gamma (\frac{\gamma}{2}h)$ for $\gamma\in(0,\gamma_0)$ are almost surely in the H\"older space $C^{0,\beta}([0,1])$, and moreover the laws of $\widehat{\nu}^\gamma (\frac{\gamma}{2}h)$ for $\gamma\in(0,\gamma_0)$ are exponentially tight w.r.t.~the topology given by the norm $\|\cdot\|_{C^{0,\beta}([0,1])}$.
\end{prop} 
\begin{proof}
Consider $\beta'\in(\beta,1)$ to be chosen later. Since the identity embedding $C^{0,\beta'}\to C^{0,\beta}$ is compact, it suffices to prove that there exists a function $\alpha\colon(0,\infty)\to(0,\infty)$ with $\alpha(K)\to\infty$ as $K\to\infty$ such that, for each $K>0$ and $\gamma>0$ sufficiently small depending on $K$, we have
\begin{equation}
	\p\left[ \left\|\widehat{\nu}^\gamma\left( \frac{\gamma}{2} h\right)\right\|_{C^{0,\beta'}} > K \right] \le e^{-\alpha(K)/\gamma^2}.
\end{equation}
As in the proof of the Kolmogorov continuity criterion, by partitioning an arbitrary open interval into (possibly infinitely many) dyadic intervals such that no three have the same length we see that, for $\beta''\in(\beta',1)$ and $a\in(0,4)$,
\begin{align}
	\nonumber &\p\left[ \left\| \widehat{\nu}^\gamma \left( \frac{\gamma}{2} h\right) \right\|_{C^{0,\beta'}} > K \right] \\
	\nonumber &\le \sum_{n=1}^\infty \sum_{j=1}^{2^n} \p\left[ \widehat{\nu}^\gamma\left( \frac{\gamma}{2} h\right) (j2^{-n}) - \widehat{\nu}^\gamma\left( \frac{\gamma}{2} h\right) ((j-1)2^{-n}) \ge \frac{1-2^{-(\beta''-\beta')}}{2^{1-(\beta''-\beta')}} K2^{-n\beta''} \right] \\
	\nonumber &\le \sum_{n=1}^\infty 2^n \left(\frac{1-2^{-(\beta''-\beta')}}{2^{1-(\beta''-\beta')}} K2^{-n\beta''}\right)^{-a/\gamma^2} \E\left[\widehat{\nu}^\gamma\left(\frac{\gamma}{2}h\right)(2^{-n})^{a/\gamma^2}\right] \\
	\nonumber &\le \sum_{n=1}^\infty 2^n \left(\frac{1-2^{-(\beta''-\beta')}}{2^{1-(\beta''-\beta')}} K2^{-n\beta''}\right)^{-a/\gamma^2} 2^{-n\left[ \left(a-\frac{a^2}{4}\right) \frac{1}{\gamma^2} +\frac{a}{4} \right]} C^{\left(a-\frac{a^2}{4}\right) \frac{1}{\gamma^2}} \frac{\Gamma(1-a/4)}{\Gamma(1-\gamma^2/4)^{a/\gamma^2}},
\end{align} 
where for the second inequality we used rotational invariance of the GFF and Markov's inequality, and for the third we used the asymptotic scaling property (\ref{eq:asymptotic-scaling}), whence the constant $C$ from Prop.~\ref{prop:asym}, and the Fyodorov--Bouchaud formula (\ref{eq:fb}). Since $\Gamma(1-\gamma^2/4) > 1$, we can replace it by~1, and the factor multiplying $-n$ in the exponent is$$-1+\frac{a}{4}+\frac{a}{\gamma^2}\left(1-\beta''-\frac{a}{4}\right).$$Given $\gamma<\gamma_0$, we can find $\beta'$ and $\beta''$ such that $\beta < \beta' < \beta'' < 1$ and $a\in(0,4(1-\beta''))$ so that$$\gamma<\sqrt{\frac{a(1-\beta''-a/4)}{1-a/4}},$$then we can bound the right-hand side for all $\gamma' \in (0,\gamma]$ by$$\left(\frac{1-2^{-(\beta''-\beta')}}{2^{1-(\beta''-\beta')}} C^{\frac{a}{4}-1} K \right)^{-a/\gamma'^2}$$ times a constant independent of $K$ and $\gamma'$, which completes the proof.
\end{proof}
Since $\widehat{\nu}^\gamma\left(\frac{\gamma}{2}h\right)(1) \neq 0$ almost surely, by the fact that continuous functions preserve exponential tightness we deduce the same result for the normalized functions $\varphi\left(\frac{\gamma}{2}h\right)$.
\begin{cor}\label{cor:tight}
The random functions $\varphi\left(\frac{\gamma}{2}h\right)$ for $\gamma\in(0,\gamma_0)$ are almost surely in the H\"older space $C^{0,\beta}(\sone)$, and moreover the laws of $\varphi\left(\frac{\gamma}{2}h\right)$ for $\gamma\in(0,\gamma_0)$ are exponentially tight w.r.t.~the topology given by the norm $\|\cdot\|_{C^{0,\beta}(\sone)}$.
\end{cor}
\begin{prop}
	For each $\gamma \in (0,\gamma_0)$, almost surely as $m\to\infty$ we have $\nu_m^\gamma\left(\frac{\gamma}{2}h\right) \to \nu^\gamma\left(\frac{\gamma}{2}h\right)$ and $\varphi_m\left(\frac{\gamma}{2}h\right) \to \varphi\left(\frac{\gamma}{2}h\right)$ w.r.t.\ the norm $\|\cdot\|_{C^{0,\beta}(\sone)}$.
\end{prop}
\begin{proof}
	Again change coordinates to the unit interval. Note that $\widehat{\nu}_m^\gamma\left(\frac{\gamma}{2}h\right) = \mathbb{E}\left[\widehat{\nu}\left(\frac{\gamma}{2}h\right)\middle| h^m \right]$, and thus for each $t$ we almost surely have $\widehat{\nu}_m^\gamma\left(\frac{\gamma}{2}h\right)(t)\to\widehat{\nu}\left(\frac{\gamma}{2}h\right)(t)$ by the almost sure martingale convergence theorem. Moreover, since almost surely every $\widehat{\nu}_m^\gamma\left(\frac{\gamma}{2}h\right)$ is continuous, we have almost surely (choosing $\beta'\in(\beta,1)$ such that $\gamma < \gamma_0(\beta')$)\begin{align*}\left\|\widehat{\nu}^\gamma_m\left( \frac{\gamma}{2} h\right)\right\|_{C^{0,\beta'}} &=  \sup_{\substack{0\le s<t \le 1 \\ s,t\in\Q}} \frac{\left|\widehat{\nu}_m^\gamma\left( \frac{\gamma}{2} h\right)(t)- \widehat{\nu}_m^\gamma\left( \frac{\gamma}{2} h\right)(s)\right|}{(t-s)^{\beta'}}  \\
		&=  \sup_{\substack{0\le s<t \le 1 \\ s,t\in\Q}} \E\left[ \frac{\left|\widehat{\nu}_{m+1}^\gamma\left( \frac{\gamma}{2} h\right)(t)- \widehat{\nu}_{m+1}^\gamma\left( \frac{\gamma}{2} h\right)(s)\right|}{(t-s)^{\beta'}} \middle| h^m \right]  \\
		&\le  \E \left[ \sup_{\substack{0\le s<t \le 1 \\ s,t\in\Q}} \frac{\left|\widehat{\nu}_{m+1}^\gamma\left( \frac{\gamma}{2} h\right)(t)- \widehat{\nu}_{m+1}^\gamma\left( \frac{\gamma}{2} h\right)(s)\right|}{(t-s)^{\beta'}}   \middle| h^m \right]  \\
		&= \E \left[ \left\|\widehat{\nu}_{m+1}^\gamma\left( \frac{\gamma}{2} h\right)\right\|_{C^{0,\beta'}} \middle| h^m \right],
		\end{align*}
	that is, $\left\|\widehat{\nu}_m^\gamma\left( \frac{\gamma}{2} h\right)\right\|_{C^{0,\beta'}}$ is a submartingale in $m$. Likewise $\left\|\widehat{\nu}_m^\gamma\left( \frac{\gamma}{2} h\right)\right\|_{C^{0,\beta'}} \le \E \left[ \left\|\widehat{\nu}\left( \frac{\gamma}{2} h\right)\right\|_{C^{0,\beta'}} \middle| h^m \right]$. We can thus use Doob's maximal inequality and the bound $\p\left[ \left\|\nu^\gamma\left( \frac{\gamma}{2} h\right)\right\|_{C^{0,\beta'}} > K \right] = O(K^{-a/\gamma^2})$ from the proof of Prop.~\ref{prop:tight} to see that almost surely $\widehat{\nu}_m^\gamma\left(\frac{\gamma}{2} h\right)$ is a bounded sequence in $C^{0,\beta'}$, and therefore almost surely every subsequence has a further subsequence that converges in $C^{0,\beta}$. But since we almost surely have $\widehat{\nu}_m^\gamma\left(\frac{\gamma}{2} h\right)\to\widehat{\nu}^\gamma\left(\frac{\gamma}{2} h\right)$ pointwise at rationals, it almost surely holds that any subsequential limit must equal $\widehat{\nu}^\gamma\left(\frac{\gamma}{2} h\right)$. The analogous convergence is immediately seen to hold for $\widehat{\varphi}_m\left(\frac{\gamma}{2} h\right)$.
\end{proof}
\subsection{The GMC large deviations lower bound}\label{sub:lb}
At this point we warm up for the proof of Theorem~\ref{thm:gmc} by giving a simple way of obtaining the large deviations \emph{lower} bound in Theorem~\ref{thm:gmc} (i.e., for GMC) -- albeit with a weaker topology, though this could be upgraded automatically using exponential tightness. The eventual proof of Theorem~\ref{thm:gmc} will not use this proof of the lower bound; we include this subsection mostly to elucidate why the upper bound is the difficult one. To begin with we check that the GMC homeomorphism tends to the identity in probability as its parameter goes to zero. This can be seen a posteriori as identifying the minimizer of the rate function.
\begin{lemma}
As $\gamma\to 0$, $\varphi\left(\frac{\gamma}{2}h\right)\to\mathrm{id}$ in probability with respect to the $L^\infty$ norm.
\end{lemma}
\begin{proof}
	Note that for any fixed $p$, (\ref{eq:fb}) implies $\E\left[ \Phi\left( \frac{\gamma}{2}h  \right) (1)^p\right] \to 1$ as $\gamma\to 0$. We can observe from choosing some $p>4$ in (\ref{eq:asymptotic-scaling}) and using Jensen's inequality that$$\E\left[ \widehat{\nu}^\gamma\left( \frac{\gamma}{2}h \right)(t)^4 \right]\le C^{\gamma^2(p-1)} \E\left[ \widehat{\nu}^\gamma\left( \frac{\gamma}{2}h  \right) (1)^p \right]^{4/p} t^{4-\gamma^2(p-1)},$$and that for any $\ve>0$ the right-hand side is bounded by $(1+\ve)t^4$ when $p$ is chosen sufficiently large depending on $t$ and $\gamma$ is chosen sufficiently small depending on $p$ and $t$. Then the Cauchy--Schwarz inequality gives$$\E\left[ \widehat{\varphi}\left( \frac{\gamma}{2}h \right)(t)^2 \right] \le \sqrt{ \E\left[ \widehat{\nu}^\gamma\left( \frac{\gamma}{2}h \right)(t)^4 \right] \E\left[ \widehat{\nu}^\gamma\left( \frac{\gamma}{2}h  \right) (1)^{-4}\right] } \le (1+\ve) t^2,$$since for $\gamma$ small enough we have $ \E\left[ \widehat{\nu}^\gamma\left( \frac{\gamma}{2}h  \right) (1)^{-4}\right] \le 1+\ve$. Thus $\mathrm{var} \, \widehat{\varphi}\left(\frac{\gamma}{2}h\right)(t) \le \ve t^2$, since clearly $ \E\left[\widehat{ \varphi}\left( \frac{\gamma}{2}h  \right) (t)\right]  =t$ by rotational invariance. Chebyshev's inequality now gives that for any fixed~$t$, $\widehat{\varphi}\left( \frac{\gamma}{2}h  \right) (t) \to t$ in probability, and hence for each $n$, $\max_{0\le k \le 2^n}  \left|\widehat{\varphi}\left( \frac{\gamma}{2}h  \right) (k2^{-n}) - k2^{-n}\right|$ goes to~0 in probability. Noting that $\|\widehat{\varphi}\left( \frac{\gamma}{2}h  \right) - \mathrm{id}\|_\infty \le \max_{0\le k \le 2^n}  \left|\widehat{\varphi}\left( \frac{\gamma}{2}h  \right) (k2^{-n}) - k2^{-n}\right| + 2^{1-n}$, this implies (changing coordinates back to the circle)
	\begin{equation}\label{eq:convprob}
		\left\|\varphi\left( \frac{\gamma}{2}h  \right) - \mathrm{id}\right\|_\infty \to 0
	\end{equation}
	in probability. 
\end{proof}
We now prove what amounts to the LDP lower bound for the laws of $\left( \varphi\left( \frac{\gamma}{2}h \right) \right)_{\gamma\in(0,\gamma_0)}$ in $L^\infty(\sone)$ (note the weaker topology, which could be upgraded using exponential tightness). Note that this proposition does \emph{not} assert already that $I_D$ is a rate function, which will be shown later in Lemma~\ref{lem:id-good}, let alone a good rate function (though given the LDP lower bound together with exponential tightness, having proved that $I_D$ is a rate function one can immediately deduce goodness by~\cite[Lemma~1.2.18(b)]{dz}). The proof is effectively that of Schilder's theorem, and we give it mainly to explain why the full LDP does not follow from the same argument.
\begin{prop}\label{prop:lb}
	 If $A\subseteq L^\infty(\sone)$, then
	 \begin{equation*}
	 	-\inf_{\varphi\in A^\circ} I_D(\varphi) \le \liminf_{\gamma\to 0} \gamma^2\log \p\left[ \varphi\left(\frac{\gamma}{2}h\right) \in A\right].
	 \end{equation*}
\end{prop}
\begin{proof}
	First assume $A$ is the open $L^\infty$ ball $B_\ve(\varphi(u))$ where $u$ is a trigonometric polynomial. By continuity of $\psi_u$ (which clearly also holds w.r.t.\ $L^\infty$) there exists $\delta>0$ such that $\psi_{-u} (\varphi)\in B_\delta (\mathrm{id})$ implies $\varphi\in B_\ve (\varphi(u))$. Therefore, for any $c > 0$ we have (fixing $s>0$ and using the Cameron--Martin theorem on the abstract Wiener space whose Wiener measure is the law of $h/\sqrt{2}$ on $H^{-s}$):
	\begin{align*}\p \left[ \varphi\left(\frac{\gamma}{2}h \right)\in B_\ve (\varphi(u)) \right] &\ge \p \left[ \psi_{-u} \left( \varphi\left(\frac{\gamma}{2}h \right) \right)\in B_\delta (\mathrm{id}) \right] \\
		&= \p \left[ \varphi\left(\frac{\gamma}{2}h-u \right) \in B_\delta (\mathrm{id}) \right] \\
		&= \E \left[ \textbf{1}_{ \varphi\left(\frac{\gamma}{2}h \right)\in B_\delta (\mathrm{id})} \exp\left( \left\langle \frac{h}{\sqrt{2}},\frac{\sqrt{2}}{\gamma} u\right \rangle_{H^{1/2}(\sone)} - \frac{1}{\gamma^2}\|u\|^2_{H^{1/2}(\sone)}  \right) \right] \\
		&\ge \E \left[ \textbf{1}_{ \varphi\left(\frac{\gamma}{2}h \right)\in B_\delta (\mathrm{id})} \exp\left( - \frac{1}{\gamma} \|h\|_{H^{-s}(\sone)} \| u\|_{H^{1+s}(\sone)} - \frac{1}{\gamma^2}\|u\|^2_{H^{1/2}(\sone)}  \right) \right] \\
		&\ge e^{-\frac{c}{\gamma}- \frac{1}{\gamma^2}\|u\|^2_{H^{1/2}(\sone)}} \p \left[  \varphi\left(\frac{\gamma}{2}h \right)\in B_\delta (\mathrm{id}), \|h\|_{H^{-s}(\sone)} \| u\|_{H^{1+s}(\sone)} \le c \right].
	\end{align*}
	Fixing $c$ so that $\p\left[\|h\|_{H^{-s}(\sone)} \| u\|_{H^{1+s}(\sone)} \le c \right]\ge 3/4$, we find that for $\gamma$ small enough that $\p\left[ \varphi\left(\frac{\gamma}{2}h \right)\in B_\delta (\mathrm{id}) \right] \ge 3/4$ (using~(\ref{eq:convprob}) -- this is the reason we switched to the uniform topology for this proof), we have$$\gamma^2 \log \p \left[ \varphi\left(\frac{\gamma}{2}h \right)\in B_\ve (\varphi(u)) \right] \ge -\gamma^2\log{2} - c\gamma - \|u\|^2_{H^{1/2}(\sone)},$$and by taking $\gamma\to 0$ we get the result for this choice of $A$. In general, if $A^\circ$ contains a function $\varphi(u)$ with $u\in\dot{H}^{1/2}$, then it must also contain $\varphi_m(u)$ for $m$ large, so considering $u$ approaching the infimum of $I_D$ on $A^\circ$ gives the result in general.
\end{proof}
If we instead tried to use the above to find an \emph{upper} bound for $\p \left[ \varphi\left(\frac{\gamma}{2}h \right)\in B_\ve (\varphi(u)) \right]$ for $u$ a trigonometric polynomial, we would be left to bound
\begin{equation*}
	\E \left[ \textbf{1}_{ \varphi\left(\frac{\gamma}{2}h \right)\in B_\delta (\mathrm{id})} \exp\left(  \frac{1}{\gamma} \|h\|_{H^{-s}(\sone)} \| u\|_{H^{1+s}(\sone)}  \right) \right]
\end{equation*}
from above; that is, to get a tail bound for $\|h\|_{H^{-s}(\sone)}$ on the event that $\varphi\left(\frac{\gamma}{2}h \right)\in B_\delta (\mathrm{id})$, which is difficult given the lack of continuity of $\varphi$. Moreover, the lower semicontinuity argument deducing the bound for general $u$ from that for trigonometric polynomials also fails.
\subsection{Exponentially good approximations}\label{sub:exp-good}
For each $m$, it is straightforward to deduce from the contraction principle an LDP for the laws of $\varphi_m\left(\frac{\gamma}{2}h\right)$ as $\gamma\to 0$, with rate function given by $\varphi(f)\mapsto \|f^m\|^2_{H^{1/2}(\sone)}$ (extended by $\infty$ outside the image of $H^{1/2}$ under $\varphi$). We can then obtain Theorem~\ref{thm:gmc} by showing that $\varphi_m\left(\frac{\gamma}{2}h\right)$ approximates $\varphi\left(\frac{\gamma}{2}h\right)$ exponentially well as $m\to\infty$. The main input is the following proposition.
\begin{prop}\label{prop:lsi}
	Let $X_1$ and $X_2$ be independent continuous centred Gaussian processes on a bounded open set $D \subset \mathbb{R}^N$ such that $\sup_{x\in D}|X_1(x)|$ and $\sup_{x\in D}|X_2(x)|$ are almost surely finite. Let $\mu$ be a finite Borel measure on $D$. For each $\gamma> 0$, define\begin{equation}\label{eq:kahane-integral}
		I(\gamma) = \int_D  e^{\gamma (X_1(x)+X_2(x)) - \frac{\gamma^2}{2} (\mathrm{var}\, X_1(x) + \mathrm{var}\, X_2(x)) } - e^{\gamma X_1(x) - \frac{\gamma^2}{2} \mathrm{var}\, X_1(x) }\, d\mu.
	\end{equation}
	Then $\left( \mathbb{E}[|I(\gamma)|^{1/\gamma^2}] \right)^{\gamma^2}$ is increasing in $\gamma\in(0,1/2)$.
\end{prop}
We remark that of course the monotonicity holds for all $\gamma>0$, since the hypotheses are invariant under scaling $X_1$ and $X_2$.
\begin{proof}
\textbf{Step 1: reducing to atomic $\mu$.} We will prove the proposition for measures on $D$ given by finite combinations of Dirac masses. To see that this implies the proposition for general $\mu$, consider a sequence $\mu_n$ of such combinations such that $\mu_n \to \mu$ weakly. Define $I_n(\gamma)$ using (\ref{eq:kahane-integral}) with $\mu_n$ in place of $\mu$. For each $\gamma$ we have $I_n(\gamma) \to I(\gamma)$ almost surely, since $X_1$ and $X_2$ are continuous and $\mu_n \to \mu$ weakly; moreover, fixing $\gamma$, for each $n$ we can use Jensen's inequality to compute
	\begin{align*}
		|I_n(\gamma)|^{1/\gamma^2} &\le \left( \int_D e^{\gamma(X_1(x)+X_2(x))} + e^{\gamma X_1(x)} \, d\mu_n \right)^{1/\gamma^2} \\
		&\le 2^{\frac{1}{\gamma^2}-1}  \left[ \left( \int_D e^{\gamma(X_1(x)+X_2(x))}\, d\mu_n\right)^{1/\gamma^2} + \left( \int_D e^{\gamma X_1(x)}\, d\mu_n\right)^{1/\gamma^2} \right] \\
		&\le (2\mu_n(D))^{\frac{1}{\gamma^2}-1} \left[ \int_D e^{\frac{1}{\gamma}(X_1(x)+X_2(x))} \, d\mu_n + \int_D e^{\frac{1}{\gamma}X_1(x)}\, d\mu_n \right] \\
		&\le 2^{\frac{1}{\gamma^2}-1} (\sup_k \mu_k(D))^{1/\gamma^2} \left[  \sup_{x\in D}  e^{\frac{1}{\gamma}(X_1(x)+X_2(x)} + \sup_{x\in D} e^{\frac{1}{\gamma} X_1(x)} \right],
	\end{align*}
	where the final expression has finite expectation due to the fact that $\mu_k(D)\to\mu(D)<\infty$ and the Borell--TIS inequality. Thus, by dominated convergence, the result for each $\mu_n$ implies that for $\mu$.
	
	Hence, without loss of generality we may write $\mu=\sum_{j=1}^J p_j \delta_{x_j}$ where $x_1, \ldots, x_J \in D$ and $p_1, \ldots, p_J > 0$, and $\delta_{x_j}$ is the Dirac mass at $x_j$. For $i=1, 2$ and $j=1, \ldots, J$, write $X_{i,j} = X_i(x_j)$ and $W_\gamma(X_{i,j}) = e^{\gamma X_{i,j} - \frac{\gamma^2}{2} \mathrm{var} \, X_{i,j}}$, so that
	\begin{equation*}
		I(\gamma) = \sum_{j=1}^J p_j W_\gamma(X_{1,j}) (W_\gamma(X_{2,j})-1).
	\end{equation*}
	The task now is to show $\mathbb{E}[|I(\gamma)|^{1/\gamma^2}]^{\gamma^2}$ to be monotonic by computing a derivative.
	
	 \textbf{Step 2: Gaussian integration by parts.} An intermediate task is to differentiate $\mathbb{E}[|I(\gamma)|^{1/\gamma^2}]$. To this end we first observe that$$\frac{d}{d\gamma} W_\gamma(X_{i,j}) = (X_{i,j}-\gamma \, \mathrm{var}\, X_{i,j}) W_\gamma(X_{i,j}),$$so that $dI(\gamma)/d\gamma$ equals
	\begin{equation*}
		\sum_{j=1}^J p_j \big(  (X_{1,j}+X_{2,j}-\gamma(\mathrm{var}\, X_{1,j}+\mathrm{var}\, X_{2,j} ))  W_\gamma(X_{1,j}) W_\gamma(X_{2,j}) - (X_{1,j}-\gamma \, \mathrm{var}\, X_{1,j}) W_\gamma(X_{1,j}) \big).
	\end{equation*}
	Thus,
	\begin{align}
		\nonumber \frac{d}{d\gamma} \, \mathbb{E}[|I(\gamma)|^{1/\gamma^2}] &= \mathbb{E}\Bigg[\frac{d}{d\gamma} \, |I(\gamma)|^{1/\gamma^2} \Bigg] \\
		\label{eq:intermediate-derivative} &= \frac{1}{\gamma^2} \mathbb{E} \Bigg[ |I(\gamma)|^{\frac{1}{\gamma^2}-1} \mathrm{sgn}\, I(\gamma) \frac{dI(\gamma)}{d\gamma} \Bigg]-\frac{2}{\gamma^3} \mathbb{E}[|I(\gamma)|^{1/\gamma^2}\log|I(\gamma)|].
	\end{align}
	For now we just deal with the first expectation on the right, which we can write as
	\begin{align}
		\nonumber \mathbb{E} \Bigg[ &|I(\gamma)|^{\frac{1}{\gamma^2}-1} \mathrm{sgn}\, I(\gamma) \\
		\nonumber &\times \sum_{j=1}^J p_j \big(  (X_{1,j}+X_{2,j}-\gamma(\mathrm{var}\, X_{1,j}+\mathrm{var}\, X_{2,j} ))  W_\gamma(X_{1,j}) W_\gamma(X_{2,j}) - (X_{1,j}-\gamma \, \mathrm{var}\, X_{1,j}) W_\gamma(X_{1,j}) \big) \Bigg] \\
		\nonumber &= \sum_{j=1}^J \Bigg[ \mathbb{E} \Bigg[ p_j (X_{1,j}-\gamma\, \mathrm{var}\, X_{1,j}) \big(  W_\gamma(X_{1,j}) W_\gamma(X_{2,j}) - W_\gamma(X_{1,j}) \big) \times |I(\gamma)|^{\frac{1}{\gamma^2}-1} \mathrm{sgn}\, I(\gamma)  \Bigg] \\
		\label{eq:big-derivative} &+ \mathbb{E} \Bigg[ p_j (X_{2,j}-\gamma\, \mathrm{var}\, X_{2,j}) W_\gamma(X_{1,j}) W_\gamma(X_{2,j}) \times |I(\gamma)|^{\frac{1}{\gamma^2}-1} \mathrm{sgn}\, I(\gamma) \Bigg] \Bigg].
	\end{align}
	Next we use Gaussian integration by parts. 
	Noting that
	\begin{align*}
		\partial_{1,k} \left[|I(\gamma)|^{\frac{1}{\gamma^2}-1} \mathrm{sgn}\, I(\gamma)\right] &= \left(\frac{1}{\gamma^2}-1\right)|I(\gamma)|^{\frac{1}{\gamma^2}-2} \partial_{1,k} I(\gamma) \\
		&= \left(\frac{1}{\gamma^2}-1\right)|I(\gamma)|^{\frac{1}{\gamma^2}-2} p_k \gamma \big(  W_\gamma(X_{1,k}) W_\gamma(X_{2,k}) - W_\gamma(X_{1,k})\big),
	\end{align*}
	we find that, recalling that $X_1$ and $X_2$ are independent and $\partial_{i,j} W_\gamma(X_{i,j}) = \gamma  W_\gamma(X_{i,j})$,
	\begin{align*}
		\mathbb{E} \Big[ X_{1,j} \big( W_\gamma(X_{1,j}) W_\gamma(X_{2,j}) &- W_\gamma(X_{1,j}) \big) |I(\gamma)|^{\frac{1}{\gamma^2}-1} \mathrm{sgn}\, I(\gamma) \Big] \\
		= \sum_{k=1}^J \mathrm{cov}(X_{1,j},X_{1,k}) \mathbb{E} \Bigg[ &\left(\frac{1}{\gamma^2}-1\right)|I(\gamma)|^{\frac{1}{\gamma^2}-2} p_k \gamma \big(  W_\gamma(X_{1,k}) W_\gamma(X_{2,k}) - W_\gamma(X_{1,k})\big) \\
		&\times \big( W_\gamma(X_{1,j}) W_\gamma(X_{2,j}) - W_\gamma(X_{1,j}) \big)  \Bigg] \\
		+ \mathrm{var}(X_{1,j}) \gamma \mathbb{E} \Big[ \big( W_\gamma(X_{1,j}) &W_\gamma(X_{2,j}) - W_\gamma(X_{1,j}) \big)\times |I(\gamma)|^{\frac{1}{\gamma^2}-1} \mathrm{sgn}\, I(\gamma) \Big].
	\end{align*}
	Observe that the second term in the above cancels the term in (\ref{eq:big-derivative}) involving $\mathrm{var}\,X_{1,j}$. Likewise we compute
	\begin{align*}
		\partial_{2,k} [|I(\gamma)|^{\frac{1}{\gamma^2}-1} \mathrm{sgn}\, I(\gamma)] &= \left(\frac{1}{\gamma^2}-1\right)|I(\gamma)|^{\frac{1}{\gamma^2}-2} \partial_{2,k} I(\gamma) \\
		&= \left(\frac{1}{\gamma^2}-1\right)|I(\gamma)|^{\frac{1}{\gamma^2}-2} p_k \gamma  W_\gamma(X_{1,k}) W_\gamma(X_{2,k}),
	\end{align*}
	and thus
	\begin{align*}
		&\mathbb{E} \Big[ X_{2,j} W_\gamma(X_{1,j}) W_\gamma(X_{2,j})  |I(\gamma)|^{\frac{1}{\gamma^2}-1} \mathrm{sgn}\, I(\gamma)  \Big] \\
		&= \sum_{k=1}^J \mathrm{cov}(X_{2,j},X_{2,k}) \mathbb{E} \left[ \left(\frac{1}{\gamma^2}-1\right)|I(\gamma)|^{\frac{1}{\gamma^2}-2} p_k \gamma  W_\gamma(X_{1,k}) W_\gamma(X_{2,k}) W_\gamma(X_{1,j}) W_\gamma(X_{2,j}) \right] \\
		&+ \mathrm{var}(X_{2,j}) \gamma \mathbb{E} \Big[ W_\gamma(X_{1,j}) W_\gamma(X_{2,j}) \times |I(\gamma)|^{\frac{1}{\gamma^2}-1} \mathrm{sgn}\, I(\gamma) \Big].
	\end{align*}
	Thus the term in (\ref{eq:big-derivative}) involving $\mathrm{var}\,X_{2,j}$ cancels as well. This converts (\ref{eq:big-derivative}) to
	\begin{align}
		\nonumber \mathbb{E} \sum_{j=1}^J \sum_{k=1}^J \Bigg[ p_j \mathrm{cov} (X_{1,j},X_{1,k}) p_k \Bigg[  \nonumber &\left(\frac{1}{\gamma^2}-1\right)|I(\gamma)|^{\frac{1}{\gamma^2}-2} \big(  W_\gamma (X_{1,k}) W_\gamma (X_{2,k}) - W_\gamma (X_{1,k}) \big) \\
		\nonumber	&\times \big(  W_\gamma (X_{1,j}) W_\gamma (X_{2,}j) - W_\gamma (X_{1,j}) \big) \Bigg] \\
		\label{eq:kernel}	+p_j \mathrm{cov}\, (X_{2,j},X_{2,k}) p_k \Bigg[  \left(\frac{1}{\gamma^2}-1\right)|I(\gamma)|^{\frac{1}{\gamma^2}-2} &W_\gamma (X_{1,k}) W_\gamma (X_{2,k}) W_\gamma (X_{1,j})  W_\gamma (X_{2,j}) \Bigg] \Bigg],
	\end{align}
	where the double sum is almost surely non-negative. Indeed the terms involving $\mathrm{cov} (X_{1,j},X_{1,k})$ sum to the inner product of the vector
	\begin{equation*}
		\left( p_j \sqrt{\frac{1}{\gamma^2}-1} |I(\gamma)|^{\frac{1}{2\gamma^2}-1} \big(  W_\gamma (X_{1,j}) W_\gamma (X_{2,}j) - W_\gamma (X_{1,j}) \big) \right)_{j=1}^J
	\end{equation*}
	with itself with respect to the kernel $K_1(j,k) = \mathrm{cov} (X_{1,j},X_{1,k})$, while the terms involving $\mathrm{cov} (X_{2,j},X_{2,k})$ sum to the inner product of the vector
	\begin{equation*}
		\left( p_j \sqrt{\frac{1}{\gamma^2}-1} |I(\gamma)|^{\frac{1}{2\gamma^2}-1} W_\gamma (X_{1,j}) W_\gamma (X_{2,}j) \right)_{j=1}^J
	\end{equation*}
	with itself with respect to the kernel $K_2(j,k) = \mathrm{cov} (X_{2,j},X_{2,k})$, and both these kernels are positive semidefinite since they are covariance kernels. To recap, at this point we have shown that 
	\begin{align}\label{eq:step2}
		\mathbb{E} \Bigg[ |I(\gamma)|^{\frac{1}{\gamma^2}-1} \mathrm{sgn}\, I(\gamma) \frac{dI(\gamma)}{d\gamma} \Bigg]\ge 0.
	\end{align}
	\textbf{Step 3: the log-Sobolev inequality.} Now we write
	\begin{align*}
		\frac{d}{d\gamma} \mathbb{E} [ |I(\gamma)|^{1/\gamma^2} ]^{\gamma^2} &= \mathbb{E} [ |I(\gamma)|^{1/\gamma^2} ]^{\gamma^2} \frac{d}{d\gamma} \left[ \gamma^2\log\E[|I(\gamma)|^{1/\gamma^2}] \right] \\
		&= \mathbb{E} [ |I(\gamma)|^{1/\gamma^2} ]^{\gamma^2} \left[ 2\gamma \log\E[|I(\gamma)|^{1/\gamma^2}] + \frac{\gamma^2}{\E[|I(\gamma)|^{1/\gamma^2}]} \frac{d}{d\gamma} \E[|I(\gamma)|^{1/\gamma^2}]  \right].
	\end{align*}
	Since $\E[|I(\gamma)|^{1/\gamma^2}]$ is non-negative, it suffices to clear the denominator in the bracket and prove that the resulting expression is non-negative. Using (\ref{eq:intermediate-derivative}) this expression becomes
	\begin{equation}
		\label{eq:nonneg}	2\gamma \E[|I(\gamma)|^{1/\gamma^2}] \log\E[|I(\gamma)|^{1/\gamma^2}] -\frac{2}{\gamma} \E[|I(\gamma)|^{1/\gamma^2} \log|I(\gamma)|] + \mathbb{E} \Bigg[ |I(\gamma)|^{\frac{1}{\gamma^2}-1} \mathrm{sgn}\, I(\gamma) \frac{dI(\gamma)}{d\gamma} \Bigg].
	\end{equation}
	The sum of the first two terms can be rewritten as
	\begin{align*}
		2\gamma \left( \E[|I(\gamma)|^{1/\gamma^2}] \log\E[|I(\gamma)|^{1/\gamma^2}] - \E[|I(\gamma)|^{1/\gamma^2} \log|I(\gamma)|^{1/\gamma^2}] \right),
	\end{align*}
	for which a lower bound is provided by the Gaussian log-Sobolev inequality~\cite[Cor.~4.2]{gross-lsi} of Gross. This lower bound is
	\begin{align*}
		-4\gamma \E[ |\nabla |I(\gamma)|^{\frac{1}{2\gamma^2}} |^2 ],
	\end{align*}
	where the derivative has to be taken with respect to a basis of independent standard Gaussians. The requisite change of variables is given by $C^{-1/2}$, where $C$ is the covariance kernel of the $X_{1,j}$ and $X_{2,j}$. By independence, the $(i,j),(i',j')$ coordinate of $C$ is zero if $i\ne i'$. We can thus write
	\begin{align*}
		\sum_{j=1}^J \left( \frac{\partial |I(\gamma)|^{\frac{1}{2\gamma^2}}}{\partial Z_{1,j}} \right)^2 &= \sum_{j=1}^J \left( \frac{1}{2\gamma^2}|I(\gamma)|^{\frac{1}{2\gamma^2}-1} \mathrm{sgn}\, I(\gamma) \cdot \sum_{k=1}^J \frac{\partial I(\gamma)}{\partial X_{1,k}} \frac{\partial X_{1,k}}{\partial Z_{1,j}} \right)^2 \\
		&= \frac{1}{4\gamma^4} |I(\gamma)|^{\frac{1}{\gamma^2}-2} \sum_{j=1}^J \left( \sum_{k=1}^J \frac{\partial I(\gamma)}{\partial X_{1,k}} C^{1/2}_{(1,k),(1,j)} \right)^2 \\
		&= \frac{1}{4\gamma^4} |I(\gamma)|^{\frac{1}{\gamma^2}-2} \sum_{k=1}^J \sum_{l=1}^J \frac{\partial I(\gamma)}{\partial X_{1,k}} \frac{\partial I(\gamma)}{\partial X_{1,l}}  \sum_{j=1}^J C^{1/2}_{(1,k),(1,j)}  C^{1/2}_{(1,j),(1,l)},
	\end{align*}
	which we can rewrite as
	\begin{equation*}
		\frac{1}{4\gamma^4}|I(\gamma)|^{\frac{1}{\gamma^2}-2} \sum_{k=1}^J \sum_{l=1}^J p_k p_l \gamma^2 (W_\gamma(X_{1,k})W_\gamma(X_{2,k})-W_\gamma(X_{1,k})) (W_\gamma(X_{1,l})W_\gamma(X_{2,l})-W_\gamma(X_{1,l})) C_{(1,k),(1,l)} .
	\end{equation*}
	Combining the $\frac{1}{\gamma^4}$ and the $\gamma^2$, we see this is the first part of the double sum in (\ref{eq:kernel}) except with $\frac{1}{\gamma^2}-1$ replaced by $\frac{1}{4\gamma^2}$. Likewise the sum of the squared partials w.r.t.\ the $Z_{2,j}$ recovers the second part. We can thus write
	\begin{equation*}
		4\gamma \E[ |\nabla |I(\gamma)|^{\frac{1}{2\gamma^2}} |^2 ] = \frac{\gamma}{1-\gamma^2} \mathbb{E} \Bigg[ |I(\gamma)|^{\frac{1}{\gamma^2}-1} \mathrm{sgn}\, I(\gamma) \frac{dI(\gamma)}{d\gamma} \Bigg].
	\end{equation*} 
	Therefore the expression in (\ref{eq:nonneg}) is bounded below by
	\begin{equation*}
		\left( 1-\frac{\gamma}{1-\gamma^2} \right) \mathbb{E} \Bigg[ |I(\gamma)|^{\frac{1}{\gamma^2}-1} \mathrm{sgn}\, I(\gamma) \frac{dI(\gamma)}{d\gamma} \Bigg],
	\end{equation*}
	which by (\ref{eq:step2}) is non-negative for $\gamma\le 1/2$.
\end{proof}
\section{SLE loop measure and conformal welding}\label{section:sle}
\subsection{Finite-energy weldings}\label{sub:finite}
Largely as in~\cite{kms}, we introduce the following notation for homeomorphisms $\varphi_1$, $\varphi_2$ in $C^{0,\beta}(\sone)$:
\begin{itemize}
	\item Write $e(z)=\exp(2\pi iz)$. 
	\item For $j=1,2$, let $\phihat_j$ be the self-homeomorphism of $[0,1]$ given by $e^{-1} \circ \varphi_j \circ e$. 
	\item Extend $\phihat_j$ to a self-homeomorphism of $\R$ by setting $\phihat_j(n+x) = n+\phihat_j(x)$ for $n\in\Z$ and $x\in[0,1)$.
	\item Define $\Phihat_1\colon \overline{\h}\to\overline{\h}$ to be the (modified as in~\cite{ajks,kms}) Beurling--Ahlfors extension
	\begin{equation*}
	\mathrm{Ext}(\phihat_1)(x+iy)=\begin{cases}
		\frac{1}{2}\int_0^1 \phihat_1(x+ty)+\phihat_1(x-ty) \, dt + i\int_0^1 \phihat_1(x+ty)-\phihat_1(x-ty) \, dt & y\in[0,1] \\
		x+iy+(2-y)\left(\int_0^1 \phihat_1(t)\, dt - \frac{1}{2}\right) & y\in [1,2] \\
		x+iy & y\ge 2
	\end{cases}
	\end{equation*}
	where it is easily checked that the middle expression agrees with the other two at $y=1$ and $y=2$ respectively.
	\item Similarly, define $\Phihat_2\colon\C\setminus\h\to\C\setminus\h$ by $\overline{\mathrm{Ext}(\phihat_2)(\overline{z})}$.
	\item Set $\Phi_j = e\circ\Phihat_j\circ e^{-1}$. 
	\item Let $S_\beta$ be the set of pairs $(\varphi_1,\varphi_2)$ of $C^{0,\beta}$ homeomorphisms of $\sone$ such that: 
	\begin{enumerate}[(i)]
	\item there exists a unique $W^{1,1}_\mathrm{loc}(\C)$ homeomorphism of $\C$ fixing 0, 1 and $\infty$ with Beltrami coefficient\begin{equation*}
		\mu(z) = \begin{cases}
			\mu_{\Phi_1^{-1}}(z) & z\in \D \\
			\mu_{\Phi_2^{-1}}(z) & z\in \C\setminus\overline{\D}
		\end{cases},
	\end{equation*}
	\emph{and}
	\item the image of $\sone$ under this homeomorphism has Lebesgue measure 0.
	\end{enumerate}
	For such $(\varphi_1,\varphi_2)$, denote this homeomorphism by $F_{(\varphi_1,\varphi_2)}$.
\end{itemize}
Recall from \S\ref{sub:beltrami} the relevance of the Beltrami equation to conformal welding: when $F_{(\varphi_1,\varphi_2)}$ exists, one can use the chain rule to compute that the Beltrami coefficients of $F_{(\varphi_1,\varphi_2)}\circ \Phi_1$ and $F_{(\varphi_1,\varphi_2)}\circ \Phi_2$ vanish almost everywhere in $\D$ and in $\C\setminus\overline{\D}$ respectively. These are therefore conformal, and are thus the Riemann maps $f\colon \D\to\Omega$ and $g\colon \C\setminus\overline{\D}\to\Omega^*$ to, respectively, the bounded and unbounded components of $\eta\coloneqq F_{(\varphi_1,\varphi_2)}(\sone)$, chosen so that $f$ fixes 0 and 1 and $g$ fixes 1 and $\infty$. Moreover, $f\circ\varphi_1^{-1} = F_{(\varphi_1,\varphi_2)}|_{\sone} = g\circ\varphi_2^{-1}$, so $f$ and $g$ constitute a solution to the welding problem for $\varphi_2^{-1}\circ\varphi_1$. We remark also that $F_{(\varphi_1,\varphi_2)} = f\circ \Phi_1^{-1}$ is differentiable, with invertible derivative, everywhere in~$\D$, and likewise everywhere in $\C\setminus\overline{\D}$.

The usual conformal welding problem can be seen as starting with one input, the welding homeomorphism, and seeking one output, the welding interface. Since we started with two inputs ($\varphi_1$ and $\varphi_2$, rather than just $\varphi_2^{-1}\circ\varphi_1$), we might feel entitled to seek a corresponding second output in addition to the interface; this is given by the parametrization of $\eta$ given by $F_{(\varphi_1,\varphi_2)}|_{\sone}$, which is both the pushforward of the parametrization of $\sone$ given by $\phi_1$ under $f$ and the pushforward of the parametrization of $\sone$ given by $\phi_2$ under $g$. Put another way, the measure on $\sone$ that gives mass $e^{-1}(\phi_1(e^{i\theta}))$ to the anticlockwise arc from 1 to $e^{i\theta}$ pushes forward under $f$ to the measure on $\eta$ that gives mass $\theta/2\pi$ to the anticlockwise arc of $\eta$ from 1 to $F_{(\varphi_1,\varphi_2)}(e^{i\theta})$. Applying this to our setting, when we weld two GMCs together, $F_{(\varphi_1,\varphi_2)}|_{\sone}$ keeps track of the image GMC on $\eta$.

We will call the choice of solution above (fixing $0$, $1$, $\infty$) the \textbf{normalized solution}; we will also need to consider another solution, the \textbf{principal solution}, defined by (i) and (ii) above but with the requirement to fix $0$, $1$ and $\infty$ replaced by the property that $F(z)-z\to 0$ as $z\to\infty$ (the \textbf{hydrodynamic normalization}). For $(\varphi_1,\varphi_2)\in S_\beta$, since the normalized solution $F_{\varphi_1,\varphi_2}$ is conformal near $\infty$, there is a unique M\"obius map $m$ such that the Laurent series of $m\circ F_{\varphi_1,\varphi_2}$ at~$\infty$ has development $z+O(1/z)$, and this is the principal solution, which we denote $\widetilde{F}_{(\varphi_1,\varphi_2)}$.

The properties of the Beurling--Ahlfors extension and the solution theory for the Beltrami equation (for instance~\cite[Thm~5.1.2]{aim}) readily imply that $S_\beta$ includes all pairs of quasisymmetric homeomorphisms, in particular the Weil--Petersson homeomorphisms given by $\varphi(f)$ for $f\in H^{1/2}(\sone)$. Moreover, the key result of~\cite{kms} is that for $\gamma$ small and $h_1$, $h_2$ GFFs on the unit circle, almost surely we have $\left(\varphi\left(\frac{\gamma}{2}h_1\right),\varphi\left(\frac{\gamma}{2}h_2\right) \right)\in S_\beta$, and in fact~\cite[Thm~1.2]{kms} almost surely the same thing holds simultaneously for \emph{every} post-composition of these measures by rotation.
\subsection{Conformal welding of quantum discs}\label{sub:weld}
In what follows, for convenience we will speak of ``laws'' which are not necessarily probability measures (some of which, like the $\mathrm{SLE}_\kappa$ loop measure $\mu^\kappa$, are not even finite) and of ``sampling'' from such ``laws''; in light of this forewarning we will omit the scare quotes. Recall that~\cite[Thm~1.1]{loop-welding} states that the infinite measures on loop-decorated quantum surfaces given by $\mathrm{QS}\otimes \mu^\kappa$ and $\mathrm{Weld}(\mathrm{QD},\mathrm{QD})\coloneqq \int_0^\infty \mathrm{Weld}(\mathrm{QD}(\ell),\mathrm{QD}(\ell))\,\ell\, d\ell$ are equal up to a multiplicative constant (we caution that this constant depends on $\gamma$). Here $\mathrm{QS}$ is the law of an unmarked $\gamma$-LQG sphere, and $\mathrm{QS}\otimes \mu^\kappa$ is the law of $(\widehat{\C},h^{\widehat{\C}},\eta)$ \emph{as a quantum surface} (i.e., up to M\"obius maps with conformal coordinate change of the field), where the field $h^{\widehat{\C}}$ is such that the law of $(\widehat{\C},h^{\widehat{\C}})$ as a quantum surface is $\mathrm{QS}$ and $\eta$ has law $\mu^\kappa$ and is independent of $h$. Also $\mathrm{QD}(\ell)$ is the law of an unmarked quantum disc with boundary length $\ell$ and $\mathrm{Weld}(\mathrm{QD}(\ell),\mathrm{QD}(\ell))$ is the law of the surface obtained by welding two such independent discs so as to identify two points, each independently chosen from the boundary uniformly according to quantum length. Note that when the loop-decorated quantum surface with the above law is embedded \emph{uniformly} into $\widehat{\C}$, i.e.\ via a sample from the (infinite) invariant measure on the M\"obius group, the law of the embedded loop is $\mu^\kappa$. 

Writing $\p_{\D}^\gamma$ for the law of the Neumann GFF minus $\gamma\log|\cdot|$ on the unit disc, normalized to have mean zero on $\sone$, $\mathrm{QD}$ is the infinite measure on quantum surfaces corresponding to the measure $\p_{\D}^\gamma \otimes e^{-Qc}\, dc$. Given an LGF $h$ on $\sone$, write $\mathring{\ell}(h)$ for the total $\gamma$-LQG boundary length associated to~$h$ and $\ell(h,c) = \mathring{\ell}(h)\cdot e^{\gamma c/2}$ for that associated to $h+c$. Note that $d\ell = \mathring{\ell}(h) e^{\gamma c/2}\cdot \frac{\gamma}{2}\, dc = (\ell \gamma/2)\, dc$, and $e^{-Qc}=(\ell/\mathring{\ell}(h))^{-2Q/\gamma}$. So
\begin{equation*}
\int \int_{\R} e^{-Qc}\, dc \, d\p_{\D}^\gamma(h) = \int \int_0^\infty (\ell/\mathring{\ell}(h))^{-2Q/\gamma} \frac{2}{\gamma\ell} \, d\ell \, d\p_{\D}^\gamma(h)
\end{equation*}
and thus there is a measure on fields on $\D$ such that the corresponding quantum surface has law $\mathrm{QD}(\ell)$ and the field without zero mode has marginal law
\begin{equation*}
\p_{\D}^\gamma(\mathring{h}) \cdot \ell^{-(2Q/\gamma+1)} \cdot \frac{2}{\gamma} \cdot \mathring{\ell}(h)^{2Q/\gamma}.
\end{equation*}
Thus, the welding interface of two quantum discs can be produced by a sample from
\begin{equation}\label{eq:disinteg}
	\iint \int_0^\infty \frac{4}{\gamma^2} \mathring{\ell}(h_1)^{2Q/\gamma}  \mathring{\ell}(h_2)^{2Q/\gamma} \ell^{-4Q/\gamma-1}  \, d\ell \, d\p_{\D}^\gamma(h_1)  \, d\p_{\D}^\gamma(h_2).
\end{equation}
The equality up to a constant of $\mathrm{Weld}(\mathrm{QD},\mathrm{QD})$ and $\mathrm{QS}\otimes \mu^\kappa$ implies that when one samples $h_1$,~$h_2$ and~$\ell$ from this law, solves the welding problem for $R_{U_1}\varphi\left(\frac{\gamma}{2}h_1\right)$ and $R_{U_2}\varphi\left(\frac{\gamma}{2}h_2\right)$ (where $U_1$ and~$U_2$ are chosen uniformly on $\sone$ independently of each other and everything else) and then applies a uniform M\"obius map to the resulting loop, the resulting joint law on the loop and the variable $\ell$ is that of a loop sampled from $\mu^\kappa$ and its $\gamma$-LQG boundary length w.r.t.\ $h^{\widehat{\C}}$, i.e.\ the total mass of the GMC corresponding to the trace of $\frac{\gamma}{2}h^{\widehat{\C}}$ on $\eta$. 

Our measure on \emph{parametrized} loops will be given by sampling independent LGFs $h_1$, $h_2$ and uniforms $U_1$, $U_2$, and defining
\begin{equation}\label{eq:eta-param}
	\mathring{\eta}_\kappa = F_{\left( R_{U_1}\varphi\left(\frac{\gamma}{2}h_1\right), R_{U_2}\varphi\left(\frac{\gamma}{2}h_2\right) \right) }|_{\sone}: \sone \to \C.
\end{equation}
Forgetting the parametrization amounts to considering just the image of $\mathring{\eta}_\kappa$ as a curve in the plane. We will keep the same notation for the unparametrized curve:
\begin{equation}\label{eq:eta-unparam}
	\mathring{\eta}_\kappa = F_{\left( R_{U_1}\varphi\left(\frac{\gamma}{2}h_1\right), R_{U_2}\varphi\left(\frac{\gamma}{2}h_2\right) \right) }(\sone).
\end{equation}
As mentioned in the introduction,~\cite[Lemma~4.8]{fs-welding} shows that the law of the welding homeomorphism fixing 1 for our random loop $\mathring{\eta}_\kappa$ is mutually absolutely continuous with that for the $\mathrm{SLE}_\kappa$ shape measure. If we solve the welding problem for the latter but choose the Riemann maps to respectively fix 0,~1 and 1,~$\infty$, the solution is unique since M\"obius maps are determined by the images of three points. The interface in this unique solution is a natural way to define ``the $\mathrm{SLE}_\kappa$ loop measure normalized to separate 0 from $\infty$ and pass through 1'', and by~\cite[Lemma~4.8]{fs-welding}, its law is mutually absolutely continuous with that of $\mathring{\eta}_\kappa$.

However, mutual absolute continuity is of course not enough to preserve large deviations behaviour. Returning to (\ref{eq:disinteg}) reveals that, in order to pass from our probability measure on loops to the SLE loop measure, one has to account for:
\begin{itemize}
	\item the effect of the uniform M\"obius map;
	\item the weighting by $\mathring{\ell}(h_1)^{2Q/\gamma}  \mathring{\ell}(h_2)^{2Q/\gamma}$;
	\item and the weighting by $\ell^{-4Q/\gamma-1}$.
\end{itemize}
These will be addressed further in forthcoming work. The last item is the fiddliest, due to the delicate dependence of the GMC mass on the loop itself (to illustrate, the expectation of the mass is a multiple of the $1+\gamma^2/8$-dimensional Minkowski content of the loop, which seems difficult to access directly via the welding construction). One could ignore this issue by conditioning on $\ell$; this produces a marginal for the loop that is mutually absolutely continuous with, but not equal to,~$\mu^\kappa$, and crucially the exponent $4Q/\gamma+1=8/\gamma^2+3$ is of the same order as the speed of the LDP, which means that the conditioning should affect the large deviations behaviour. Likely a more tractable choice of disintegrating variable is the zero mode of the whole-plane (quantum sphere) field in an appropriate choice of coordinates. 

The remaining two items are themselves non-trivial. Firstly, any given loop through 1 separating 0 and $\infty$ also has M\"obius images satisfying the same conditions whose contributions to each measure need to be understood. Secondly, since $2Q/\gamma = 1+4/\gamma^2$, $\mathring{\ell}(h_1)^{2Q/\gamma}$ has infinite expectation under $\p_{\D}^\gamma(h_1)$, which immediately puts us out of the realm of the standard LDP. In contrast, for $c<4$ one could deduce an LDP for the law of $\varphi(h_1)$ weighted by $\mathring{\ell}(h_1)^{c/\gamma^2}$ using Varadhan's lemma.
\subsection{Continuity of the solution of the welding problem via the whole-plane Beltrami equation}\label{sub:cty}
We now prove the continuity result that will ultimately allow us to deduce an LDP for the SLE-type loop; this says that the welding interface is a continuous function of the two measures.
\begin{prop}\label{prop:f}
	For each $k>0$, the map
	\begin{equation*}
		F\colon (\varphi_1,\varphi_2)\mapsto F_{(\varphi_1,\varphi_2)},
	\end{equation*}
	from $S_\beta$ with the subspace topology inherited from the product topology on $C^{0,\beta}(\sone,\sone) \times C^{0,\beta}(\sone,\sone)$ to the space of homeomorphisms $\widehat{\C}\to\widehat{\C}$ with the topology of uniform convergence in the spherical metric, is continuous.
\end{prop}
\begin{proof}
	Fix a sequence $((\varphi^n_1,\varphi^n_2))_n$ of pairs in $S_\beta$ converging in $C^{0,\beta}(\sone,\sone) \times C^{0,\beta}(\sone,\sone)$ to some $(\varphi_1,\varphi_2)\in S_\beta$. We will show that $(F_{(\varphi^n_1,\varphi^n_2)})_n$ has a subsequence converging uniformly in the spherical metric to $F_{(\varphi_1,\varphi_2)}$. Since the same holds for any subsequence of $((\varphi^n_1,\varphi^n_2))_n$, this will suffice to establish that $(F_{(\varphi^n_1,\varphi^n_2)})_n$ converges uniformly to $F_{(\varphi_1,\varphi_2)}$. 
	
	Define $\phihat_j^n$, $\Phihat_j^n$ and $\Phi_j^n$ analogously to $\phihat_j$, $\Phihat_j$ and $\Phi_j$, using $(\varphi^n_1,\varphi^n_2)$ in place of $(\varphi_1,\varphi_2)$. Let $\mu_n$ be the Beltrami coefficient of $F_{(\varphi_1^n,\varphi_2^n)}$. Let $K$ be the distortion of $F_{(\varphi_1,\varphi_2)}$ and $K_n$ that of $F_{(\varphi_1^n,\varphi_2^n)}$. Recall the bound~\cite[Lemma~2.2]{kms}
	\begin{equation}\label{eq:dpsi}
		|D\Phihat_j(x+iy)| \le \frac{4|\phihat_j(x+y)-\phihat_j(x-y)|}{y}
	\end{equation}
	for the derivative of the Beurling--Ahlfors extension. The proof uses that $\phihat_j$ is increasing, but the same argument applies to $\Phihat^n_j-\Phihat_j$ to give the weaker estimate
	\begin{equation}\label{eq:dpsidif}
		|D(\Phihat_j^n(x+iy)-\Phihat_j(x+iy))| \le \frac{8\,\mathrm{osc}(\phihat^n_j-\phihat_j,[x-y,x+y])}{y}.
	\end{equation}
	In particular, the derivatives of $\Phihat_j^n$ tend to those of $\Phihat_j$ almost everywhere.	Using the bound (\ref{eq:dpsi}) again and the identity (\ref{eq:kj}), we can compute as in the proof of~\cite[Lemma~2.4]{kms}:
	\begin{align*}
		\int_{e^{-2\pi}\le|(\Phi_1^n)^{-1}(z)|\le 1} K_n(z) \, dz &= \int_{e^{-2\pi}\le|w|\le 1} K_{\Phi_1^n}(w) J(w,\Phi_1^n) \, dw\\
		&= \int_{e^{-2\pi}\le|w|\le 1} |D\Phi_1^n(w)|^2 \, dw \\
		&\le c\int_0^1 \int_0^1 |D\Phihat_1^n(x+iy)|^2 \, dx \, dy \\
		&\le 16c\int_0^1 \int_0^1 \frac{|\phihat_1^n(x+y)-\phihat_1^n(x-y)|^2}{y^2} \, dx\, dy \\
		&\le 16c\int_0^1 \int_0^1 \frac{Cy^{2\beta}}{y^2} \, dx\, dy < \infty
	\end{align*}
	where $c$ and $C$ are constants not depending on $n$. A similar argument applies on the set $\{1\le|(\Phi_2^n)^{-1}(z)|\le e^{2\pi} \}$. Moreover, the $K_n$ are locally $L^\infty$-bounded away from $\sone$ (this follows from~\cite[Thm~2.6]{ajks}). This implies that the $F_{(\varphi_1^n,\varphi_2^n)}$, and by the same token the $\widetilde{F}_{(\varphi_1^n,\varphi_2^n)}$, are $W^{1,1}_\mathrm{loc}$ homeomorphisms of $\C$ with locally $L^1$-bounded distortions $K_n$. 
	
	We can thus apply~\cite[Thm~1.3]{hk} (which is based on using the identity (\ref{eq:kj}) for the inverse map) to find that the inverses $\widetilde{F}^{-1}_{(\varphi_1^n,\varphi_2^n)}$ are in $W^{1,2}_\mathrm{loc}$, with $D\widetilde{F}^{-1}_{(\varphi_1^n,\varphi_2^n)}$ locally $L^2$-bounded. Since the integral of $|D\widetilde{F}^{-1}_{(\varphi_1^n,\varphi_2^n)}|^2$ on a set $A$ is transformed by (\ref{eq:kj}) into the integral of $K_n$ on $\widetilde{F}_{(\varphi_1^n,\varphi_2^n)}(A)$, we need to check that, for each $R>0$, $\widetilde{F}_{(\varphi_1^n,\varphi_2^n)}(R\overline{\D})$ is bounded uniformly in $n$. This follows from the fact that, by definition of the Beurling--Ahlfors extension, $\widetilde{F}_{(\varphi_1^n,\varphi_2^n)}$ is conformal on $\C\setminus e^{4\pi} \overline{\D}$, so by the Koebe quarter theorem we have $\widetilde{F}_{(\varphi_1^n,\varphi_2^n)}(\C\setminus R\overline{\D}) \supseteq \C\setminus 4R\overline{\D}$ whenever $R\ge e^{4\pi}$. 
	
	The Banach--Alaoglu theorem, along with the fact that each $\widetilde{F}^{-1}_{(\varphi_1^n,\varphi_2^n)}(0)$ lies in $4e^{4\pi}\overline{\D}$ (by the same Koebe quarter theorem argument), now implies the existence of a subsequential limit of the $\widetilde{F}^{-1}_{(\varphi_1^n,\varphi_2^n)}$, where the convergence is weak in $W^{1,2}_\mathrm{loc}$. Moreover, given the local $L^2$-boundedness of the $D\widetilde{F}^{-1}_{(\varphi_1^n,\varphi_2^n)}$, \cite[Thm~20.1.1]{aim} implies that the $\widetilde{F}^{-1}_{(\varphi_1^n,\varphi_2^n)}$ have uniform modulus of continuity on each bounded set, so by passing to a further subsequence and using the Arzel\`a--Ascoli theorem we can assume uniform convergence on compacts to a limit $G$. Due to the normalization of the $\widetilde{F}_{(\varphi_1^n,\varphi_2^n)}$ at infinity and the Koebe quarter theorem, we can upgrade this to uniform convergence with respect to the spherical metric on $\widehat{\C}$ (after extending all these maps to $\widehat{\C}$ by requiring them to fix $\infty$).
	
	The next task is to show that this limit $G$ is equal to $\widetilde{F}^{-1}_{(\varphi_1,\varphi_2)}$. Since $\widetilde{F}_{(\varphi_1^n,\varphi_2^n)}$ sends sets of measure zero to sets of measure zero (by assumption for subsets of $\sone$, and otherwise because $\widetilde{F}_{(\varphi_1^n,\varphi_2^n)}$ is differentiable with invertible derivative away from $\sone$) and has non-zero Jacobian away from $\sone$, we can use the chain rule as in~\cite[(2.51)]{aim} to show that $\widetilde{F}^{-1}_{(\varphi_1^n,\varphi_2^n)}$ has a Beltrami coefficient equal almost everywhere to$$\widetilde{\mu}_n(z) = -\mu_n(w) \frac{\partial_z \widetilde{F}_{(\varphi_1^n,\varphi_2^n)}(w) }{J(w, \widetilde{F}_{(\varphi_1^n,\varphi_2^n)})}, $$where $w=\widetilde{F}^{-1}_{(\varphi_1^n,\varphi_2^n)}(z)$ and $J$ is the Jacobian. Using the almost everywhere convergence of the derivatives of $\widehat{\Phi}_j^n$ to those of $\Phihat_j$, we find that $\widetilde{\mu}_n$ converges almost everywhere to $\widetilde{\mu}$ defined analogously to $\widetilde{\mu}_n$ but with $\widetilde{F}_{(\varphi_1,\varphi_2)}$ in place of $\widetilde{F}_{(\varphi_1^n,\varphi_2^n)}$. By another application of the chain rule, we find that $\widetilde{\mu}$ is equal almost everywhere to the Beltrami coefficient of $\widetilde{F}^{-1}_{(\varphi_1,\varphi_2)}$. Moreover, $G$ must satisfy the same Beltrami equation (i.e., with coefficient $\mu$), as can be seen by following the proof of the ``good approximation lemma''~\cite[Lemma~5.3.5]{aim} but replacing the assumption of non-degeneracy by the local $L^2$-boundedness of $D\widetilde{F}^{-1}_{(\varphi_1^n,\varphi_2^n)}$.
	
	Since $\widetilde{F}^{-1}_{(\varphi_1,\varphi_2)}$ is a $W^{1,2}_\text{loc}$ homeomorphism of $\mathbb{C}$, a Stoilow factorization holds for the Beltrami equation satisfied by both $G$ and $\widetilde{F}^{-1}_{(\varphi_1,\varphi_2)}$ even in the case where this equation is degenerate (see~\cite[Thm~20.4.19]{aim} -- in fact, the existence of a homeomorphic solution allows one to assume slightly less regularity than $W^{1,2}_\text{loc}$). Namely $G$ can be written as $H \circ \widetilde{F}^{-1}_{(\varphi_1,\varphi_2)}$ where $H$ is holomorphic.  Thus in particular $G$ is open and discrete. Moreover, by~\cite[Thm~20.1.4]{aim}, as the uniform limit of the homeomorphisms $\widetilde{F}^{-1}_{(\varphi_1^n,\varphi_2^n)}$ in the spherical metric, $G$ is \emph{topologically monotone}, that is, $G$ is continuous and surjective and preimages of points are connected. Discreteness and monotonicity straightforwardly imply that $G$ is injective, which completes the proof that $G$ is a homeomorphism. Now $H$ is entire and injective and thus affine, and since $G$ and $\widetilde{F}^{-1}_{(\varphi_1,\varphi_2)}$ are both hydrodynamically normalized they must be equal. Then, since $\widetilde{F}^{-1}_{(\varphi_1^n,\varphi_2^n)}$ converges locally uniformly, the M\"obius maps taking the principal solution $\widetilde{F}^{-1}_{(\varphi_1^n,\varphi_2^n)}$ to the normalized solution $F^{-1}_{(\varphi_1^n,\varphi_2^n)}$ converge locally uniformly, so $F^{-1}_{(\varphi_1^n,\varphi_2^n)}$ must converge locally uniformly to $F^{-1}_{(\varphi_1,\varphi_2)}$.
	
	Because $F^{-1}_{(\varphi_1^n,\varphi_2^n)}$ converges to $F^{-1}_{(\varphi_1,\varphi_2)}$ uniformly w.r.t.\ the spherical metric $d$, we quickly see that $F_{(\varphi_1^n,\varphi_2^n)}$ converges to $F_{(\varphi_1,\varphi_2)}$ uniformly w.r.t.\ the spherical metric. Indeed, since $\widehat{\C}$ with the spherical metric is compact, given $\ve > 0$, there exists $\delta > 0$ such that $d(z_1,z_2) < \delta$ implies $d(F_{(\varphi_1,\varphi_2)}(z_1),F_{(\varphi_1,\varphi_2)}(z_2)) < \ve$. Thus, if $n$ is taken large enough that we have the uniform bound $\|F^{-1}_{(\varphi_1^n,\varphi_2^n)} - F^{-1}_{(\varphi_1,\varphi_2)}\|_\infty < \delta$, then for any $z\in\widehat{\C}$, we have$$ d\big(F^{-1}_{(\varphi_1,\varphi_2)}( F_{(\varphi_1^n,\varphi_2^n)}(z)), z\big) = d\bigg(F^{-1}_{(\varphi_1,\varphi_2)}\big( F_{(\varphi_1^n,\varphi_2^n)}(z)\big), F^{-1}_{(\varphi_1^n,\varphi_2^n)} \big( F_{(\varphi_1^n,\varphi_2^n)} (z)\big)\bigg) < \delta $$and thus$$d \big(F_{(\varphi_1^n,\varphi_2^n)}(z), F_{(\varphi_1,\varphi_2)}(z)\big) = d\left( F_{(\varphi_1,\varphi_2)} \bigg( F^{-1}_{(\varphi_1,\varphi_2)}( F_{(\varphi_1^n,\varphi_2^n)}(z))   \bigg) , F_{(\varphi_1,\varphi_2)} \big( z \big)  \right) < \ve.$$We thus have the required local uniform convergence w.r.t.\ the Euclidean metric.
\end{proof}
\subsection{Identifying the rate function}\label{sub:rate}
First of all, we explain why the construction of the isometric welding of discs in the finite-energy setting from~\cite[Thm~3.7]{vw-interplay} allows the sum of the Dirichlet energies of the two fields to be expressed in terms of the welding interface. We use the results of~\cite[\S3.2]{vw-interplay} but we deal differently with the mismatch between the Loewner and Dirichlet energies in the disc setting. Namely, in order to obtain the loop Loewner energy, Viklund and Wang add a curvature term to the Dirichlet energy in the action functional for the fields. However, since for our measure the Dirichlet energy actually should be the appropriate rate function on the GMC side, we instead have to add an electrical thickness term on the other side of the identity. In fact two such terms will appear, one of them not obviously a multiple of the electrical thickness -- though we show now that it is.
\begin{prop}\label{prop:xi}
Let $\eta$ be an analytic Jordan curve separating $0$ from $\infty$ and define
	\begin{equation}\label{eq:xi}
		\xi(\eta) = \inf\{ \mathcal{D}_{\C}(\phi) + 4(\phi(\infty)-\phi(0)): \phi\in C(\C)\cap C^1(\C\setminus\eta), \mathcal{D}_{\C}(\phi)<\infty \}.
	\end{equation}
	Then $\xi(\eta)=-2\vartheta(\eta)$, with the infimum attained by the harmonic extension to $\C$ of $-\log|\cdot|$ on $\eta$.
\end{prop}
\begin{figure}[!h]
	\includegraphics[width=0.4\textwidth]{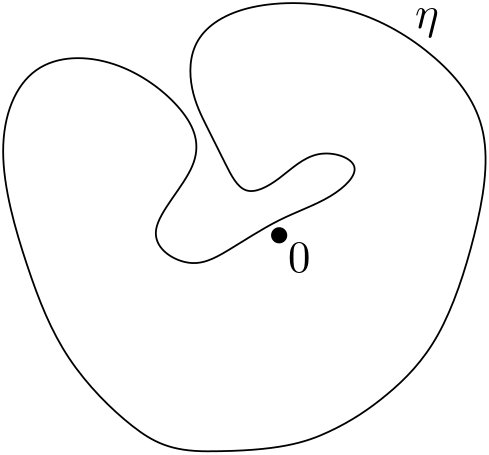}
	\centering
	\caption{It is intuitive that if $\phi$ is the harmonic extension to $\C$ of $-\log|z|$ on $\eta$ then $\phi(\infty)<\phi(0)$.}
	\label{fig:xi-negative}
\end{figure}
\begin{proof}
	Taking $\phi$ constant shows $\xi(\eta)\le 0$. If $\phi$ is non-constant, then for $x\in\R$ we have
	\begin{equation*}
	\mathcal{D}_{\C}(x\phi) + 4(x\phi(\infty)-x\phi(0)) = \left(x \sqrt{\mathcal{D}_{\C}(\phi)} + 2\frac{\phi(\infty)-\phi(0)}{\sqrt{\mathcal{D}_{\C}(\phi)}}  \right)^2 - 4\frac{(\phi(\infty)-\phi(0))^2}{\mathcal{D}_{\C}(\phi)},
	\end{equation*}
	so it suffices to maximize the scale-invariant quantity $ 4\frac{(\phi(\infty)-\phi(0))^2}{\mathcal{D}_{\C}(\phi)}$. Let $\Omega$ and $\Omega^*$ respectively be the bounded and unbounded components of $\C\setminus\eta$. Define
	\begin{equation}
		\phi_0(z) = \begin{cases}
			G_{\Omega}(z,0)+\log|z| & z\in\overline{\Omega}, \\
			-G_{\Omega^*}(z,\infty)+\log|z| & z\in\overline{\Omega^*},
		\end{cases}
	\end{equation}
	where $G_D(\cdot,w)$ denotes the Dirichlet Green's function in $D$ with pole at $w$. Note that the definitions on both sides agree on $\eta$, since $\phi_0$ is just the harmonic extension to $\C$ of the function $z\mapsto \log|z|$ on $\eta$. By~\cite[Thm~2.5]{gm-harmonic}, the normal derivative of $G_D(\cdot,w)$ gives $-2\pi$ times the density of the harmonic measure on $\partial D$ seen from $w$ w.r.t.\ arclength, whilst $\phi_0|_{\Omega}$ and $\phi_0|_{\Omega^*}$ each extend to harmonic functions in a neighbourhood of $\eta$, so we can compute using Green's theorem
	\begin{equation}\label{eq:greens}
		\langle \phi, \phi_0 \rangle_{\mathcal{D}(\C)} = \frac{1}{\pi}\left(   \int_{\partial\Omega^*} \phi \cdot \partial_n\phi_0 \, ds + \int_{\partial\Omega} \phi \cdot \partial_n\phi_0 \, ds  \right) = 2(\phi(\infty)-\phi(0)),
	\end{equation}
	where $\partial_n$ denotes the outward-pointing normal derivative. Here the two terms involving the normal derivatives of $\log|z|$ cancel, since the normal has opposite orientation in each. Therefore, the Cauchy--Schwarz inequality for the Dirichlet inner product gives
	\begin{equation*}
		4(\phi(\infty)-\phi(0))^2 \le \mathcal{D}_{\C}(\phi_0) \mathcal{D}_{\C}(\phi) = 2(\phi_0(\infty)-\phi_0(0))\mathcal{D}_{\C}(\phi),
	\end{equation*}
	with equality attained by $\phi_0$. Let $\widetilde{g}\colon \C\setminus\overline{\D}\to\Omega^*$ be the Riemann map chosen such that $\widetilde{g}(z)=bz+O(1)$ as $z\to\infty$, with $b>0$; then $\phi_0(\infty)$ is by definition minus the Robin's constant for $\overline{\Omega}$, and therefore $\phi_0(\infty)=\log b=\log|\widetilde{g}'(\infty)|$ due to the equality of logarithmic capacity and outer conformal radius (see~\cite[Exercise~2-2]{ahlfors-ci} or~\cite[Cor.~11.1]{pommerenke-uf}). Likewise, let $\widetilde{f}\colon \D\to\Omega$ be the Riemann map chosen such that $\widetilde{f}(z)=az+O(|z|^2)$ as $z\to 0$, with $a>0$; then setting $\mho=\{1/z: z\in\Omega\}$, the map $z\mapsto 1/\widetilde{f}(1/z)$ sends $\C\setminus\overline{\D}$ to $\mho$ and has development $z/a+O(1)$ at $\infty$, so, since $G_\Omega(z,0)=G_\mho(1/z,\infty)$ by conformal invariance, $\phi_0(0)$ is the Robin's constant for $\mho$ and thus equals $\log a$. Thus   $-\phi_0(0)=-\log|\widetilde{f}'(0)|$, so we have $2(\phi_0(\infty)-\phi_0(0))=2\vartheta(\eta)$. By (\ref{eq:greens}) we have $\mathcal{D}_{\C}(\phi_0)=2\vartheta(\eta)$, so the infimum defining $\xi(\eta)$ is indeed attained by $-\phi_0$.
\end{proof}
Figure~\ref{fig:xi-negative} may provide helpful intuition for the above proposition. A Brownian motion started from~0 is much more likely than one started from $\infty$ (or from $w$ with $|w|$ large) to first hit $\eta$ where $-\log|z|$ is large, i.e. where $|z|$ is small. This means that $\phi(\infty)<\phi(0)$, where $\phi$ is the harmonic extension to $\C$ of $-\log|z|$ on $\eta$. Prop.~\ref{prop:xi} says that the same holds for every $C^1$ loop $\eta$ separating~0 from $\infty$; this reflects the intuition that points of small modulus cannot be cut off from 0 by points of larger modulus.
\begin{prop}\label{prop:ub-finite}
	Let $(\varphi_1,\varphi_2)\in S_\beta$ and let $F_{(\varphi_1,\varphi_2)}$ be defined as in Prop.~\ref{prop:f}.
	 Then if $\eta$ is the curve given by $F_{(\varphi_1,\varphi_2)}(\sone)$, we have
	\begin{equation}\label{eq:ub-finite}
		I_L (\eta) + 2\vartheta(\eta) \le I_D(\varphi_1)+I_D(\varphi_2).
	\end{equation}
	In fact, for such $\eta$ we have
	\begin{equation}\label{eq:ub-equality}
		I_L (\eta) + 2\vartheta(\eta) = \inf\left\{ I_D(\widetilde{\varphi}_1)+I_D(\widetilde{\varphi}_2): (\widetilde{\varphi}_1,\widetilde{\varphi}_2)\in S_\beta, F_{(\widetilde{\varphi}_1,\widetilde{\varphi}_2)}(\sone) = \eta \right\}.
	\end{equation}
\end{prop} 
\begin{proof}
	\textbf{Part 1.} First we establish the inequality (\ref{eq:ub-finite}), to which end we may assume $\varphi_1=\varphi(u)$ and $\varphi_2=\varphi(v)$ where $u,v\in H^{1/2}(\sone)$, since otherwise the right-hand side is infinite. Extend $u$ and~$v$ harmonically to $\overline{\D}$ and $\C\setminus\D$ respectively. Let $z_u=\log\int e^u$ and $z_v=\log\int e^v$. Also let $\Omega$ be the bounded component of $\C\setminus\eta$ and $\Omega^*$ the unbounded component, and let $f\colon \D\to\Omega$, $g\colon\C\setminus{\overline{\D}}\to\Omega^*$ be the conformal maps such that $f$ fixes 0 and 1 and $g$ fixes 1 and $\infty$. Then by~\cite[Thm~3.7]{vw-interplay} we have
	\begin{align*}
		\mathcal{D}_\D (u) + \mathcal{D}_{\C\setminus\overline{\D}} (v) = \mathcal{D}_\C (\phi) +  (\eta) &- \frac{2}{\pi} \int_{\sone} (u(z)-z_u)\, dz + \frac{2}{\pi} \int_{\sone} (v(z)-z_v) \, dz \\
		= \mathcal{D}_\C (\phi) +  (\eta) &- \frac{2}{\pi} \left( \int_{\sone} \phi(f(z)) + \log|f'(z)|  \,dz\right) \\
		&+ \frac{2}{\pi} \int_{\sone} \phi(g(z)) + \log|g'(z)| \,dz,
	\end{align*}
	where $\phi$ is a function with finite whole-plane Dirichlet energy such that
	\begin{equation}\label{eq:phi}
		\phi(z) = \begin{cases}
			(u-z_u-\log|f'|)\circ f^{-1}(z), & z\in\Omega; \\
			(v-z_v-\log|g'|)\circ g^{-1}(z), &z\in\Omega^*.
			\end{cases}
	\end{equation}
	The meaning of $\phi$ is that the probability measure proportional to $e^{\phi}|dz|$ on $\eta$ is both the pushforward under $f$ of the probability measure proportional to $e^u|dz|$ on $\sone$ and the pushforward under $g$ of the probability measure proportional to $e^v|dz|$ on $\sone$. Included in the proof of~\cite[Thm~3.7]{vw-interplay} (or that of its half-plane analogue~\cite[Thm~3.2]{vw-interplay}) is the statement that this $\phi$ is well-defined arclength-a.e.\ on $\eta$. The definition uses the \emph{Jonsson--Wallin trace} whereby, for instance, one extends $\phi|_{\Omega}$ to a function of finite whole-plane Dirichlet energy, then defines $\phi(z)$ as a limit of the average of the extension of $\phi$ on $B_r(z)$ as $r\to 0$. In our case, for arclength-a.e.\ $z\in\eta$, the limit exists and agrees with the corresponding limit starting with $\phi|_{\Omega^*}$, regardless of the choices of Sobolev extensions to $\C$. For more details, see~\cite[Appendix~A]{vw-interplay}.
	
	Since $\phi\circ f$ and $\phi\circ g$ are harmonic in $\overline{\D}$ and $\C\setminus\D$ respectively, the mean value property gives$$\int_{\sone} \phi(f(z))\, dz =2\pi \phi(f(0)) =2\pi\phi(0)$$and likewise$$\int_{\sone} \phi(g(z))\, dz =2\pi \phi(g(\infty))=2\pi\phi(\infty).$$(Here, since $g$ and $\varphi$ have finite Dirichlet energy, there is no issue with defining them at $\infty$ by continuity.) Similarly, we have
	\begin{equation*}
	 \frac{2}{\pi}\int_{\sone} \log|g'(z)| \,dz = 4\log|g'(\infty)|, \quad \frac{2}{\pi} \int_{\sone} \log|f'(z)| \,dz =4\log|f'(0)|.
	\end{equation*}
	Finally, $\mathcal{D}_\D(u) =  \|u\|_{H^{1/2}(\sone)}^2$ by Douglas' formula, and $ \|u\|_{H^{1/2}(\sone)}^2=I_D(\varphi_1)$ by definition of $I_D$. Likewise $\mathcal{D}_{\C\setminus\overline{\D}} (v) = I_D(\varphi_2)$.
	Thus we have
	\begin{equation}\label{eq:equality-with-xi}
		\mathcal{D}_\D (u) + \mathcal{D}_{\C\setminus\overline{\D}} (v) =  I_L (\eta) + \mathcal{D}_\C (\phi) + 4(\phi(\infty)-\phi(0)) + 4\vartheta(\eta).
	\end{equation}
	Observe that, since we have chosen the parametrization of $\eta$ to be given by $F_{(\varphi(u),\varphi(v))} = f\circ\varphi(u)^{-1}$ on $\sone$, (\ref{eq:phi}) agrees with (\ref{eq:phieta}), and thus the right-hand side of (\ref{eq:equality-with-xi}) agrees with (\ref{eq:phieta-rate}).
	
	Now assume that $u$ and $v$ are trigonometric polynomials. In this case, by Remark~\ref{rem:phi-analytic}, $\varphi$ is continuous on $\eta$, so (\ref{eq:ub-finite}) follows from Prop.~\ref{prop:xi}. In general, letting $\eta^m=F_{(\varphi_m(u),\varphi_m(v))}$, we have
	\begin{equation*}
		I_L(\eta^m)+2\vartheta(\eta^m) \le I_D(\varphi_m(u))+I_D(\varphi_m(v)).
	\end{equation*}
	As $m\to\infty$, the right-hand side tends to $I_D(\varphi(u))+I_D(\varphi(v))$, whereas since the Beurling--Ahlfors extensions of $\varphi_m(u)$ and $\varphi_m(v)$ tend to those of $\varphi(u)$ and $\varphi(v)$ uniformly, the Riemann maps $f_m\colon \D\to\Omega_m$, $g_m\colon \C\setminus\overline{\D}\to\Omega_m^*$ to the interior and exterior of $\eta^m$ tend locally uniformly to those to the interior and exterior of $\eta$, from which we find that $\vartheta(\eta^m)\to\vartheta(\eta)$ and $\liminf_{m\to\infty} I_L(\eta^m) \ge I_L(\eta)$. This completes the proof of the first part of the proposition.
	
	\textbf{Part 2.} Turning to the proof of (\ref{eq:ub-equality}), we may assume that $\eta$ has finite Loewner energy, since otherwise $\eta$ cannot be obtained as a welding of two finite-energy homeomorphisms (e.g., by the first part of the proposition), so both sides of (\ref{eq:ub-equality}) are infinite. We just need to show that the infimum is attained.
	
	Let $f$ and $g$ be the uniformizing maps for the complementary components of $\eta$ normalized as above. Choosing $\phi$ to be harmonic in $\C\setminus\eta$, define $u$ and $v$ on $\overline{\D}$ and $\C\setminus\D$ respectively by $u = \phi\circ f + \log|f'|$ and $v=\phi\circ g+\log|g'|$. Then (\ref{eq:equality-with-xi}) holds by~\cite[Thm~3.6]{vw-interplay}. Moreover, $\varphi(u|_{\sone})\circ f^{-1}=\varphi(v|_{\sone})\circ g^{-1}$ on $\eta$, which can be seen by noting that $f$, $g$, $\varphi(u|_{\sone})$ and $\varphi(v|_{\sone})$ all fix 1 and the pushforward of the measure $e^u|dz|$ on $\sone$ by $f$ and that of $e^v|dz|$ by $g$ both agree with the measure $e^\phi |dz|$ on $\eta$. Thus, defining $\Phi(u)$ and $\Phi(v)$ to be the Beurling--Ahlfors extensions of $\varphi(u|_{\sone})$ and $\varphi(v|_{\sone})$ on $\overline{\D}$ and $\C\setminus \D$ respectively, we see that $f\circ \Phi(u)^{-1}$ and $g\circ\Phi(v)^{-1}$ agree on $\sone$, which means that they piecewise define a homeomorphism of $\C$ fixing 0, 1 and $\infty$ with the same Beltrami coefficient as $F_{(\varphi(u|_{\sone}),\varphi(v|_{\sone}))}$. The two homeomorphisms must be equal, since $(\varphi(u|_{\sone}),\varphi(v|_{\sone}))\in S_\beta$ due to having finite energy. In particular $F_{(\varphi(u|_{\sone}),\varphi(v|_{\sone}))}(\sone)=\eta$. Assuming $\eta$ is analytic, taking $\phi$ to attain the infimum defining $\xi(\eta)$, i.e.\ $\phi(z)=-\log|z|$, and using (\ref{eq:equality-with-xi}) together with Prop.~\ref{prop:xi}, we have$$I_D(\varphi(u|_{\sone}))+I_D(\varphi(v|_{\sone}))=I_L(\eta)+2\vartheta(\eta)$$as desired. 
	
	Now suppose $\eta$ is Weil--Petersson but not necessarily analytic. It suffices to check that if $\phi$ is the harmonic extension to $\C$ of $-\log|\cdot|$ on $\eta$, then $\mathcal{D}_{\C}(\phi)+4(\phi(\infty)-\phi(0))\le -2\vartheta(\eta)$. Write $F$ for the harmonic extension to $\D$ of $-\log|f|$ on $\sone$, and write $G$ for the harmonic extension to $\C\setminus\overline{\D}$ of $-\log|g|$ on $\sone$. We have$$\mathcal{D}_{\Omega}(\phi) = \mathcal{D}_{\D}(F) = \frac{1}{\pi}\int_{\D} \left| \nabla F(z) \right|^2\, dz, \quad \mathcal{D}_{\Omega^*}(\phi) =\mathcal{D}_{\C\setminus\overline{\D}}(G)= \frac{1}{\pi}\int_{\C\setminus\overline{\D}} \left| \nabla G(z)\right|^2\, dz.$$Moreover, since $f$ and $g$ preserve harmonicity, for $r\in(0,1)$ we have$$\phi(0)=\frac{1}{2\pi r}\int_{r\sone}\log |f(z)|\, dz, \quad \phi(\infty)=\frac{r}{2\pi}\int_{\frac{1}{r}\sone}\log |g(z)|\, dz.$$Consider as before the approximations $\eta^m$ given by the Fourier truncations, which are analytic by Remark~\ref{rem:phi-analytic}, and define $\phi_m$ to be the harmonic extension to $\C$ of $-\log|\cdot|$ on $\eta^m$; write $F_m$ for the harmonic extension to $\D$ of $-\log|f_m|$ on $\sone$, and write $G_m$ for the harmonic extension to $\C\setminus\overline{\D}$ of $-\log|g_m|$ on $\sone$. Then we have
	\begin{align*}
		-2\vartheta(\eta_m)&=\mathcal{D}_{\C}(\phi_m)+4(\phi_m(\infty)-\phi_m(0))\\
		&= \frac{1}{\pi}\int_{\D} \left| \nabla F_m(z) \right|^2\, dz+\frac{1}{\pi}\int_{\C\setminus\overline{\D}} \left| \nabla G_m(z)\right|^2\, dz+\frac{2}{\pi}\left( \int_{\sone}\log |g_m(z)|\, dz - \int_{\sone}\log |f_m(z)|\, dz  \right) \\
		&\ge\frac{1}{\pi}\int_{r\D} \left| \nabla F_m(z) \right|^2\, dz+\frac{1}{\pi}\int_{\C\setminus\frac{1}{r}\overline{\D}} \left| \nabla G_m(z)\right|^2\, dz+\frac{2}{\pi}\left( \int_{\sone}\log |g_m(z)|\, dz - \int_{\sone}\log |f_m(z)|\, dz  \right).
	\end{align*}
	By Prop.~\ref{prop:finite-energy-in-x}, Prop.~\ref{prop:f} and convergence of the Beurling--Ahlfors extensions, we have uniform convergence of $f_m$ and $g_m$ to $f$ and $g$ respectively even when extended to $\sone$. Thus we have $F_m\to F$ and $G_m\to G$ uniformly, and by Cauchy's integral formula we have \emph{local} uniform convergence for the derivatives. So the last expression tends to
	\begin{align*}
		\frac{1}{\pi}\int_{r\D} \left| \nabla F(z) \right|^2\, dz+\frac{1}{\pi}\int_{\C\setminus\frac{1}{r}\overline{\D}} \left| \nabla G(z)\right|^2\, dz+\frac{2}{\pi}\left( \int_{\sone}\log |g(z)|\, dz - \int_{\sone}\log |f(z)|\, dz  \right),
	\end{align*}
	which is therefore bounded above by $\lim_{m\to\infty} -2\vartheta(\eta_m)=-2\vartheta(\eta)$. Sending $r\uparrow 1$ now gives the desired result. Observe that $\phi(z)=-\log|z|$ corresponds to the probability measure on $\eta$ whose density w.r.t.\ arclength is $\frac{1}{|z|}$.
\end{proof}
\begin{remark}\label{rem:ub-finite}
	The last part of the above proof actually shows that Prop.~\ref{prop:xi} holds when $\eta$ is Weil--Petersson, without requiring $\eta$ to be analytic. The Green's theorem computation in Prop.~\ref{prop:xi} is not directly applicable to all Weil--Petersson $\eta$, since Weil--Petersson loops may even fail to be $C^1$ due to infinite spirals, as sketched in~\cite[\S4.2]{rw-loops}.
\end{remark}
\begin{lemma}\label{lem:id-good}
	$I_D$ is a rate function (that is, lower semicontinuous) on $L^\infty(\sone)$ and on $C^{0,\beta}(\sone)$.
\end{lemma}
\begin{proof}
	The stronger statement of the two is lower semicontinuity on $L^\infty$, so suppose that $\varphi_n\to\varphi$ in $L^\infty$ and $I_D(\varphi_n)\le c < \infty$ for all $n$. Write $F_n$ for $F_{(\varphi_n,\mathrm{id})}$ and write $\Omega_n$, $\eta_n$, $\Omega_n^*$ for $F_n(\D)$, $F_n(\sone)$, $F_n(\C\setminus\overline{\D})$. Write $f_n$, $g_n$ for the Riemann maps $\D\to\Omega_n$, $\C\setminus\overline{\D}\to\Omega_n^*$ respectively fixing $0$, $1$ and $1$, $\infty$.  Note that $f_n$ and $g_n$ both extend to $\sone$. Our goal now is to show that $\liminf_{n\to\infty} \|\log|\varphi_n'|\|_{\dot{H}^{1/2}(\sone)}\ge\|\log|\varphi'|\|_{\dot{H}^{1/2}(\sone)}$. Since $\dot{H}^{1/2}(\sone)$ embeds compactly into $L^2(\sone)$, we can already assume by taking subsequences that $\log|\varphi_n'|$ converges almost everywhere and in $L^2(\sone)$.
	
	Since we have $\log|\varphi_n'|$ bounded in $\dot{H}^{1/2}$-norm, the first part of Prop.~\ref{prop:ub-finite} gives that the Loewner energies of the $\eta_n$ are bounded; this implies, by~\cite[Prop.~2.9]{rw-loops}, that they are all $K$-quasicircles for some $K$ independent of $n$. This in turn implies that the $\varphi_n$ are uniformly quasim\"obius, so their Beurling--Ahlfors extensions $\Phi_n\colon \overline{\D}\to\overline{\D}$ are uniformly quasiconformal. Moreover, if $\Phi$ is the corresponding Beurling--Ahlfors extension of $\varphi$, then the Beltrami coefficient of $F_n$ tends to that of $\Phi^{-1}$ almost everywhere in $\D$ and vanishes almost everywhere in $\C\setminus\overline{\D}$. Thus we can apply the ``good approximation lemma''~\cite[Lemma~5.3.5]{aim} to see that $F_n\to F$ uniformly on compacts, where $F$ is a normalized solution of the Beltrami equation in $\C$ with coefficient $\mu_{\Phi^{-1}}\mathbf{1}_{\D}$. Write $\Omega$, $\eta$, $\Omega^*$ for $F(\D)$, $F(\sone)$, $F(\C\setminus\overline{\D})$ and write $f$, $g$ for the Riemann maps $\D\to\Omega$, $\C\setminus\overline{\D}\to\Omega^*$ respectively fixing $0$, $1$ and~$1$,~$\infty$. Note that $f$ and $g$ both extend to $\sone$.
	
	Next, $\Phi_n\to\Phi$ uniformly. Thus, $f_n=F_n\circ \Phi_n \to F\circ \Phi= f$ uniformly on $\overline{\D}$, and $g_n=F_n|_{\C\setminus\overline{\D}}\to F|_{\C\setminus\overline{\D}} = g$ uniformly on compacts. By Cauchy's integral formula, the derivatives of $f_n$ converge uniformly on compacts in $\D$ to those of $f$, and the derivatives of $g_n$ converge uniformly on compacts in $\C\setminus\overline{\D}$ to those of $g$. Also, the local uniform convergence of $f_n$ and $g_n$ gives $\vartheta(\eta_n)\to\vartheta(\eta)$, which together with the boundedness of $I_L(\eta_n)$ implies that the $\log |f_n'|$ and $\log |g_n'|$ have bounded Dirichlet energies.
	
	On $\sone$, we have$$\log|\varphi'|=\mathrm{Re} \log(g^{-1}\circ f)' = \mathrm{Re} \log(g^{-1})'\circ f + \mathrm{Re} \log f' = -\mathrm{Re}\log g'\circ \varphi + \mathrm{Re}\log f',$$and likewise,$$\log|\varphi_n'|=\mathrm{Re} \log(g_n^{-1})'\circ f_n + \mathrm{Re} \log f)n' = -\mathrm{Re}\log g_n'\circ \varphi_n + \mathrm{Re}\log f'_n.$$We already know that $\mathrm{Re}\log f'_n$ and $\mathrm{Re}\log g_n'$ are bounded in $W^{1,2}(\D)$. If we define $\widetilde{\Phi}_n$ on $\overline{\D}$ by setting $\widetilde{\Phi}_n(z)$ to be the value at $1/\overline{z}$ of the Beurling--Ahlfors extension of $\varphi_n$ to $\C\setminus\D$ (and define $\widetilde{\Phi}$ on $\overline{\D}$ analogously), then the $\widetilde{\Phi}_n$ are uniformly quasiconformal, so the quasi-invariance of the Dirichlet energy under quasiconformal mappings (see~\cite[Thm~3.1]{ns-period}) gives that the $\mathrm{Re}\log g_n' \circ \widetilde{\Phi}_n$ are bounded in $H^1(\D)$. By the Kondrashov embedding theorem, we can assume that $-\mathrm{Re}\log g_n' \circ \widetilde{\Phi}_n+\mathrm{Re}\log f_n'$ converges in $H^{3/4}(\D)$, and the limit must be the a.e.\ pointwise limit, which is $-\mathrm{Re}\log g' \circ \widetilde{\Phi}+\mathrm{Re}\log f'$; thus, by the Sobolev trace theorem (again the version in~\cite[Chap.~VII,~Thm~1]{jonsson-wallin} will suffice), the boundary traces converge in $H^{1/4}(\sone)$ and thus in $L^2(\sone)$; in other words, $\log|\varphi_n'|\to\log|\varphi'|$ in $L^2(\sone)$. Now we can conclude that $I_D$ is a rate function (in the $L^\infty$ topology, and thus automatically also in the finer $C^{0,\beta}$ topology) by the lower semicontinuity of the $\dot{H}^{1/2}(\sone)$ norm in $L^2(\sone)$.
\end{proof}
\section{Proofs of main results}\label{section:proofs}
\subsection{The LDP for GMC}
We are now ready to prove Theorem~\ref{thm:gmc}.
\begin{proof}[Proof of Theorem~\ref{thm:gmc}]
	Applying Prop.~\ref{prop:lsi} with $X_1 = h^m/2, X_2 = h^n/2$ and $\mu$ given by arclength on the anticlockwise arc between $e^{2\pi is}$ and $e^{2\pi it}$, we find that
	\begin{equation}
		\E\left[ \left|  \big( \widehat{\nu}_m^\gamma\left(\frac{\gamma}{2}h\right)(t)-\widehat{\nu}_m^\gamma\left(\frac{\gamma}{2}h\right)(s) \big) - \big( \widehat{\nu}_n^\gamma\left(\frac{\gamma}{2}h\right)(t)-\widehat{\nu}_n^\gamma\left(\frac{\gamma}{2}h\right)(s) \big) \right|^{1/\gamma^2} \right]^{\gamma^2}
	\end{equation}
	is increasing in $\gamma\in (0,1/2)$. Since $\widehat{\nu}_n^\gamma\left(\frac{\gamma}{2}h\right)(t)-\widehat{\nu}_n^\gamma\left(\frac{\gamma}{2}h\right)(s) \to \widehat{\nu}^\gamma\left(\frac{\gamma}{2}h\right)(t)-\widehat{\nu}^\gamma\left(\frac{\gamma}{2}h\right)(s)$ in $L^{1/\gamma^2}$ (as an $L^{1/\gamma^2}$-bounded martingale), we can send $n\to\infty$ in the above for each $\gamma$ to obtain that
	\begin{equation}\label{eq:lsi-nu}
		\E\left[ \left|  \big( \widehat{\nu}_m^\gamma\left(\frac{\gamma}{2}h\right)(t)-\widehat{\nu}_m^\gamma\left(\frac{\gamma}{2}h\right)(s) \big) - \big( \widehat{\nu}^\gamma\left(\frac{\gamma}{2}h\right)(t)-\widehat{\nu}^\gamma\left(\frac{\gamma}{2}h\right)(s) \big) \right|^{1/\gamma^2} \right]^{\gamma^2}
	\end{equation}
	is increasing in $\gamma\in (0,1/2)$. Hence, fixing $\beta'$ and $\beta''$ so that $\beta < \beta' < \beta'' < 1$, we have for $\gamma<\gamma_0(\beta')$
	\begin{align}
		\nonumber	&\E\left[ \left|   \big( \widehat{\nu}_m^\gamma\left(\frac{\gamma}{2}h\right)(t)-\widehat{\nu}_m^\gamma\left(\frac{\gamma}{2}h\right)(s) \big) - \big( \widehat{\nu}^\gamma\left(\frac{\gamma}{2}h\right)(t)-\widehat{\nu}^\gamma\left(\frac{\gamma}{2}h\right)(s) \big) \right|^{1/\gamma^2} \right]^{\gamma^2} \\ 
		&\le |t-s|^{\beta''} \E\left[\left\|\widehat{\nu}^{\gamma_0}_m\left(\frac{\gamma_0}{2}h\right)-\widehat{\nu}^{\gamma_0}\left(\frac{\gamma_0}{2}h\right)\right\|_{C^{0,\beta''}}^{1/\gamma_0^2}  \right]^{\gamma_0^2}.
	\end{align}
	
	From the proof of Prop.~\ref{prop:tight} we have that $\|\widehat{\nu}^{\gamma_0}\left(\frac{\gamma_0}{2}h\right) \|_{C^{0,\beta''}}$ is $L^{2/\gamma_0^2}$-bounded; from this, the fact that $\|\widehat{\nu}^{\gamma_0}_m\left(\frac{\gamma_0}{2}h\right) \|_{C^{0,\beta''}}$ is a submartingale in $m$, and pointwise convergence in $C^{0,\beta''}$, we can deduce that $\|\widehat{\nu}^{\gamma_0}_m\left(\frac{\gamma_0}{2}h\right)-\widehat{\nu}^{\gamma_0}\left(\frac{\gamma_0}{2}h\right)\|_{C^{0,\beta''}}$ goes to 0 in $L^{1/\gamma_0^2}$. Therefore, for any $\delta>0$ and for $m$ sufficiently large depending on $\delta$, we have
	\begin{equation*}
		\E\left[ \left|   \big( \widehat{\nu}_m^\gamma\left(\frac{\gamma}{2}h\right)(t)-\widehat{\nu}_m^\gamma\left(\frac{\gamma}{2}h\right)(s) \big) - \big( \widehat{\nu}^\gamma\left(\frac{\gamma}{2}h\right)(t)-\widehat{\nu}^\gamma\left(\frac{\gamma}{2}h\right)(s) \big) \right|^{1/\gamma^2} \right]^{\gamma^2}
		\le |t-s|^{\beta''} \delta
	\end{equation*}
	for all $\gamma<\gamma_0(\beta'')$. Now arguing as in the proof of the Kolmogorov criterion, we find that
	\begin{equation*}
		\left|   \big( \widehat{\nu}_m^\gamma\left(\frac{\gamma}{2}h\right)(t)-\widehat{\nu}_m^\gamma\left(\frac{\gamma}{2}h\right)(s) \big) - \big( \widehat{\nu}^\gamma\left(\frac{\gamma}{2}h\right)(t)-\widehat{\nu}^\gamma\left(\frac{\gamma}{2}h\right)(s) \big) \right| \le \zeta |t-s|^{\beta'}
	\end{equation*}
	whenever $s$, $t$ are adjacent dyadic rationals, off an event of probability at most
	\begin{equation*}
		\sum_n 2^n \zeta^{-1/\gamma^2} \delta^{1/\gamma^2} 2^{-n(\beta''-\beta')/\gamma^2} \le (\delta/\zeta)^{1/\gamma^2};
	\end{equation*}
	on this event we have
	\begin{equation*}
		\left\|\widehat{\nu}^{\gamma}_m\left(\frac{\gamma}{2}h\right)-\widehat{\nu}^{\gamma}\left(\frac{\gamma}{2}h\right)\right\|_{C^{0,\beta}} \le 3\zeta\sum_n 2^{-n(\beta'-\beta)}.
	\end{equation*}
	Choosing $\zeta>0$ to make the final expression smaller than $\varepsilon$ and choosing $\delta$ and then $m$ appropriately, we see that the $\widehat{\nu}^\gamma_m\left(\frac{\gamma}{2}h\right)$ provide exponentially good approximations to $\widehat{\nu}^\gamma\left(\frac{\gamma}{2}h\right)$ in the $C^{0,\beta}$ topology. We quickly deduce from Lemma~\ref{lem:exp-good-cty} that the same holds for $\varphi_m\left(\frac{\gamma}{2}h\right)$ and $\varphi\left(\frac{\gamma}{2}h\right)$, since the division by total mass is continuous on the subset of functions in $C^{0,\beta}([0,1])$ that do not send 1 to 0 (and the laws of $\widehat{\nu}^\gamma\left(\frac{\gamma}{2}h\right)$ remain exponentially tight on this subset, since by the Fyodorov--Bouchard formula the $-1/\gamma^2$ moment of the total mass remains bounded as $\gamma\to 0$); the change of coordinates from $[0,1]$ to $\sone$ is certainly harmless.
	
	For $m\in\mathbb{N}$, denote by $\mathcal{X}_m$ the image under $\varphi$ of the linear span of $\cos(2\pi kx), \sin(2\pi kx)$ for $1\le k\le m$. Since the span is finite-dimensional, all norms on it are equivalent, and therefore $u\mapsto u^m$ is continuous from $H^{-s}$ to $L^\infty$, from which we see that $u\mapsto \varphi_m(u)$ is continuous from $H^{-s}$ to $C^{0,\beta}$. The contraction principle, along with Schilder's theorem for the LGF (or indeed the straightforward LDP for finite-dimensional Gaussian vectors), now implies that the laws of $\varphi_m\left(\frac{\gamma}{2}h\right)$ satisfy the LDP in $C^{0,\beta}$ with speed $1/\gamma^2$ and rate function given by $I_D(\varphi(u))$ when $u\in \mathcal{X}_m$ and $\infty$ otherwise.
	
	It now follows from Prop.~\ref{prop:4216a} that the laws of $\varphi\left(\frac{\gamma}{2}h\right)$ satisfy a weak LDP in $C^{0,\beta}$ with rate function given by
	\begin{equation*}
		I(\varphi)
		= \sup_{\delta>0} \; \liminf_{m\to\infty} \; \inf \{ I_D(\varphi(u) ): u\in\mathcal{X}_m, \|\varphi(u)-\varphi\|_{C^{0,\beta}} < \delta  \}.
	\end{equation*}
	Note that if $I(\varphi) \le c$, then $\varphi$ is in the closure of the set $\Psi_{I_D}(c)$; since this set is closed by Lemma~\ref{lem:id-good}, we have $I_D(\varphi) \le c$. On the other hand, if $I_D(\varphi) \le c$, then we can write $\varphi = \varphi(u)$ where $\|u\|_{H^{1/2}}\le c$, so we have $\varphi(u_m)\to\varphi(u)$ in $C^{0,\beta}$ and thus $I(\varphi) \le c$. Hence $I = I_D$ everywhere. The full LDP, along with goodness of the rate function, now follows from exponential tightness and~\cite[Lemma~1.2.18]{dz}.
\end{proof}
The LDP for GMCs normalized by total mass is emphasized here, since only the normalized measures are required for conformal welding. However, since it is straightforward from here to obtain the LDP for the GMCs without such normalization (i.e., normalized only by insisting that the zero mode vanishes), we add it below.
\begin{thm}\label{thm:unnormalized}
	The laws of $\widehat{\nu}^\gamma\left(\frac{\gamma}{2}h\right)$ for $\gamma\in(0,\gamma_0(\beta))$ satisfy an LDP in $C^{0,\beta}([0,1])$ with speed $1/\gamma^2$ and rate function given by
	\begin{equation*}
		I(\widehat{\nu}) = \begin{cases}
			\|u\|_{H^{1/2}(\sone)}^2 & \widehat{\nu}=\widehat{\nu}(u), u\in H^{1/2}(\sone) \\
			\infty & \text{otherwise}
		\end{cases}.
	\end{equation*}
\end{thm}
\begin{proof}
	First, for each fixed $m$, the families $\left(\widehat{\nu}^\gamma_m\left(\frac{\gamma}{2}h\right) \right)$ and $\left(\widehat{\nu}^0\left(\frac{\gamma}{2}h^m\right) \right)$ are exponentially equivalent. Indeed, $\widehat{\nu}^0\left(\frac{\gamma}{2}h^m\right) = \exp\left( \frac{\gamma^2}{4}\sum_{k=1}^m \frac{1}{k} \right) \widehat{\nu}^\gamma_m\left(\frac{\gamma}{2}h\right)$, so there exist $c_m$ and $a$ for which
	\begin{align*}
		\p\left[ \left\| \widehat{\nu}^0\left(\frac{\gamma}{2}h^m\right)- \widehat{\nu}^\gamma_m\left(\frac{\gamma}{2}h\right) \right\|_{C^{0,\beta}} \ge \delta \right] &= \p\left[  \left\| \widehat{\nu}^\gamma_m\left(\frac{\gamma}{2}h\right) \right\|_{C^{0,\beta}} \ge \frac{\delta}{\exp\left( \frac{\gamma^2}{4}\sum_{k=1}^m \frac{1}{k} \right)-1} \right] \\
		&\le \p\left[  \left\| \widehat{\nu}^\gamma_m\left(\frac{\gamma}{2}h\right) \right\|_{C^{0,\beta}} \ge \frac{c_m\delta}{\gamma^2} \right] \\
		&\le \left(\frac{c_m\delta}{\gamma^2}\right)^{-a/\gamma^2} \E\left[  \left\| \widehat{\nu}^\gamma_m\left(\frac{\gamma}{2}h\right) \right\|_{C^{0,\beta}}^{a/\gamma^2} \right] \\
		&\le \left(\frac{\gamma^2}{c_m\delta}\right)^{a/\gamma^2} \E\left[  \left\| \widehat{\nu}^\gamma\left(\frac{\gamma}{2}h\right) \right\|_{C^{0,\beta}}^{a/\gamma^2} \right]
	\end{align*}
	where we used Markov's inequality and the fact that $\left\| \widehat{\nu}^\gamma_m\left(\frac{\gamma}{2}h\right) \right\|_{C^{0,\beta}}^{a/\gamma^2}$ is a submartingale in $m$. Since by the proof of Prop.~\ref{prop:tight} $\E\left[  \left\| \widehat{\nu}^\gamma\left(\frac{\gamma}{2}h\right) \right\|_{C^{0,\beta}}^{a/\gamma^2} \right]$ is bounded in $\gamma$ for $a$ small enough, exponential equivalence is established.
	
	Just as before, for each fixed $m$, Schilder's theorem and the contraction principle give the LDP for $\left(\widehat{\nu}^0\left(\frac{\gamma}{2}h^m\right) \right)$ in $C^{0,\beta}$ with speed $1/\gamma^2$; this time the rate function is given by $\|u\|_{H^{1/2}(\sone)}^2$ when $u\in\dot{H}^{1/2}(\sone)$ and $\widehat{\nu}=\widehat{\nu}^0(u)$, and $\infty$ otherwise. By exponential equivalence, the same LDP holds for $\left(\widehat{\nu}^\gamma_m\left(\frac{\gamma}{2}h\right) \right)$.
	
	We already know from the previous proof that the $\widehat{\nu}^\gamma_m\left(\frac{\gamma}{2}h\right)$ approximate $\widehat{\nu}^\gamma\left(\frac{\gamma}{2}h\right)$ exponentially well, so the latter family satisfies a weak LDP with rate function given by
	\begin{equation*}
		I(\widehat{\nu}) = \sup_{\delta>0} \, \liminf_{m\to\infty} \, \inf\{ \|u\|_{H^{1/2}(\sone)}^2: u\in \mathcal{X}_m, \|\widehat{\nu}^0(u)-\widehat{\nu}\|_{C^{0,\beta}} < \delta \}.
	\end{equation*}
	If $u\in\dot{H}^{1/2}(\sone)$ then the $C^{0,\beta}$ convergence $\widehat{\nu}^0(u^m)\to \widehat{\nu}^0(u)$ implies that $I(\widehat{\nu}(u))\le \|u\|_{H^{1/2}(\sone)}^2$. On the other hand, if $I(\widehat{\nu}(u))\le c$, then $\widehat{\nu}$ is in the closure of $\{\widehat{\nu}^0(u):u\in\dot{H}^{1/2}(\sone), \|u\|_{H^{1/2}(\sone)}^2\le c \}$. But this set is closed by Lemma~\ref{lem:id-good}, since if $\widehat{\nu}^0(u_n)$ converge in $C^{0,\beta}([0,1])$ then their normalizations $\varphi(u_n)$ must converge in $C^{0,\beta}(\sone)$. As before, the full LDP, along with goodness of the rate function~$I$, now follows from exponential tightness and~\cite[Lemma~1.2.18]{dz}.
\end{proof}
\subsection{Random rotations}
We will actually need the LDP for GMC homeomorphisms that are randomly rotated, by choosing a point on $\sone$ uniformly from the normalized GMC measure and rotating so that that point becomes~1. Note that the law of the rotated homeomorphism is singular with respect to that of the original, since 1 will almost surely be a thick point for the rotated field but not for the original. The LDP does not see this thickness, though, so the next lemma is an easy consequence of rotational invariance of the LGF law.
\begin{lemma}
	Let $U\sim \mathrm{Unif}(\sone)$ be chosen independently of $h$ and, given a homeomorphism $\varphi$ of $\sone$, define $R_U\varphi(e^{i\theta}) = U^{-1}\varphi(e^{i\theta} \varphi^{-1}(U)) $. Then the laws of the random homeomorphisms $R_U \varphi\left( \frac{\gamma}{2}h \right) $ satisfy the same LDP as those of $\varphi\left( \frac{\gamma}{2}h \right)$, i.e.\ with rate function $I_D$.
\end{lemma}
\begin{proof}
	Note that $R_U \varphi\left( \frac{\gamma}{2}h \right)$ and $\varphi\left( \frac{\gamma}{2}h \right)$ almost surely have the same $C^{0,\beta'}$ norm, so exponential tightness is preserved, and it suffices to establish the LDP in, say, the $L^\infty$ topology w.r.t.\ Euclidean arclength. For the lower bound, given a homeomorphism $\varphi_0$ and $\ve>0$, we can choose $\delta\in (0,\min\{\ve/3,\pi/2\})$ so that $\|\varphi_0(e^{i\delta'}\cdot)-\varphi_0\|_\infty < \ve/3$ for all $\delta' \in [-2\delta,2\delta]$. Next, choose $\delta'\in(0,\delta)$ such that, for $\delta''\in[-\delta',\delta']$, we have $\|\varphi_0^{-1}(e^{i\delta''}\cdot)-\varphi_0^{-1}\|_\infty < \delta$. Then $\|\varphi-\varphi_0\|_\infty < \delta'$ implies$$\|\varphi^{-1}-\varphi_0^{-1}\|_\infty = \|\varphi^{-1}\circ \varphi-\varphi_0^{-1} \circ \varphi\|_\infty = \|\varphi_0^{-1} \circ \varphi_0 - \varphi_0^{-1} \circ \varphi \|_\infty < \delta,$$so we find that for $\delta''\in[-\delta',\delta']$, we have \begin{align*}
		\|&e^{-i\delta''} \varphi(\varphi^{-1}(e^{i\delta''})\cdot) - \varphi_0 \|_\infty \\
		\le &\|e^{-i\delta''}\varphi(\varphi^{-1}(e^{i\delta''})\cdot) - e^{-i\delta''}\varphi_0(\varphi^{-1}(e^{i\delta''})\cdot) \|_\infty \\
		&+ \|  e^{-i\delta''}\varphi_0(\varphi^{-1}(e^{i\delta''})\cdot) - \varphi_0(\varphi^{-1}(e^{i\delta''})\cdot) \|_\infty \\
		&+ \|  \varphi_0(\varphi^{-1}(e^{i\delta''})\cdot) - \varphi_0 \|_\infty.
	\end{align*}
	The first term is bounded by $\|\varphi-\varphi_0\|_\infty < \delta < \ve/3$; the second is bounded by $|e^{-i\delta}-1| \le \delta < \ve/3$; and $|\varphi^{-1}(e^{i\delta''})-1| \le |\varphi^{-1}(e^{i\delta''})-\varphi_0^{-1}(e^{i\delta''})|+|\varphi_0^{-1}(e^{i\delta''})  -1| < 2\delta $ which means the third term is also $<\ve/3$. Thus,
	\begin{align*}
		\p\left[ \left\|R_U\varphi\left(  \frac{\gamma}{2}h \right) - \varphi_0 \right\|_\infty < \ve \right] &\ge \p\left[ \left\|\varphi\left(  \frac{\gamma}{2}h \right) - \varphi_0 \right\|_\infty < \delta', |U|\le \delta' \right] \\
		&= 2\delta'\p\left[ \left\|\varphi\left(  \frac{\gamma}{2}h \right) - \varphi_0 \right\|_\infty < \delta'\right]
	\end{align*}
	from which we deduce the LDP lower bound for $R_U\varphi\left(  \frac{\gamma}{2}h \right)$ with rate function $I_D$.
	
	The above amounts to proving that given $\varphi_0$ and $\ve>0$ there exists $\delta>0$ such that $|\delta'|<\delta$ and $\|\varphi-\varphi_0\|_\infty < \delta$ together imply $\|R_{\delta'}\varphi-\varphi_0\|_\infty < \ve$. We will now use this for the upper bound: taking $N > 1/\delta$, we have
	\begin{align*}
		\p\left[ \left\|R_U\varphi\left(  \frac{\gamma}{2}h \right) - \varphi_0 \right\|_\infty < \delta \right] &\le \p\left[ \min_{0\le k\le N}\left\|R_{k/N}\varphi\left(  \frac{\gamma}{2}h \right) - \varphi_0 \right\|_\infty < \ve \right] \\
		&\le N  \p\left[ \left\|\varphi\left(  \frac{\gamma}{2}h \right) - \varphi_0 \right\|_\infty < \ve \right],
	\end{align*}
	where we used rotational invariance of the LGF. This implies the LDP upper bound for $R_U\varphi\left(  \frac{\gamma}{2}h \right)$ with rate function $I_D$.
\end{proof}
\subsection{The LDP for the welding interface}
Finally we complete the proofs of the loop LDPs.
\begin{proof}[Proof of Theorem~\ref{thm:param-loop}]
By rotational invariance and independence, the laws of
\begin{equation*}
	\left( R_{U_1}\varphi\left(\frac{\gamma}{2}h_1\right), R_{U_2}\varphi\left(\frac{\gamma}{2}h_2\right) \right)
\end{equation*}
satisfy an LDP with speed $1/\gamma^2$ and rate function $(\varphi_1,\varphi_2)\mapsto I_D(\varphi_1)+I_D(\varphi_2)$. Since the effective domain of this rate function on $C^{0,\beta}\times C^{0,\beta}$ is contained in the subset $S_\beta$ (by Prop.~\ref{prop:finite-energy-in-x}; note that this effective domain is the same for every $\beta\in(0,1)$), the same LDP holds on $S_\beta$ by~\cite[Lemma~4.1.5(b)]{dz}. From the contraction principle and Prop.~\ref{prop:ub-finite} we may now deduce that the LDP with the requisite good rate function $I$ holds for the laws of $\mathring{\eta}_\kappa$.

By goodness of the rate function and continuity of $F$ on exponentially likely sets, $I(\eta)$ can only be 0 if $\eta=F_{(\varphi_1,\varphi_2)}(\sone)$ where $I_D(\varphi_1)+I_D(\varphi_2)=0$, and therefore $I(\eta)=0$ if and only if $\eta=\sone$. Finally, given the trace of $\eta$, Remark~\ref{rem:ub-finite} implies that $I(\eta)$ is minimized by the parametrization whose density with respect to arclength is $e^{\phi_0}=1/|z|$.
\end{proof}
Theorem~\ref{thm:loop} now follows directly from the contraction principle.
\phantomsection
\addcontentsline{toc}{section}{References}
\bibliographystyle{alpha}
\bibliography{newbib}

\end{document}